\documentclass[11pt,a4paper]{article}
\usepackage[utf8]{inputenc}
\usepackage{amsmath,bm}
\usepackage{enumerate}
\usepackage{tabularx}
\usepackage{booktabs}
\usepackage{amsmath,nccmath}
\usepackage{amsthm}
\usepackage{mathrsfs}
\usepackage{amsfonts}
\usepackage[square, comma, sort&compress,numbers]{natbib}
\makeatletter  
\renewcommand{\@biblabel}[1]{[#1]\hfill}
\makeatother
\usepackage{amssymb}
\usepackage{setspace}
\usepackage{graphicx}
\usepackage{epstopdf}
\usepackage[shortlabels]{enumitem} 
\usepackage{verbatim}
\usepackage{color}
\usepackage[backref=page]{hyperref}
\hypersetup{
     colorlinks=true,    
     linktocpage=true,
    }
\renewcommand*{\backref}[1]{}
\renewcommand*{\backrefalt}[4]{~~{\tiny%
    \ifcase #1 Not cited.%
          \or [Cited on page~#2.]%
          \else [Cited on pages #2.]%
    \fi%
    }}
\usepackage[marginal]{footmisc}
\usepackage[section]{placeins}
\usepackage{indentfirst}
\usepackage[left=2cm,right=2cm,top=2cm,bottom=2cm]{geometry}
\usepackage{float}
\usepackage[doipre={DOI:~}]{uri} 
\usepackage{enumitem}
\usepackage{tocloft}
\usepackage{titlesec} 
\titleformat{\subsubsection}[runin]
  {\normalfont\normalsize\bfseries}{\thesubsubsection}{1em}{}

\author{}
\theoremstyle{plain}
\newtheorem{thm}{Theorem}[section]
\newtheorem{prop}[thm]{Proposition}
\newtheorem*{prop*}{Proposition}
\newtheorem{cor}[thm]{Corollary}
\newtheorem{lem}[thm]{Lemma}
\newtheorem*{lem*}{Lemma}
\newtheorem*{thm*}{Theorem}
\newtheorem{claim}[thm]{Claim}
\newtheorem*{claim*}{Claim}

\newtheorem{thma}{Theorem}

\newtheorem*{ques*}{Question}
\newtheorem{conj}[thm]{Conjecture}
\newtheorem*{conj*}{Conjecture}

\theoremstyle{definition}
\newtheorem{rem}[thm]{Remark}
\newtheorem{defi}[thm]{Definition}
\newtheorem*{defi*}{Definition}

\newtheorem*{conv*}{Convention}

\allowdisplaybreaks
\usepackage{mathtools}

\DeclarePairedDelimiter\floor{\lfloor}{\rfloor}

\usepackage{authblk}

\renewcommand{\geq}{\geqslant}
\renewcommand{\leq}{\leqslant}

\numberwithin{equation}{section}

\definecolor{darkred}{rgb}{.56,0,0}
\newcommand{\dr}[1]{\textcolor{darkred}{#1}}

\makeatletter
\newcommand*{\rom}[1]{\expandafter\@slowromancap\romannumeral #1@}
\newcommand\primeitem{%
 \item[(\roman{enumi}\textquotesingle)]\def\@currentlabel{(\roman{enumi}\textquotesingle)}}
\newcommand\pprimeitem{%
 \item[\arabic{enumi}\textquotesingle]\def\@currentlabel{\arabic{enumi}\textquotesingle}}

\newcommand{\setword}[2]{%
  \phantomsection
  #1\def\@currentlabel{\unexpanded{#1}}\label{#2}%
} 
 
\makeatother

\title{{\bf 
Abundance of families of diffeomorphisms with infinitely many sinks at every parameter value
}\\
}
\author{Dongchen Li\footnote{dongchenli@fudan.edu.cn, Shanghai Center for Mathematical Sciences, Fudan University, China}\hspace{0.4em}  and
Dmitry Turaev\footnote{d.turaev@imperial.ac.uk, Department of Mathematics, Imperial College London, United Kingdom}
}

\DeclareMathOperator{\Adm}{Adm}
\newcommand{\lp}{\bigl(}
\newcommand{\rp}{\bigr)}

\begin{document}
\def\D{\mathrm{D}}
\def\d{\,d}
\def\tr{\mathrm{tr}\,}
\def\diff{\mathrm{Diff}}
\def\epss{\sqrt{\rho}}
\def\eps{\varepsilon}

\def\fa{a}
\def\fb{b}
\def\fc{c}
\def\fd{D}

\def\pp{\varphi}
\def\card{\card}
\def\homo{\overset{\small\text{h.r.}}{\sim}}
\def\usim{\overset{\text{u}}{\sim}}
\def\susim{\overset{\text{su}}{\sim}}
\def\xsim{\overset{\times}{\sim}}
\def\inte{\operatorname{int}}
\def\cl{\operatorname{cl}}
\def\eff{\mathrm{eff}}
\def\dom{\mathrm{dom}}
\def\cc{\mathrm{C}}
\def\rr{\mathrm{R}}
\def\s{\mathrm{s}}
\def\ss{\mathrm{ss}}
\def\cs{\mathrm{cs}}
\def\u{\mathrm{u}}
\def\c{\mathrm{c}}
\def\ws{\mathrm{ws}}
\def\loc{\mathrm{loc}}
\def\spc{\quad\mbox{and}\quad}
\def\X{\mathbb{X}}
\def\Y{\mathbb{Y}}
\def\Z{\mathbb{Z}}
\def\bb{\mathrm{B}}

\def\a{{A}}
\def\b{{B}}
\def\leaf{{c_{\mathrm{leaf}}}}
\def\cone{{c(\delta,i)}}
\def\oi{o(1)_{i\to +\infty}}
\def\oo{o(1)_{\delta\to 0}+o(1)_{\delta\cdot i\to \infty}}
\def\p{\partial}
\def\xx{{\mathring{x}}}
\def\D{{\mathcal{D}}}
\def\DD{{\mathcal{D}^{K,r}}}
\def\C{{C^{K,r}}}
\def\Co{{{C}^{K,r-1}}}
\def\Coo{{{C}^{K-1,r-1}}}
\def\t{\mathcal{T}}
\def\tt{T_0}
\def\drr{\dr{(define this)}}
\def\A{{\mathcal{A}}}
\def\B{{\mathcal{B}}}
\def\P{{\mathcal{P}}}
\def\V{{\mathcal{V}}}
\def\M{{\mathcal{M}}}
\def\K{{\mathcal{K}}}
\def\new{{\mathrm{new}}}
\def\Q{{\mathcal{Q}}}
\def\T{{\mathbf{T}}}
\def\F{{\mathcal{F}}}

\def\l{{\mathrm{L}}}
\def\r{{\mathrm{R}}}
\def\ii{{\mathbf{i}}}
\def\m{{\mathbf{m}}}
\def\j{{\mathbf{j}}}
\def\q{{\mathbf{q}}}
\def\ppp{{\underline{p}}}
\def\Iti{{\mathrm{Iti}}}
\def\PP{{\mathscr{P}}}
\def\II{{\mathscr{I}}}
\def\CC{{\mathscr{C}}}
\def\QQ{{\mathscr{Q}}}
\def\const{{\mathrm{const}}}
\def\WW{{\mathscr{W}}}
\def\MM{{\mathscr{M}}}

\def\w{{\mathbf{w}}}
\def\S{{\mathcal{S}}}
\def\L{{\mathcal{L}}}
\def\I{{\mathcal{I}}}

\def\fam{$C^{K,r}$-$\eps$-}
\def\err{\mathrm{err}}
\def\pt{{\hat\varepsilon}} 
\def\ptt{{\varepsilon}} 
\def\est{\rho_1} 
\def\estt{\rho_2} 

\def\sep{\operatorname{sep}}
\def\dist{\operatorname{dist}}
\def\ind{\operatorname{ind}}
\def\arg{\operatorname{Arg}}
\def\rank{\operatorname{rank}}
\def\card{\operatorname{card}}
\def\diam{\operatorname{diam}}


\maketitle

\par{}
\noindent{\bf Abstract.} 
Let $f$  be a $C^r$ $(2 \leq r <\infty)$  diffeomorphism of a  manifold $M$ of dimension at least three with a coindex-1 heterodimensional cycle.
We show that, up to a small perturbation, $f$ has near the cycle  a hyperbolic basic set $\Lambda$, which we call an arrayed blender, such that,  for  any family of maps sufficiently close to the constant family $\{f_t=f\}$,  one can create  non-splitting  tangencies between $W^\u(\Lambda_t)$  and any given family of submanifolds from an open set.
If, moreover,  $f$ has a homoclinic tangency to a  strongly dissipative  saddle $O$ that is homoclinically related to $\Lambda$,  then arbitrarily close to the constant family $\{f_t=f\}$ there exists an open set of families,  in which a generic family displays infinitely many sinks at every parameter value.

\par{}
\par{}

\tableofcontents

\section{Introduction}

In this paper, we establish the abundance of the parametric Newhouse phenomenon. More precisely,  we show that  if a $C^r$ diffeomorphism, $2\leq r <\infty$, has a strongly dissipative saddle with a homoclinic tangency and the saddle is involved in a coindex-1 heterodimensional cycle, then, arbitrarily close to the corresponding constant family, there exist open sets of $C^r$ families of diffeomorphisms  in which a generic family displays infinitely many sinks at every parameter value. This result can be viewed as a parametric version of the classical Newhouse theorem \citep{New:79}.

The presence of infinitely many sinks is an important dynamical property since it indicates the wildness of the dynamics. It immediately prevents a simple description of the  statistical behavior in the sense that one cannot find a finite collection of physical measures such that the union of their basins covers Lebesgue almost every point.  In   \citep{New:74,New:79}, Newhouse discovered that maps having infinitely many sinks are quite abundant:  if a $C^r$ surface diffeomorphism with $r\geq 2$ has a dissipative hyperbolic saddle with a homoclinic tangency, then it lies in the $C^r$-closure  of an open set  where a generic  diffeomorphism displays infinitely many sinks. The existence of such an open set is called the {\em Newhouse phenomenon}.
Here dissipativity means that the area is contracted near the saddle, and a {\em homoclinic tangency} refers to a non-transverse orbit in the intersection between the stable and the unstable manifolds of the saddle. This result was later generalized to any dimension in \citep{GonTurShi:93,PalVia:94}.

The  finiteness of physical measures would be  fundamental for understanding typical dynamics, as proposed in the Palis program \citep{Pal:00,Pal:05}, and other important works \citep{TedYor:86,PalTak:93,PugShu:96,GorKal:07}. Due to the  Newhouse phenomenon, the typicality here cannot be interpreted as the topological genericity. The crucial question is whether there exists a natural notion of typicality which ensures that typical systems have a regular statistical behavior. 
A breakthrough on this question was made by Berger in \citep{Ber:16}, where he established the existence of an open set    in the space of $C^r$ families of diffeomorphisms, $2\leq r <\infty$, in which a generic family displays infinitely many sinks for all parameter values  in a compact set.
This is a parametric version of the Newhouse phenomenon.
It implies that the   finiteness of physical measures is not Kolmogorov typical, i.e., for a generic family, this cannot happen for  a full Lebesgue measure set of parameter values.  See \citep{Ber:16,Ber:17,BerCroPuj:22} for detailed discussions.

It is natural to take a step further and ask {\em how abundant is such wild dynamics?} 
We follow the spirit of \citep{New:79} where    the Newhouse phenomenon is linked to a homoclinic tangency,  one of the two fundamental mechanisms for non-hyperbolicity. By reworking Berger's construction in \citep{Ber:16}, we extend the parametric Newhouse phenomenon to systems that exhibit a homoclinic tangency together with a heterodimensional cycle,   the other fundamental mechanism for non-hyperbolicity.

\subsection{Coexistence of infinitely many sinks}

We first recall some definitions. The multipliers of a periodic point  are the eigenvalues of the differential of the first-return map evaluated at that point. For a hyperbolic periodic point,  we order its multipliers as
\begin{equation}\label{eq:multipliers}
|\lambda_{d_\s}|\leq \dots \leq |\lambda_2| \leq  |\lambda_1| <1<|\gamma_1|\leq |\gamma_2|\leq \dots \leq |\gamma_{d_\u}|,
\end{equation}
where $d_\s+d_\u=\dim(\M)$. Those closest to the unit circle from the inside are  {\em central-stable} multipliers, and those closest from the outside are called   {\em central-unstable}. The point is called a {\em saddle} if both $d_\s$ and $d_\u$ are non-zero.

\begin{defi}[Strongly dissipative saddles]
A hyperbolic saddle is called {\em strongly dissipative} if  the dynamics near the saddle contracts all two-dimensional areas, namely, $d_\u=1$ and $|\lambda_1\gamma_1|<1$.
\end{defi}

For a transitive hyperbolic set, we call the rank of its unstable bundle the {\em index} of this set, denoted by $\ind(\cdot)$. In particular, a  hyperbolic periodic point has its index equal to the number of its unstable multipliers.
\begin{defi}[Heterodimensional cycles]\label{defi:hdc}
We say that a diffeomorphism has a {\em heterodimensional cycle} involving two hyperbolic saddles $O_1$ and $O_2$ if $\ind(O_1)\neq \ind(O_2)$, and  $W^\u(O_1)\cap W^\s(O_2)\neq\emptyset $ and $W^\u(O_2)\cap W^\s(O_1)\neq\emptyset $. The absolute difference of the indices is called the {\em coindex} of the cycle.
\end{defi}
In this paper, heterodimensional cycles always refer to those of coindex 1.
 Suppose $\ind(O_1)<\ind(O_2)$. In the case where the central-stable multiplier of $O_1$ and the central-unstable multiplier of $O_2$ are both simple and real,  the dynamics near a generic heterodimensional cycle is partially hyperbolic with a one-dimensional center, and the center is either  contracting or  expanding (see Section~\ref{sec:hdctonabs} for more details). 
  We call this  the {\em real-center} case and the remaining cases, where $O_1$ has complex central-stable multipliers or $O_2$ has complex central-unstable multiplier, the {\em complex-center} cases.
In the real-center case, we define the {\em main saddle} of a heterodimensional cycle to be $O_1$ if the center is contracting  and $O_2$ if it is expanding. In the complex-center case, both saddles are main.

Let $\mathcal M$ and $\t$ be compact smooth manifolds with $\dim (\M) \geq 3$ and $\dim(\t) \geq 1$. For integers $K$ and $r$ satisfying $0\leq K\leq r$, we define the space
 of $\C$  families  as
$$
C^{K,r}(\t\times \mathcal M,\mathcal M )=\{f_t(v): \partial^i_t\partial^j_v f_t \mbox{ exist and are continuous for } 0\leq |i|\leq K,0\leq |i|+|j|\leq r\},
$$
endowed with the supremum norm.
This   is a Baire space.
The space of families of diffeomorphisms is defined as 
$$
\DD(\t,\M):=\{\{f_t\}\in C^{K,r}(\t\times \mathcal M,\mathcal M ): f_t\in \diff^r(\M),\; \forall t\in\t \},
$$
which is an open subset of $C^{K,r}(\t\times \mathcal M,\mathcal M )$.

\begin{thma}\label{thm:main:sinks}
Let $f\in\mathrm{Diff}^r(\mathcal M)$, $2 \leq r <\infty$,  have  a strongly dissipative saddle $O$  with a homoclinic tangency. If $O$ is the main saddle  of  a  coindex-1 heterodimensional cycle,  then the constant family $\{f_t=f\}$ lies in the $ C^{r-2,r}$-closure of an open set $\mathbf{U}\subset \D^{r-2,r}(\t,\M)$ in which a generic family  displays infinitely many sinks for every $t\in\t$.
\end{thma}

The theorem is proved in Section~\ref{sec:thm:sink}, using non-splitting homoclinic tangencies as defined below.

\begin{defi}[Non-splitting tangencies]\label{defi:nonsplittan}
We say that two $C^K$ families $\{W_t\}$ and $\{W'_t\}$ of submanifolds of $\M$ have  a {\em non-splitting tangency} on a subset $\t'\subset \t$ if  $W_t$ is tangent to  $W'_t$ at some point $Q_t$ for every $t\in \t'$, where $Q_t$ depends on $t$ continuously in the $C^K$ topology. We say that $W_t$ and  $W'_t$  have {\em locally non-splitting tangencies} on  $\t'$ if there is a finite collection of compact sets $\t_n$ with $\bigcup \t_n\supset \t'$  such that $W_t$ and  $W'_t$ have a non-splitting tangency  on each $\t_n$. 
\end{defi}

A hyperbolic invariant set of a diffeomorphism is called {\em basic} if it is transitive, compact, and locally maximal. Such a set admits a unique continuation for all close maps, so does its stable or unstable manifold. In the trivial case, this set consists of a single periodic orbit.

\begin{thma}\label{thm:main:tangency}
Let $f\in\mathrm{Diff}^r(\mathcal M)$, $2 \leq r <\infty$,  have  a    saddle $O$  with a homoclinic tangency. If  $O$  is the main saddle  of a  coindex-1 heterodimensional cycle,  then   the constant family $\{f_t=f\}$ lies in the $ C^r$-closure of an open set $\mathbf{U}\subset \D^{r-2,r}(\t,\M)$ such that, for every family in a dense subset of   $\mathbf{U}$,  the continuations $W^\s(O_t)$ and $W^\u(O_t)$ of the stable and unstable manifolds of $O$   have locally non-splitting tangencies  on $\t$. 
\end{thma}

The proof of Theorem~\ref{thm:main:tangency} is in Section~\ref{sec:non-splittan}.
This result immediately implies Theorem~\ref{thm:main:sinks} when combined with the classical result that bifurcations of strongly dissipative homoclinic tangencies give rise to stable periodic orbits in a regular way \citep{Gon:83,PalVia:94}.   Theorem~\ref{thm:main:tangency} follows from a more technical result, Theorem~\ref{thm:main:paratan}, which will be discussed in Section~\ref{sec:parapara}.

Assuming both a homoclinic tangency and a heterodimensional cycle is not necessary.  
Indeed, bifurcations of heterodimensional cycles can give rise to homoclinic tangencies  \citep{DiaRoc:92,BarDiaLi:xx}, and vice versa \citep{LiTur:20,LiLiShiTur:22}. 
There are also other bifurcation scenarios where both can appear, see e.g. \citep{BarIbaRod:16,Li:17,LiTur:17,Tom:25}. Our results can  be transferred to all such situations.
For example, if a heterodimensional cycle has a complex center, then one of the involved saddles can acquire a homoclinic tangency by an arbitrarily $C^r$-small  perturbation \citep{BarDiaLi:xx}. 

\begin{cor}
Let $f\in\mathrm{Diff}^r(\mathcal M)$, $2 \leq r <\infty$,  have  a  coindex-1 heterodimensional cycle with a complex center. Then,   the conclusion of Theorem~\ref{thm:main:tangency} holds for at least one of the involved saddles. If, moreover,  that saddle is  strongly-dissipative, then the conclusion of Theorem~\ref{thm:main:sinks} also holds.
\end{cor}

By \citep[Theorem 1]{LiLiShiTur:22}, heterodimensional cycles with a complex center appear at the unfolding of a generic homoclinic tangency to a saddle with effective dimension $d_\eff>1$, which means that  the central dynamics near the saddle are neither area-contracting nor area-expanding (see \citep[Definition 2.1]{LiLiShiTur:22}).  
Thus, with an initial perturbation that puts the system into the Newhouse domain where systems having a homoclinic tangency are $C^r$ dense, we obtain the following

\begin{cor}
Let $f\in\mathrm{Diff}^r(\mathcal M)$, $2 \leq r <\infty$,  have  a    saddle   with a homoclinic tangency. If $d_\eff>1$, then the conclusion of Theorem~\ref{thm:main:tangency} holds.
\end{cor}

An immediate application of Theorem~\ref{thm:main:sinks} is not possible in this case since 
the saddles involved in the cycle constructed in \citep{LiLiShiTur:22} are not strongly dissipative. However, they can be  {\em weakly dissipative}, which are another class of saddles that can produce sinks via homoclinic tangencies \citep{GonShiTur:08}.

\begin{defi}[Weakly dissipative saddles]
A hyperbolic saddle is called {\em weakly dissipative} if the central dynamics  is volume contracting but not area contracting, namely,
\begin{enumerate}[nosep]
\item  $d_\u=1$, $\lambda_1=\lambda^*_2$ is not real, $\gamma_1$ is real, $|\lambda_1\gamma_1|>1$ and $|\lambda_1^2\gamma_1|<1$, 
\item  $d_\u=2$, $\lambda_1$ is real, $\gamma_1=\gamma^*_2$ is not real and  $|\lambda_1\gamma_1^2|<1$, or
\item  $d_\u=2$,  both $\lambda_1=\lambda^*_2$  and $\gamma_1=\gamma^*_2$ are not real and $|\lambda_1\gamma_1|< 1$.
\end{enumerate}
\end{defi}

We propose the following claim that extends the scope of Theorem~\ref{thm:main:sinks} to weakly dissipative saddles and to families away from the constant ones.

\begin{conj}\label{conj2}
If a family in  $\D^{r-2,r}(\t,\M)$, $2\leq r <\infty$, exhibits a homoclinic tangency to  a weakly dissipative saddle at some  parameter value, then it lies in the $ C^{r-2,r}$-closure of an open set $\mathbf{U}\subset \D^{r-2,r}(\t,\M)$, where a generic family  displays infinitely many sinks for an open set of parameter values.
\end{conj}

This conjecture means that   the coexistence of infinitely many sinks is  an {\em observable} phenomenon for   a generic family that intersects a hypersurface consisting of dynamical systems having a weakly dissipative  homoclinic tangency.  The proof of the conjecture is currently work in progress, using new results on homoclinic bifurcations and the machinery (Theorem~\ref{thm:paratan2}) developed in this paper, which is designed specifically to work for non-constant families.

We briefly discuss   the typicality problem of the Newhouse phenomenon. Following \citep{Ber:16,Ber:17,BerCroPuj:17}, Berger, Crovisier and Pujals  introduced the notion of germ-typicality in \citep{BerCroPuj:22}, where they showed that the coexistence of infinitely many sinks is locally germ-typical near every surface local diffeomorphism (endomorphism) $f$ that has a dissipative homoclinic tangency and a heterocycle (which is a special heterodimensional cycle preventing the case of global diffeomorphisms). This means that a generic $C^r$ family consisting of maps sufficiently close to $f$ displays infinitely many sinks for an open set of parameter values. In particular, the proof of \citep[Theorem A]{BerCroPuj:22} implies the conclusion of Theorem~\ref{thm:main:sinks} in the setting of surface local diffeomorphisms. 
Recently, Berger and Biebler \citep{BerBie:26} improved the local  germ-typicality to  local Kolmogorov typicality (i.e., the phenomenon happens for a full Lebesgue measure set of parameter values); moreover, they proved the result with the $C^\infty$ regularity.

We end this section with a remark on continuous dynamical systems. 
Since our proofs of Theorem~\ref{thm:main:sinks} and Theorem~\ref{thm:main:tangency} are based on local constructions, the conclusions also hold  for families of flows.
For example, it was shown in \citep{Li:17,LiTur:17} that, if a smooth flow has a pair of homoclinic orbits to a saddle-focus equilibrium, then one  can  find a cross-section on which the Poincar\'e map $T$ has a heterodimensional cycle homoclinically related to a wild horseshoe (i.e., a horseshoe with a robust homoclinic tangency). Thus, an arbitrarily small perturbation of the flow makes $T$ have  both a cycle and a tangency, and hence Theorem~\ref{thm:main:sinks} and Theorem~\ref{thm:main:tangency} are applicable.

\subsection{Paratangencies and parablenders}\label{sec:parapara}
In this section, we formulate  the technical result behind Theorem~\ref{thm:main:tangency}.
We begin with the concept of a  paratangency introduced by Berger in \citep{Ber:16}, which refers to a tangency that unfolds sufficiently slowly within a given family. Consider two $C^K$ families $\{W_t\}$ and $\{W'_t\}$ of  submanifolds of $\M$. Suppose that there is $t_0\in \t$ such that $W_{t_0}$ has a quadratic  tangency to $W'_{t_0}$ at some point $Q\in\M$. Then one can measure  the splitting distance, denoted by $\nu(t)$, between $W_{t}$ and $W'_t$ in a small neighborhood of $Q$. We say that $W_{t_0}$ and $W'_{t_0}$ has a {\em $C^K$-paratangency} if $\nu(t)=o(\|t-t_0\|)^K$, which means that the tangency unfolds at a speed of order $o(\|t-t_0\|)^K$ (see Definition~\ref{defi:paratan-n}). It is immediate that one can obtain a non-splitting tangency on a small neighborhood of $t_0$ by  a localized perturbation adding   the displacement $-\nu(t)$ to either $W_{t}$ or $W'_{t}$; by definition, this perturbation is $C^K$-small. When $W_t$ and $W'_t$ are invariant manifolds of  a saddle associated with a $\C$ family $\{f_t\}$, the perturbation is made to $\{f_t\}$ and is $\C$-small. Thus, to obtain Theorem~\ref{thm:main:tangency}, it suffices to show that, for every family in the open set $\mathbf{U}$, the continuation $O_t$ has a homoclinic $C^{r-2}$-paratangency at every $t\in\t$.

To construct an open set of families having paratangencies, Berger  introduced in \citep{Ber:16} a dynamical object called a {\em parablender}.  For a family of surface endomorphisms, this is a family $\{\Lambda_t\}$ of hyperbolic  sets with the property that every associated family of ``parabola-like'' curves has a paratangency with the one-dimensional unstable manifold  $W^\u(\Lambda_t)$ at every parameter value.  He also extends this construction to higher dimensional diffeomorphisms by adding a uniform transverse contraction and thus
 realizing the surface dynamics within a sufficiently regular skew-product map.
We adapt the original definition to a wider setting which includes diffeomorphisms without a skew-product structure; in particular,  it allows for additional unstable directions and does not require  the existence of smooth invariant foliations.   More importantly, we rework Berger's parablender construction such that it appears near {\em arbitrary} heterodimensional cycles, or, more precisely, it can be obtained from the {\em nearly affine blender system} discovered in \citep{LiTur:24,Li:24b},
which is our main technical result. To state it precisely and outline its proof, we discuss below the involved concepts with  more details.

As its name suggests,  a parablender is a parametric version of a {\em blender}, which is a particular type of  hyperbolic basic set  (i.e., hyperbolic  sets that are compact, transitive, and locally maximal)   introduced by Bonatti and D\'{i}az  in \citep{BonDia:96}. There are many definitions of a blender (see e.g. \citep{BonDia:96,BonDiaVia:05,BonDia:12b,BarKiRai:14,BocBonDia:16}), we give below a brief description that fits our setting.
Consider the cube $\Pi=[-1,1]^d$ and a system $\{F_i\}_{i\in\I}$ of finitely many $C^r$ diffeomorphisms whose domains $\dom (F_i)$ belong to $\Pi$ and are pairwise disjoint, and similarly for the images  $F_i(\Pi)$. We denote $F_\I: \bigcup \dom (F_i) \to \Pi$ by $F_\I(P)=F_i(P)$ if $P\in \dom(F_i)$. 
The maps $F_i$  are required to satisfy a partial  hyperbolicity condition so that the locally maximal set  $\Lambda:=\bigcap_{n\in \mathbb{Z}}F^n_\I(\Pi)$ is uniformly hyperbolic with a contracting one-dimensional center. This means that, for some integers $d_\ss$ and $d_\u$ satisfying $1+d_\ss+d_\u=d$, there is an invariant splitting $T_\Lambda=E^\ss \oplus E^\ws \oplus E^\u$, where $\dim(E^\ss)=d_\ss$, $\dim(E^\ws)=1$ and $\dim(E^\u)=d_\u$, such that  vectors in $E^\ss \oplus E^\ws$ are uniformly contracted by  the differential $\D F_\I$, with a stronger rate in $E^\ss$, and vectors in $E^\u $ are uniformly expanded by   $\D F_\I$. In particular, the subbundle $E^\ss$ is contained in a $d_\ss$-dimensional strong-stable cone field $\mathcal{C}^\ss$ over $\Pi$, which is  invariant under the action of $\D F^{-1}_i$ for every $i\in\I$. A $d_\ss$-dimensional $C^r$ manifold tangent to $\mathcal{C}^\ss$ (i.e., the tangent space of any of its points lies in $\mathcal{C}^\ss$) is called an {\em ss-disc}.
The set $\Lambda$ is  a {\em (center-stable) blender} if $F_\I$ satisfies the so-called covering property (see Section~\ref{sec:blender}), namely, there is a subcube $\Pi'\subset \Pi$ such that {\em  for every ss-disc $S$ that crosses $\Pi'$, one can find $i$ for which  $F^{-1}_i(S\cap F_i(\Pi'))$ contains an ss-disc crossing $\Pi'$}. An immediate consequence is that  every such disc $S$ contains a point that has an infinite orbit under $F^{-1}_\I$ and, hence, this point belongs to the $d_\u$-dimensional unstable manifold $W^\u(\Lambda)$. Since $d_\ss+d_\u<d $, this  intersection between $S$ and $W^\u(\Lambda)$ is  non-transverse. Since the described setting is  robust under all $C^1$-small perturbations, we obtain a $C^1$-robust non-transverse intersection. This is the fundamental property of blenders. In this paper, we consider  a special class of blenders  introduced in \citep{Li:24b}, called {\em arrayed} blenders. We will  discuss  the characterizing properties of arrayed blenders in Section~\ref{sec:mainidea}, and give a precise definition  in Section~\ref{sec:arrayed}.

\begin{figure}[h]
\begin{center}
\includegraphics{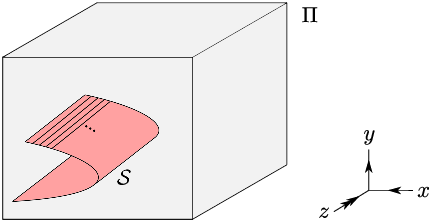}
\caption{A folding manifold, where $x$, $y$ and $z$ represent the weak-stable, unstable and strong-stable directions, respectively.}
\label{fig:folding}
\end{center}
\end{figure}

Let us consider a  smooth family $\{S_\mu\}$  of ss-discs crossing $\Pi'$, whose union $\S:=\bigcup S_\mu$ is a $(d_\ss+1)$-dimensional manifold. The intersection of $\S$ with any $(d_{\u}+1)$-dimensional subspace   transverse to $\mathcal{C}^\ss$ is a one-dimensional curve. We say that $\S$ is a {\em folding manifold} associated with $\Lambda$ if this curve is parabola-like (see Definition~\ref{defi:folding}). An illustration is provided in Figure~\ref{fig:folding}. The notion of a folding manifold was first introduced in \citep{BonDia:12b}, and we use  a modification of it that suits our setting. Based on the fundamental property of blenders and with an appropriate arrangement of the images $F_i(\Pi')$, one can show that the parabola-like shape is preserved by $F^{-1}_\I$, i.e., there  exists  $i\in \I$ such that $F^{-1}_i(\S)$ contains a folding manifold.  Let $\ell^u_{-n}$ be the nearest leaf to the ``tip'' of the folding manifold contained in $F^{-n}_\I(\S)$. Then, one can show that $\S$ has a quadratic tangency with the limit  leaf $\ell^\u=\lim_{n\to\infty} F^n_\I(\ell^u_{-n})$ in $W^\u(\Lambda)$.   Again, the configuration is $C^1$-robust and so is the  tangency. This property was first discovered in \citep{BonDia:12b}. For completeness, we  reprove it in Section~\ref{sec:pertarrayed}.

We next extend the above notions to parametric families. First note that a blender can be realized by any $f\in\diff^r(\M)$ having a generic heterodimensional cycle in the sense that there exist finitely many integers $n_i$, $i\in\I$, and a chart $\pp:\M\supset U\to  \mathbb{R}^d$ such that, with the family of induced maps $F_i:=f^{n_i}$ and the cube $\Pi\subset \pp(U)$, the set $\Lambda$ defined above  is a blender of the induced map $F_\I$. With $U_i:=\dom F_i$, the blender of $f$ is the union $\bigcup_{i\in\I} \bigcup_{j=0}^{n_i-1}f^{j} (\Lambda\cap U_i)$, which we shall still denote by $\Lambda$ for simplicity. Since being a blender is $C^1$ robust, for a family $\{f_t\}$ of maps that are $C^1$-close to $f$, the blender $\Lambda$ admits a continuation $\Lambda_t$ which is also a blender for every $t$. Folding manifolds and ss-discs are defined in the same way through the chart $\pp$. For a $C^{r-2,r}$ family $\{\S_t\}$ of folding manifolds, there exist robust tangencies between $\S_t$ and $W^\u(\Lambda_t)$ for every $t$ as we just explained. 
Based on these tangencies, we obtain paratangencies  at every parameter value for an open set of families. Recall that two transitive hyperbolic sets $\Lambda_1$ and $\Lambda_2$ are homoclinically related if  $W^{\s/\u}(\Lambda_1)$ intersects  $W^{\u/\s}(\Lambda_2)$ transversely; in particular, $\ind(\Lambda_1)=\ind(\Lambda_2)$.
For a center-unstable blender $\Lambda$ of $f$, we define folding manifolds and their families by regarding $\Lambda$ as a center-stable blender of $f^{-1}$.

\begin{thma}\label{thm:main:paratan}
Let $f\in\mathrm{Diff}^r(\mathcal M)$, $2 \leq r <\infty$,  have  a coindex-1 heterodimensional cycle. Up to an arbitrarily $C^r$-small perturbation, $f$ has
\begin{itemize}[nosep]
\item in the real-center case, an arrayed blender homoclinically related to the main saddle,
\item in the complex-center case, two arrayed blenders homoclinically related to the two involved saddles, respectively,
\end{itemize}
such that, for any of the resulting arrayed blenders $\Lambda$, the following holds for some $\eps_0>0$.
Given any $R>0$, one can find $0<\eta<1$ such that, for every $0<\eps\leq\eps_0$, in an $O(\eps)$-neighborhood of the constant family $\{f_t=f\}$ there exists a nonempty open set $\mathbf{U}\subset \D^{r-2,r}(\t,\M)$ with the following property. For the continuation $\Lambda_t$ associated with any family in $\mathbf{U}$, for any $\eta\eps$-stationary $R$-folding manifold family $\{\S_t\}$ and for every $t_0\in\t$, the folding manifold $\S_{t_0}$ has a $C^{r-2}$-paratangency with a local unstable leaf of $\Lambda_{t_0}$ if $\Lambda$ is homoclinically related to the smaller-index saddle of the cycle, or with a local stable leaf of $\Lambda_{t_0}$ otherwise.
\end{thma}

Here the $\eta\eps$-stationarity  means that the $t$-derivatives  of $\S_t$ are $\eta\eps$-small, and  $R$ is a bound on  derivatives not involving $t$ (see Definition~\ref{defi:foldingfam}). The proof of  this result   is given at the end of Section~\ref{sec:pertsche}.
Requiring the unperturbed family $\{f_t\}$ to be constant is stronger than necessary; we impose it  to make Theorem~\ref{thm:main:paratan}    an immediate consequence of  our main technical result, Theorem~\ref{thm:paratan2}.

Let us explain how Theorem~\ref{thm:main:paratan}  implies Theorem~\ref{thm:main:tangency}. 
Suppose $O$ is the main saddle of the heterodimensional cycle and has a homoclinic tangency. 
Then, there exists   a piece $W^\s$  of $W^\s(O)$ that contains a homoclinic tangency point and lies in  the cube $\Pi$ associated with $\Lambda$. Perturbing $f$ again if necessary, we show that some iteration of $W^\s$, say $\hat W^\s$, becomes a folding manifold. 
Take $R$ strictly larger than the $C^r$-parametrization bound of $\hat W^\s$. In the proof of Theorem~\ref{thm:main:paratan}, we can choose the perturbation supports so that $\hat W^\s$ remains unchanged. Since the family $\{\hat W^\s\}$ is constant, by shrinking $\mathbf{U}$, we can ensure that its continuation for every family in $\mathbf{U}$ is an $\eta\eps$-stationary $R$-folding manifold family. By Theorem~\ref{thm:main:paratan}, $\hat W^\s_t$ has a $C^{r-2}$-paratangency with a local unstable leaf of $\Lambda_t$ at every $t\in\t$.
Since $W^\u(O_t)$ accumulates on $W^\u(\Lambda_t)$ by the homoclinic relation, a further perturbation produces homoclinic paratangencies of $O_t$.   Theorem~\ref{thm:main:tangency} then follows as we discussed at the beginning of this section. Finally, we note that $S_{t_0}$  has paratangencies with {\em uncountably many} unstable leaves  (see Remark~\ref{rem:uncount}). This   implies that, for any integer $N>1$,
one can obtain   in  Theorem~\ref{thm:main:tangency}  simultaneously $N$ locally non-splitting homoclinic tangencies, in the sense that there exists a finite cover $\{\t_n\}$ of $\t$ such that,  on each $\t_n$, the saddle $O_t$ has $N$ different orbits of  non-splitting homoclinic tangency.

The family $\{\Lambda_t\}$ associated to a family in the set $\mathbf{U}$ of Theorem~\ref{thm:main:paratan} is what we call a parablender (see Definition~\ref{defi:parablender}). It is tied specifically to an arrayed blender construction. A different approach to the definition of a parablender has been developed in \citep{BerCroPuj:17,Ber:21,BerCroPuj:22},  operating in terms of jets of parameter-dependant points  rather than  directly involving tangencies. This formulation was also used in \citep{Ber:21} to show the  fast growth of the number of periodic points for generic families.
Barrientos and Raibekas \citep{BarRai:21,BarRai:24} constructed parablenders for dynamics lifted to  Grassmannian bundles, and found an open set  in the space of families of diffeomorphisms in which  those exhibiting locally non-splitting tangencies of a prescribed corank\footnote{The dimension of the intersection of the tangent spaces of the stable and unstable manifolds at a tangency point.} are dense. 
 They also showed that, in the  corank-one  case, a generic family in this set displays infinitely many attracting invariant circles for all parameter values. In a related direction, Barrientos and Rojas \citep{BarRoj:23} established the generic coexistence, among families, of infinitely many H\'{e}non-like strange attractors for a full Lebesgue measure set of parameter values. 
We expect that  these two genericity results also hold in the open set $\mathbf{U}$ of Theorem~\ref{thm:main:tangency}.

In all these approaches, the existence of the blender is necessary to establish the {\em openness} of paratangencies. For sectionally dissipative diffeomorphisms where blenders cannot exist, the {\em density} of paratangencies is established in \citep{MinTur:26}.

\subsection{Main ideas of the proof of Theorem~\ref{thm:main:paratan}}\label{sec:mainidea}

We  consider the simplest case and explain how to use arrayed blenders to create   $C^1$-paratangencies at $t=0 $ when $\dim(\t)=1$. 

\subsubsection*{Arrayed blenders}
Take integers $Q\geq 2$ and $M\geq 2$. Let $\I$ be an index set partitioned into $Q\geq 2$ groups, each containing $M$ indices, so that for $i\in\I$ we can write $i=i^m_q$. An $M$-arrayed blender is associated with a collection $\{F_i\}_{i\in\I}$ of maps with the following properties: 
\begin{itemize}[nosep]
\item the contraction rate of $F_i$ in the  weak-stable direction is  $A+\rho_i$ for some $|A|\in (0,1)$ uniformly for all $i$ and $\rho_i$ sufficiently small, and
\item for any folding manifold $\S$, there exists $q$ such that, for every $m$, the preimage   $F^{-1}_{i^m_q}(\S)$ contains a new folding manifold.
\end{itemize}
The first property is part of the definition (see Definition~\ref{defi:arrayed}). The second one   is proved in Proposition~\ref{prop:foldingarray}, which implies that
  we can define an injective map $\II:\{1,\dots,M\}^\mathbb{N}\to \I^\mathbb{N},\m=(m_n)\mapsto \ii=(i_n)$ such that $\S_{-n}(\ii)=F^{-1}_{i_n}\circ \dots \circ F^{-1}_{i_1}(\S)$ is a folding manifold for every $n\in\mathbb{N}$.  We call $\II$ the itinerary map and the images $\ii=\II(\m)$ itineraries of $\S$. 
Every itinerary $\ii$ also uniquely defines an unstable leaf  of $\Lambda$ as  $\ell^\u(\ii)=\bigcap_{n\geq 1} F_{i_1}\circ \dots \circ F_{i_n}(\Pi)$.

\subsubsection*{Itinerary-tangency correspondence}
The first step is to show that $\S$ has a quadratic tangency with $\ell^\u(\ii)$ for every itinerary $\ii$. For that, we need to define the notion of splitting distance between $\S$ and an unstable leaf $\ell^\u$. Consider coordinates $(x,y,z)\in \mathbb{R}\times \mathbb{R}^{d_\u} \times \mathbb{R}^{d-d_\u-1}$ such that the bundles $E^\ws$, $E^\u$ and $E^\ss$ are nearly aligned with the $x$-,$y$- and $z$-directions, respectively. So, $x$ is the weak-stable direction where the contraction of $F_i$ takes place.
Then, a folding manifold $\S=\bigcup S_\mu$ is given by the equation
$$
x=x^\s(z,\mu),\qquad y=y^\s(z,\mu),
$$
where  each  $\mu$ defines an ss-disc $S_\mu$   with small derivatives with respect to $z$, and the dependence on $\mu$ is parabola-like. An unstable leaf is given by equations of the forms
$$
x=x^\u(y),\qquad z=z^\u(y),
$$
where the derivatives are small. Let $\L$ be the $(d_\u+1)$-dimensional manifold obtained by translating $\ell^\u$ along the  $x$-direction. 
By construction, the intersection $\S\cap \L$ is a    parabola-like curve $c$. Since $\ell^\u$ is nearly straightened, we can define the distance between $\ell^\u $ and the ``tip'' of $c$ as  the splitting distance, denoted by $\nu^*$, such that $\nu^*=0$ implies a quadratic tangency. Note that this distance is essentially measured in the   $x$-direction. 
  See Section~\ref{sec:dist} for details.

Let $\ell^\u_{-n}(\ii)$ be the $n$-th preimage of $\ell^\u (\ii)$ and define $\nu^*_{-n}$ as the splitting distance between $\S_{-n}$ and $\ell^\u_{-n}(\ii)$. The first property of arrayed blenders and the definition of $\nu^*$ imply   $\nu^*=(A+O(\rho))^{n}\nu^*_{-n}$. Since $\S_{-n}$ and $\ell^\u_{-n}(\ii)$ lie in $\Pi$, all $\nu^*_{-n}$ are bounded, which immediately gives $\nu^*=0$ and hence a quadratic tangency between  $\S$ and $\ell^\u(\ii)$. These results are given by Lemma~\ref{lem:dist0} and Proposition~\ref{prop:robutangency}.

\subsubsection*{Parametric families and Berger's perturbations}
Let  $f$ have a heterodimensional cycle. By   \citep{LiTur:24,Li:24b},  $f$ has  a {\em  nearly affine blender system} after an arbitrarily small perturbation. From this NABS, infinitely many $M$-arrayed blenders for every $M\in\mathbb{N}$ can be obtained, with the nearly the same   contraction/expansion rate in the center. This is the core of our construction for parablenders, and will be discussed in Section~\ref{sec:NABS}. 

Assume the center contracts with $A\in (0,1)$, and fix an $M$-arrayed blender $\Lambda$ with 
$$M=2N+1,\qquad N = \floor{2/A}.$$
Take a family $\{f_t\}$ of maps close to $f$ so that the continuation $\Lambda_t$ remains an $M$-arrayed blender. We assume that the derivatives of $f_t$  with respect to $t$ are bounded by $\eps^2$ for some small $\eps>0$  (in particular, this holds for the constant family). Let $F_i$, $i\in\I$, be the maps associated to $\Lambda$, whose actions in the  $x$-direction can be written as
$$
x\mapsto  Ax+B_i + \psi_i,
$$
where $B_i$ are constants and the functions $\psi_i$ satisfy $\|\p_t \psi_i\|=O(\eps^2)$.  
Recall that, for an $M$-arrayed blender, the indices in $\I$ can be labelled as $i^m_q$.
 for $1\leq m\leq M$ and $1\leq q\leq Q$ with some $Q$ depending on $f$. By relabelling, we may assume that $m$ ranges from $-N$ to $ N$.
Take  smooth functions $\phi_{i}$ which are  locally supported in a small neighborhood of $F_i(\Pi)$ such that, for each $i=i^m_q$, the action of $\phi_{i}\circ F_{i}$ in the $x$-direction is 
\begin{equation}\label{eq:sketch:1}
x\mapsto  Ax+B_i + \eps A m \cdot t + \psi_i,
\end{equation}
where the estimate $\|\p_t \psi_i\|=O(\eps^2)$ remains. Composing $f_t$ with all these $\phi_i$, we get an $O(\eps)$-close perturbed family $\{f'_t\}$ where the continuation $\Lambda_t$ for $f'_t$ is still an $M$-arrayed blender. 
An unstable leaf $\ell^\u_t$ of $\Lambda_t$ has the form
\begin{equation}\label{eq:sketch:2}
x=x^\u(y,t),\qquad z=z^\u(y,t),\qquad \|\p_t x^\u\|=O(\eps).
\end{equation}
For an $\eps$-stationary folding manifold family $\{\S_t\}$, we can write its equation as
\begin{equation}\label{eq:sketch:2a}
x=x^\s(z,\mu,t),\qquad y=y^\s(z,\mu,t),
\end{equation}
where $\|\p_t x^\s\| \leq \eps$. As discussed,  the motion in the central $x$-direction dominates contribution to the unfolding of a tangency.  By the property of arrayed blenders, for any sequence $\m$, there is a tangency between $\S_0$ and $\ell^\u_0(\ii)$ with $\ii=\II(\m)$.  By \eqref{eq:sketch:2} and \eqref{eq:sketch:2a}, the tangency point is determined by some $z^*(\ii),\mu^*(\ii)$ and $y^*(\ii)$.
Thus, to obtain a $C^1$-paratangency between $\S_0$ and $\ell^\u_0(\ii)$  at $t=0$ it suffices to find a sequence $\m$ such that $\ii=\II(\m)$ satisfies
\begin{equation}\label{eq:sketch:3}
\p_t x^\s(z^*(\ii),\mu^*(\ii),0) = \p_t x^\u(y^*(\ii),0).
\end{equation}

\subsubsection*{Creation of  $C^1$-paratangencies}
Recall that $(i_n)=(i^{m_n}_{q_n})=\II((m_n))$. Since the $n$-the preimage $\ell^\u_{-n,t}(\ii)$ satisfies $\ell^\u_t(\ii)= F_{i_1}\circ \dots\circ F_{i_n}(\ell^\u_{-n,t}(\ii))$, we can use \eqref{eq:sketch:1} to relate the derivatives of $x^\u$ and the $x$-component $x^\u_{-n}$ of $\ell^\u_{-n,t}(\ii)$:
$$
\p_t x^\u (y,0) =  A^n \p_t x^\u_{-n}(y,0)+ \eps \sum_{j=1}^n A^j m_j + O(\eps^2).
$$
Since $|A|<1$ and the derivatives for unstable leaves are uniformly bounded by \eqref{eq:sketch:2}, letting $n\to +\infty$  gives 
$$
\p_t x^\u(y,0)=\eps \sum_{j=1}^\infty A^j m_j + O(\eps^2),
$$
where the small term is a function of $y$. Thus, the target equation $\p_t x^\s(z,\mu,0) =\p_t x^\u(y,0)$ can be rewritten as 
\begin{equation}\label{eq:sketch:4}
\eps \sum_{j=1}^\infty A^j m_j = \p_t x^\s(z,\mu,0)+O(\eps^2).
\end{equation}

In the simplest case where the points of $S_t$ and $W^\u(\Lambda_t)$ move with the same velocity with respect to $t$, the right-hand side of the above equation is a real number $x^*\in (-2\eps,2\eps)$ independent of $z,\mu$ and $y$. 
 Since $x^*/\eps\in (-2,2)$ admits a base-$A^{-1}$ expansion with integer coefficients bounded by $N$,  there exists a sequence $(w_n)\in \{-N,\dots,N\}^\mathbb{N}$ such that \eqref{eq:sketch:4} holds with $(m_n)=(w_n)$.  Setting   $(z,\mu,y)=(z^*(\ii),\mu^*(\ii),y^*(\ii))$ with $\ii=\II(\m)$, we find the sought $C^1$-paratangency with $\S_0$. 

This illustrates the main idea: the effects of the  finitely many $\eps$-perturbations  in \eqref{eq:sketch:1} are blended through the combinatorics of the iterations of the maps $F_i$, so that the derivatives of the unstable leaves can approach  a continuum range of values. Consequently, the derivative of any sufficiently stationary family of folding manifolds  can be matched by that of a suitable unstable leaf.

In the proof of $C^K$-paratangencies with $K> 1$, the linear monomial  in \eqref{eq:sketch:1} should be replaced by the polynomial  given by  \eqref{poly2}; this formula is an adaptation for arbitrary contraction rate $A$ of the formula proposed by Berger for the case where the rate is close to 1.

The general case is much more difficult, even for $K=1$. Indeed, when the right-hand side of~\eqref{eq:sketch:4} depends on $z,\mu$ and $y$, it will also depend on the itinerary $\ii$ through the tangency point.  We will show that the derivatives at the tangency moment $t=t_0$ of the splitting distance $\nu^*_{-n}(t)$ between the preimages $\S_{-n,t}$ and $\ell^\u_{-n,t}$  satisfy $\p^k_t\nu^*(t_0)=(A+O(\rho))^{n}\cdot\p^k_t \nu^*_{-n}(t_0)$  and are uniformly bounded,  see Lemmas~\ref{lem:dist2} and~\ref{lem:paratan}. The vanishing of the derivatives then follows immediately. The proofs constitute the main technical part of this paper and will not be discussed in  this exposition of the main ideas.

\begin{rem}\label{rem:uncount}
As already suggested in our strategy, we in fact prove the existence of uncountably many paratangencies in Theorem~\ref{thm:main:paratan}. Let $\{\S_t\}$ and $\mathbf{U}$ be as in  Theorem~\ref{thm:main:paratan}, and let $\Lambda_t$ be the continuation of $\Lambda$ for a family in $\mathbf{U}$. For $t_0\in\t$, define
$$
\mathrm{PT}(\S_{t_0})=\{\ell^\u_t(\ii) : \ii\in \II_{t_0}(\{1,\dots,M\}^\mathbb{N})\}.
$$
Since the itinerary map is injective, this set contains uncountably many  unstable leaves that are pairwise distinct.
We will show that, by enlarging the arrays, for every $t_0\in\t$, there exists an uncountable subset $\mathrm{PT}'(\S_{t_0})$ of  $\mathrm{PT}(\S_{t_0})$ such that, for every $\ell^\u_t\in \mathrm{PT}'(\S_{t_0})$, the folding manifold $\S_{t_0}$ has a  $C^{r-2}$-paratangency  with $\ell^\u_{t_0}$ (see Lemma~\ref{lem:paratan} and Remark~\ref{rem:uncount2}). 
\end{rem}

\subsection{Organization of the paper}

In Section~\ref{sec:nofamily}, we introduce  nearly affine blender systems and use them to construct arrayed blenders.

In Section~\ref{sec:folding}, we introduce folding manifolds and the notion of splitting distance. We then establish the fundamental property of arrayed blenders: they produce symbolically recorded tangencies with folding manifolds. 

In Section~\ref{sec:paratangency}, we begin with an overview of the perturbation scheme for creating paratangencies and introduce the relevant notions. The remainder of the section is devoted to the proof of  our main technical result, Theorem~\ref{thm:paratan2}. The proof consists of three parts:   estimates for the backward iterations of the  splitting distances,  a comparison between iterated splitting distances associated with different unstable leaves, and an  induction argument completing the proof.

In Section~\ref{sec:sinks}, we first introduce a perturbation scheme to achieve locally non-splitting tangencies on the whole parameter set and use it to prove Theorem~\ref{thm:main:tangency}. We then combine Theorem~\ref{thm:main:tangency} with    classical results on the creation of sinks  to prove Theorem~\ref{thm:main:sinks}.

\noindent\textbf{Acknowledgments.}
We thank Pierre Berger for useful discussions.
The research of D.L. was  supported by the Science Fund Program for Excellent
Young Scientists (Overseas) and the New Cornerstone Science Foundation. The research of D.T. was supported by the Leverhulme Trust.

\noindent\textbf{AI declaration.}
The authors only used ChatGPT (OpenAI)  for language editing and improving the exposition of the computation in the appendix. All mathematics in this paper is due to the authors.

\subsection*{Notation}\label{sec:notation}
For a function $\pp$ with variables $v$ and parameters $t$, we either write either $\pp(v,t)$ or simply $\pp(v)$ when the parameter dependence is omitted. For a multi-index $k=(k_1,\dots,k_n)$,  we set $|k|=\sum |k_i|$.
For a vector-valued function $\pp=(\pp_1,\dots,\pp_m)$, we write 
$$
\p^k_v \pp =(\p^k_v \pp_1,\dots,\p^k_v \pp_m),\qquad
\p^k_v \pp_i = \dfrac{\p^{|k|}\pp_i}{\p v_1^{k_1},\dots,\p v_n^{k_n}}.
$$
When $|k|=1$ and there is no need to specify the component of $v$ with respect to which we differentiate, we simply write $\p_v \pp$ for $\p^k_v\pp$. We use the same notation for the derivatives with respect to $t $ and for the mixed derivatives.

Let $\|\cdot\|$ be the supremum norm. We define 
\begin{equation}\label{norms}
\begin{aligned}
\|\pp\|_{C^r}&=\sup_{t}\max\left\{ 
\|\p^k_v \pp(\cdot,t)\|:  0\leq |k|\leq r\right\},\\
\|\p_t\pp\|_{C^{r-1}}&=\sup_{t}\max\left\{ 
\|\p_t \p^k_v \pp(\cdot,t)\|:  0\leq |k|\leq r-1\right\},\\
\|\pp\|_{\C}&=\max\left\{ 
\|\p^{k_1}_t\p^{k_2}_v \pp\|: 0\leq|k_1|\leq K,\;|k_1|+|k_2|\leq r\right\},\\
\|\p_t \pp\|_{\Coo}&=\max\left\{ 
\|\p^{k_1}_t\p^{k_2}_v \pp\|: 1\leq |k_1|\leq K,\; |k_1|+|k_2|\leq r\right\}.
\end{aligned}
\end{equation}
For finitely many functions $\pp_1,\dots,\pp_n$, we write
$$
\|\pp_1,\dots,\pp_n\|:=\max\{\|\pp_1\|,\dots,\|\pp_n\|\},
$$ 
where $\|\cdot\|$ can   be any of the above norms.

\section{Nearly affine blender system and arrayed  blenders}\label{sec:nofamily}

In this section, we introduce  nearly affine blender systems, which form the basis for
the constructions in this paper, and then use them to define arrayed blenders.

\subsection{Nearly affine blender systems}\label{sec:NABS}

Nearly affine blender systems were first found near a heterodimensional cycle in \citep{LiTur:24}, and then formulated in  \citep{Li:24b}. Below we use a slightly different definition, where the scaling parameter  in  \citep{Li:24b} is removed.

Let $U_i$ $(i\in\mathbb{N})$ be disjoint closed subsets of the  unit cube  $\Pi=[-1,1]^d\subset \mathbb{R}^d$ for some integer $d\geq 3$, and let $F_i:  U_i\to \Pi$ be $C^r$ diffeomorphisms onto their images such that   $F_i(U_i)$ are pairwise disjoint.

\begin{defi}[Nearly-affine blender systems]\label{defi:NBS}
 The family $\F=\{F_i\}_{i\in\mathbb{N}}$ is called  a {\em center-stable nearly-affine blender system  (cs-NABS)} if every map $F_i$  can be associated with a map $F^\times_i:\Pi\to \inte \Pi$, called the {\em cross-form} of $F_i$, such that for any point
$$
(x, y,z)\in[-1,1]\times[-1,1]^{d_\u}\times[-1,1]^{d_{\ss}}=\Pi,\qquad 1+d_\u+d_{\ss}=d,
$$
 one has $(\bar x,\bar y,\bar z)=F_i(x,y,z)$ if and only if $(\bar x, y,\bar z)=F^\times_i(x,\bar y,z)$, and the map $F^\times_i$ has the form
\begin{equation}\label{eq:cross}
\begin{aligned}
\bar x &= \a x +  \b_i +\psi_{i,1}(x,\bar{y},z), \\
y &= \psi_{i,2}(x,\bar{y},z), \qquad
\bar z = \psi_{i,3}(x,\bar{y},z),
\end{aligned}
\end{equation}
where $ \psi_{i,j}$   are $C^r$ functions defined on $\Pi$, and the following conditions are satisfied:
\begin{enumerate}[nosep] 
\item[(\setword{S1}{word:S1})] $\a$ is some constant with $|\a|\in (0,1)$,
\item[(\setword{S2}{word:S2})]  the set  of constants $ \b_i$ $(i\in\mathbb{N})$ is dense in $[-b,b]$ for some $b>0$, and
\item[(\setword{S3}{word:S3})] there exists $\rho\in (0,1-|A|)$  such that   
\begin{equation}\label{normI}
 \|\psi_{i,1}\|_{C^{r}}<\rho,\qquad \|\p\psi_{i,j}\|_{C^{r-1}}<\rho,\qquad i\in \mathbb{N},\; j=2,3.
\end{equation}
\end{enumerate}
The family $\F$   is called a {\em center-unstable nearly-affine blender system (cu-NABS)} if its inverse is a cs-NABS with center multiplier $A^{-1}$. 
When $\a$ and $\rho$ are specified, we also call $\F$ an {\em $(\a,\rho)$-NABS} and denote it by $\F_{\a,\rho}$.
\end{defi}

\begin{defi}[Diffeomorphisms with NABS]\label{defi:NABSdiff}
We say that a diffeomorphism $f$ of a manifold $\mathcal{M}$ of dimension $d\geq 3$ has an NABS $\F$ if the associated maps $F_i$ are given by iterations of $f$. That is, there exist a chart $\pp:\mathcal{M}\supset U\to \mathbb{R}^d$ with $\Pi\subset\pp(U)$, a sequence of disjoint closed subsets $U_i$ of $\Pi$ and a sequence of positive integers $n_i$ such that    the family of maps
$
F_i=(\pp\circ f^{n_i}\circ\pp^{-1})|_{U_i}
$
is an NABS, where  $n_i$ is the first return time to $\hat\Pi:=\pp^{-1}(\Pi)$ of every point of $\pp^{-1}(U_i)$.
\end{defi}

It is easy to see that, for all sufficiently small $\rho$, if $f$ has an $(\a,\rho)$-NABS, then  $f^{-1}$ has an $(\a^{-1},C_\a\cdot \rho)$-NABS, where $C_\a$ depends only on $\a $  and the regularity $r$. Indeed,    expressing $x$ as a function of $(\bar x,\bar y, z)$ from the first equation of \eqref{eq:cross} and substituting the result into the remaining equation, yields
\begin{equation}\label{eq:cross-}
\begin{aligned}
x &= \a^{-1} \bar x -\a^{-1} \b_i + \xi_{i,1}(\bar x,\bar{y},z), \\
y &=\xi_{i,2}(\bar x,\bar{y},z), \qquad
\bar z = \xi_{i,3}(\bar x,\bar{y},z),
\end{aligned}
\end{equation}
where 
\begin{equation}\label{xi-est}
\|\xi_{i,1}\|_{C^r}<C_\a\cdot \rho,\qquad
\|\p\xi_{i,j}\|_{C^{r-1}}<C_\a\cdot \rho,\qquad i\in \mathbb{N},\; j=2,3.
\end{equation}
As a result,  if $f$ has a a cu-NABS, then  $f^{-1}$ has a cs-NABS.

 Denote by $(dx,dy,dz)$ the  vectors in the tangent spaces of $\Pi$, and consider the following 
cone fields on $\Pi$:
\begin{equation}\label{eq:cone}
\begin{aligned}
\mathcal{C}^{\u}&=\{(dx,dy,dz):|dx|+\|dz\|< |dy|\},\\
\mathcal{C}^{\s}&=\{(dx,dy,dz):\|dy\|<|dx|+\|dz\|\},\\
\mathcal{C}^{\ss}&=\{(dx,dy,dz):|dx|+\|dy\|< \|dz\|\}.
\end{aligned}
\end{equation} 
  By a direct computation using \eqref{eq:cross}  and \eqref{word:S3} (see e.g. \citep[Lemma 3.1]{LiTur:24}),   one can show that there exists $\rho_\mathrm{hyp}>0$  depending only on $A$ such that the above cone fields are invariant for any cs-NABS $\F_{A,\rho}$ with $\rho<\rho_\mathrm{hyp}$ in the sense that, for any points $P\in \Pi $ and $\bar P=F_{i}(P) \in \Pi$,
\begin{itemize}[nosep]
\item $\mathcal{C}^\u$ is forward-invariant:  $\mathcal{C}^\u_P$ is mapped strictly inside $\mathcal{C}^\u_{\bar P}$ by the differential $D F_{i}$,
\item $\mathcal{C}^\s$ and $\mathcal{C}^{\ss}$ are backward-invariant:  $\mathcal{C}^{\s/\ss}_{\bar P}$ is mapped strictly inside $\mathcal{C}^{\s/\ss}_{P}$ by $D F_{i}^{-1}$, and
\item vectors in $\mathcal{C}^{\u}$ are uniformly expanded by $D F_{i}$ and vectors in $\mathcal{C}^{\s}$ are uniformly contracted by $D F_{i}$.
\end{itemize}

\subsubsection*{Standing assumption.}
We consider only a cs-NABS $\F_{\a,\rho}$ with $\a\in (0,1)$ and $\rho\in (0,\rho_\mathrm{hyp})$. It will be clear from the proofs that all results in Sections~\ref{sec:nofamily} and~\ref{sec:paratangency} hold also when $\a\in (-1,0)$.  When there is no need to specify $\a$ and $\rho$, we simply write $\F$.

We call any finite subset $\I\subset \mathbb{N}$  an {\em index set} of $\F$, and define
\begin{equation}\label{g}
F_\I:\bigcup_{i\in \I} \dom(F_{i})\to \Pi:F_\I(x,y,z)=F_{i}(x,y,z) \mbox{ if }(x,y,z)\in \dom(F_{i}).
\end{equation}
Since $F_{i}^\times$ takes $\Pi$ into $\Pi$ by definition and is a contraction by \eqref{word:S3},  it  follows from a fixed point lemma on the product of metric spaces (see e.g. \citep[Theorem 6.2]{Shi:67}) that the locally maximal set of $F_\I$ in $\Pi$ is in one-to-one correspondence with the set of two-sided sequences on $\card (\I)$ symbols.  This together with the existence of the cone fields $\mathcal{C}^\s$ and $\mathcal{C}^\u$   immediately gives the following
\begin{lem}\label{lem:hyp}
For any index set $\I$ of $\F$, the map $F_\I$ defined by \eqref{g} has  a  hyperbolic basic set $\Lambda(\I)=\bigcap_{n\in\mathbb{Z}}F_\I^n(\Pi)$.
\end{lem}

\subsubsection{NABS near a heterodimensional cycle}\label{sec:hdctonabs}

In \citep{LiTur:24}, a heterodimensional cycle refers to the union of four orbits:  the two of the two involved saddles $O_1$ and $O_2$, a fragile heteroclinic orbit in the non-transverse intersection $W^\u(O_1)\cap W^\s(O_2)$ (assuming $\ind(O_1)<\ind(O_2)$), and   a robust heteroclinic orbit $\Gamma^1$ in the transverse intersection $W^\s(O_1)\cap W^\u(O_2)$. In the case where a generic cycle has a real-center, the center is either contracting or expanding; the contraction/expansion rate  is completely determined by the position of $\Gamma^1$ and  the transition map along it (i.e., an iteration of $f$ taking a small neighborhood of a point in $\Gamma^1\cap W^\u_\loc(O_2)$  to a small neighborhood of a point in $\Gamma^1\cap W^\s_\loc(O_1)$). 
See Condition 4.1 in \citep[Section~2.3]{LiTur:24} for a precise description. 

\begin{lem}\label{lem:hdctonabs}
Let $f\in \diff^r(\M)$, $2\leq r<\infty$, have a coindex-1 heterodimensional cycle.  For any $C^r$-neighborhood $\mathcal{U}$ of $f$, the following holds for all sufficiently small $\rho>0$.
\begin{itemize}[nosep]
\item In the real-center case, there exists  $A$  satisfying $|A|\in (0,1)$ when the center is contracting and $|A|\in (1,\infty)$ when it is expanding,  such that    $\mathcal{U}$ contains a    map $g$  with  an $(A,\rho)$-NABS. 
\item In the complex-center case, there exist $A_1$ and $A_2$ satisfying $|A_1|\in (0,1)$ and  $|A_2|\in (1,\infty)$ such that  $\mathcal{U}$ contains a map $g$ having simultaneously an $(A_1,\rho)$-NABS and an $(A_2,\rho)$-NABS. 
\end{itemize}
Moreover, given any finite collection of hyperbolic sets obtained from the above NABS as in Lemma~\ref{lem:hyp}, up to a further arbitrarily $C^r$-small perturbation of $g$, each of these sets is homoclinically related to the saddle of the cycle having the same index.
\end{lem}

\begin{proof}
Consider a family $\hat\F$ of maps $\hat F_i$ such that, instead of \eqref{eq:cross}, the associated cross-forms $\hat F_i^\times$ satisfy
\begin{equation}\label{eq:cross_original}
\begin{aligned}
\bar x &= \a x + \hat \b_i + \hat\psi_{i,0}(x) + \hat\psi_{i,1}(x,\bar{y},z), \\
y &= \bar y_i+\hat\psi_{i,2}(x,\bar{y},z), \qquad
\bar z = z_i+\hat\psi_{i,3}(x,\bar{y},z),
\end{aligned}
\end{equation}
where \eqref{word:S1} still holds but \eqref{word:S2} and \eqref{word:S3} are replaced by 
\begin{enumerate}[nosep] 
\item[(\setword{S2'}{word:S2'})]  the set $\{\hat \b_i\}_{i\in\mathbb{N}}$ is dense in $[-b',b']$ for some $b'\in (0,1]$, and
\item[(\setword{S3'}{word:S3'})]  $\hat \psi_{i,0}$ and $\hat \psi_{i,j}$ $(j=1,2,3)$ are $C^r$ functions defined on $[-1,1]$ and $\Pi$, respectively, satisfying
\begin{alignat*}{2}
&\hat\psi_{i,0}=O(x^2)+O(|\hat\b_i x|),
&&\qquad \|\hat\psi_{i,0}\|_{C^r}=O(1),\\
&\|\hat\psi_{i,1}\|_{C^r}=O(\delta^2)+\oi,
&&\qquad \|\p\hat\psi_{i,j}\|_{C^{r-1}}=\oi,\qquad j=2,3.
\end{alignat*}
\end{enumerate}

For $\delta\in (0,b')$, denote 
$$
\Pi_\delta = [-\delta,\delta]\times[-1,1]^{d_\u}\times[-1,1]^{d_{\ss}}\subset\Pi.
$$ 
Fix $0<b<1-|A|$. For each sufficiently small $\delta>0$, we pass to a subsequence of $\hat F_i$ consisting of those satisfying $|\hat B_i|<b\delta$. We then have
$\hat F_i(U_i\cap \Pi_\delta) \subset \Pi_\delta$ for $\hat F_i\in \hat\F$,
where $U_i$ are the domains of $\hat F_i$. Define
$$
\hat F_{i,\delta}:=\eta_\delta^{-1}\circ \hat F_i|_{U_i\cap \Pi_\delta}\circ \eta_\delta,
$$
 where $\eta_\delta:\Pi\to\Pi_\delta$ is the scaling defined by $(x,y,z)\mapsto (\delta x,y,z)$.
The maps $\hat F_{i,\delta}$ are associated with the cross-forms $\hat F^\times_{i,\delta}:\Pi\to \Pi, (x,\bar{y},z)\mapsto (\bar x,y,\bar z)$ given by the same form as \eqref{eq:cross}, where \eqref{word:S2} and \eqref{word:S3} are replaced by
\begin{enumerate}[nosep] 
\item[(\setword{S2''}{word:S2''})]  the set $\{\b_i=\delta^{-1}\hat \b_i\}_{i\in\mathbb{N}}$ is dense in $[-b,b]$ for some $b\in (0,1]$, and
\item[(\setword{S3''}{word:S3''})]  the functions $\psi_{i,j}$  $(j=1,2,3)$ satisfy
\begin{equation*}
 \|\psi_{i,1}\|_{C^{r}}=O(\delta)+\delta^{-1} \cdot\oi,\quad 
 \|\p\psi_{i,j}\|_{C^{r-1}}=O(\delta)+\delta^{-1} \cdot\oi,\quad 
 i\in \mathbb{N},\; j=2,3.
\end{equation*}
\end{enumerate}

The  family $\{\hat F_{i,\delta}\}_{i\in\mathbb{N}}$ is the NABS defined in \citep{Li:24b}.  
It is clear that, for any $\rho>0$, there exist $\delta_0>0$ and an decreasing function $N(\delta):\mathbb{R}\to\mathbb{N}$ such that  the subfamily $\{\hat F_{i,\delta}\}_{i\geq N(\delta)}$ for any $\delta<\delta_0$ is an $(A,\rho)$-NABS of Definition~\ref{defi:NBS}. 
Lemma~\ref{lem:hdctonabs} then follows from \citep[Theorem~5.6]{Li:24b} and, in the real-center case, \citep[Proposition~5.2]{LiTur:24}.
Indeed, for each NABS, these results give the sought homoclinic relation between a blender obtained from it and the saddle of the same index. This blender and the chosen hyperbolic sets obtained from the same NABS belong to a common hyperbolic basic set by Lemma~\ref{lem:hyp} applied to the union of their index sets. 
\end{proof}

\begin{rem}
By \citep[Lemma A.2]{Li:24b},  the conclusion in the complex-center case  in fact holds for any given $A_1$ and $A_2$ with $|A_1|\in (0,1)$ and $|A_2|\in (1,\infty)$.
\end{rem}

\subsection{ss-Discs and unstable leaves}\label{sec:leaves}

\begin{lem}\label{lem:ssdiscEST}
There exists a constant $C>0$ depending on $\a$ such that, for every sufficiently small $\rho$,
if a submanifold $S$ of $\Pi$ has a defining function of the form
\begin{equation}\label{eq:ssdisc}
(x,y)=(x^\s(z),y^\s(z)),\qquad z\in[-1,1]^{d_\ss},
\end{equation}
where
\begin{equation}\label{ssdiscEST}
\|\p_z^k (x^\s, y^\s)\|<C \rho,\quad |k|=1,\dots,r,
\end{equation}
then the preimage of $S$  by any $F_i$  is given by a function of the same form as \eqref{eq:ssdisc}, which still satisfies \eqref{ssdiscEST}.
\end{lem}

\begin{proof}
 For two points  $(\bar x,\bar y,\bar z)\in S$ and $(x,y,z)\in F^{-1}_i(S)$, it holds that $(\bar x,\bar y,\bar z)=F_i(x,y,z)$ if and only if   \eqref{eq:cross-} is satisfied. By assumption, $S$ is given by  $\bar x = x^\s(\bar z)$ and $\bar y = y^\s(\bar z)$. Combining these equations with the $\bar z$-equation in \eqref{eq:cross-} and using~\eqref{ssdiscEST}, yields $ 
\bar x= \hat x^\s(z)$ and $
\bar y = \hat y^\s (z)$  satisfying $\|\p_z^k (\hat x^\s,\hat y^\s)\|=O(\rho^2)$.
Substituting these expressions for $\bar x$ and $\bar y$ into the $x$- and $y$-equations in \eqref{eq:cross-}, we obtain 
\begin{equation*}
\begin{aligned}
x &= \a^{-1} \hat x^\s(z) -\a^{-1} \b_i + \xi_{i,1}(\hat x^\s(z),\hat y^\s(z),z)=:x^\s_{-1}(z), \\
y &=\xi_{i,2}(\hat x^\s(z),\hat y^\s(z),z)=:y^\s_{-1}(z),
\end{aligned}
\end{equation*}
where 
$$
\|\p_z^k (x^\s_{-1},y^\s_{-1})\|=C_\a \cdot\rho+O(\rho^2),\qquad |k|=1,\dots,r.
$$
Thus, the claim holds with any $C>C_\a$ for all sufficiently small $\rho$.
\end{proof}

\begin{rem}\label{rem:createfold}
By the same computation, we find that if $S$ satisfies $\|\p_z^k (x^\s, y^\s)\|<C' $ then its backward iterate satisfies $\|\p_z^k (x^\s_{-1},y^\s_{-1})\|=C_\a \cdot\rho+O(C'\rho)$. Thus for any manifold of the form \eqref{eq:ssdisc} with bounded derivatives, some backward iterate of it will satisfy \eqref{ssdiscEST}.
\end{rem}

\begin{defi}[ss-Discs]\label{defi:ssdisc}
For all sufficiently small $\rho$ such that Lemma~\ref{lem:ssdiscEST} holds, a $d_{\ss}$-dimensional manifold $S$ is called an  {\em ss-disc of $\F_{\a,\rho}$} if its defining function has the form \eqref{eq:ssdisc}  and satisfy \eqref{ssdiscEST}.
\end{defi}

The existence of the cone field  $\mathcal{C}^\u$ implies that, at each point of $\Lambda(\I)$, there exists a uniquely defined  unstable leaf  $\ell^\u$ of the form
\begin{equation}\label{eq:uleaf}
(x,z)=(x^\u(y),z^\u(y)), \qquad y\in [-1,1]^{d_\u}.
\end{equation}
The unstable leaves form a  fibration that is forward-invariant by  $F(\I)$.
There is a one-to-one correspondence between  the leaves
 $\ell^{\u}$ and one-sided infinite codes $\ii=(i_n)_{n\geq 1}$, where $i_n\in \I$, such that $\ell^{\u}(\ii)\subset  F_{i_{1}}\circ \dots\circ F_{i_{n}}(\Pi)$ for each $n\in\mathbb{N}$. 
 Indeed,   take an arbitrary $C^r$ submanifold $\hat\ell^{\u}_n\subset F^{-1}_{i_{n}}\circ \dots\circ F^{-1}_{i_{1}}(\Pi)$ that  is tangent to the cone field $\mathcal{C}^{\u}$. Then, an application of the contraction mapping principle yields 
 \begin{equation*}\label{eq:sslim}
 \ell^{\u}(\ii)=\lim_{n\to +\infty}F_{i_{1}}\circ \dots\circ F_{i_{n}}(\hat\ell^{\u}_n). 
 \end{equation*}
Since the maps $F_i$ are $C^r$, the convergence is in the $C^r$ topology.  For a detailed argument, see e.g. \citep[Section~6.2]{KatHas:95}.

\begin{lem}\label{lem:leavesEST}
There exists a constant $C>0$ depending on $\a$ such that, for all sufficiently small $\rho$,
the defining function \eqref{eq:uleaf} for any unstable leaf $\ell^\u$ satisfies
\begin{equation}\label{leavesEST}
\|\p_y^k (x^\u,z^\u)\|<C \rho,\quad |k|=1,\dots,r.
\end{equation}
\end{lem}

\begin{proof}
By the preceding discussion, it suffices to show that the image  by any $F_i\in \F_{\a,\rho}$ of any manifold given by \eqref{eq:uleaf} has the same form as  \eqref{eq:uleaf}, which still satisfies \eqref{leavesEST}.   
By \eqref{eq:uleaf} and the $y$-equation in \eqref{eq:cross}, we find $x=\hat x^\u(\bar y)$ and  $z=\hat z^\u(\bar y)$, satisfying $\|\p_{\bar y}^k (\hat x^\u,\hat z^\u)\|= O(\rho^2)$. Substituting these expressions into the remaining equations in \eqref{eq:cross}, yields
\begin{equation*}
\begin{aligned}
\bar x &= \a \hat x^\u(\bar y) + \b_i + \psi_{i,1}(\hat x^\u(\bar y),\bar y,\hat z^\u(\bar y))=:x^\u_{1}(\bar y), \\
\bar z&=\psi_{i,3}(\hat x^\u(\bar y),\bar y,\hat z^\u(\bar y))=:z^\u_{1}(\bar y).
\end{aligned}
\end{equation*}
Thus, for any $C>1$, one has $\|\p_{\bar y}^k (x_{1}^\u, z_{1}^\u)\|\leq \rho+O(\rho^2)<C\rho$ for all sufficiently small $\rho$.
\end{proof}

\subsection{Index sets with the covering property}\label{sec:blender}
In this section, we construct an index set such that  the corresponding hyperbolic set given by Lemma~\ref{lem:hyp} satisfies the so-called covering property (see Lemma~\ref{lem:V^B} below).

Let $b$ as in \eqref{word:S2}.  Take any $x^\bb\in (0,b)$ and denote $\X^\bb:=[-x^\bb,x^\bb]$. We define the {\em base} of the unit cube $\Pi$ as 
\begin{equation}\label{Pi^b}
\Pi^\bb = \X^\bb \times [-1,1]^{d_\u}\times [-1,1]^{d_{\ss}}.
\end{equation}
Denote $V_i:=F_{i}(\Pi)$ and $V^\bb_i := F_{i}(\Pi^\bb)$.
We say that an ss-disc $S$ {\em crosses} $\Pi^\bb$ if
$$
S\subset (-x^\bb,x^\bb)\times(-1,1)^{d_\u}\times[-1,1]^{d_\ss}.
$$
We say that $S$ {\em crosses} $V_i^\bb$ if $F_i^{-1}(S\cap V_i^\bb)$ is an ss-disc crossing $\Pi^\bb$.

Divide the interval $\X^\bb$ into 
\begin{equation}\label{N}
Q-1=\floor{2 \a^{-1}}+2
\end{equation}
subintervals with equal length. We denote the endpoints by $x_1,\dots,x_{Q}$ in increasing order with $x_1=-x^\bb$ and $x_{Q}=x^\bb$, and add two auxiliary points $x_{0}=-x^\bb-2x^\bb/(Q-1)$ and $x_{Q+1}=x^\bb+2x^\bb/(Q-1)$.

\begin{lem}\label{lem:V^B}
For any fixed $x^\bb\in (0,b)$, the following holds for every sufficiently small $\rho$. 
For any $N>0$, one can find an  index set $\I'=\{i_1,\dots,i_Q\}$, where $i_q>N$,
 such that, for any ss-disc $S$ of $\F_{\a,\rho}$ given by   $(x,y)=(x^\s(z),y^\s(z))$, if $x^\s(z_0)\in (x_{q-1},x_{q+1})$ for some $z_0\in [-1,1]^{d_\ss}$ and $q\in\{1,\dots,Q\}$, then $S$ crosses   $V^\bb_{i_q}$; in particular, the  preimage $F^{-1}_{i_q}(S\cap V^\bb_{i_q})$ is an   ss-disc crossing $\Pi^\bb$.
\end{lem}

\begin{proof}
Note that, in order to have an ss-disc $S$ cross $V^\bb_i$, it suffices to check that 
$$
x^\s([-1,1]^{d_{\ss}})\subset
(\b_i-\a x^\bb+\|\psi_{i,1}\|,\b_i+\a x^\bb-\|\psi_{i,1}\|).
$$
So, it further suffices to check
$$
x^\s(z_0)\in  (\b_i-\a x^\bb+\|\psi_{i,1}\|+\Delta_x(S),\b_i+\a x^\bb-\|\psi_{i,1}\|-\Delta_x(S)),
$$
where $\Delta_x(S):= \max_{z_1,z_2\in[-1,1]^{d_{\ss}}}|x^\s(z_1)-x^\s(z_2)|$. 

Now let $x^\s(z_0)\in (x_{q-1},x_{q+1})$ for  some $q\in\{1,\dots,Q\}$.
Note that  $\|\psi_{i_q,1}\|<\rho$ by  \eqref{normI} and $\Delta_x(S)=O(\rho)$ by Definition~\ref{defi:ssdisc}, and this estimate is uniform for all  ss-discs $S$ of $\F_{\a,\rho}$. Therefore, to find arbitrarily large $i_q$ satisfying the conclusion of  the lemma, it is enough to show
that a fixed neighborhood of $[x_{q-1},x_{q+1}]$ is contained in $[\b_i-\a x^\bb,\b_i+\a x^\bb]$ for infinitely many $i$. Since $2x^\bb/(Q-1) < \a x^\bb$ by  \eqref{N}, and 
$$
[x_{q-1},x_{q+1}]=
[x_q - 2x^\bb/(Q-1), x_q+ 2x^\bb/(Q-1)],
$$
the existence of such $i$ follows from the density condition \eqref{word:S2}, which allows us to take a sequence of $\b_i$ that converge to $x_q$.
\end{proof}

\begin{rem}\label{rem:arrayed}
By the proof, we have $|\b_{i_q}-x_q|\to 0$  as $ N\to \infty$,
where $N$ is the lower bound for elements of $\I'$. By \eqref{eq:cross}, this shows that the $x$-coordinates of points of $F_{i_q}(\Pi^\b)$ lie in an interval whose center converges to $x_q$ as $N\to \infty$.
\end{rem}

\subsection{Arrayed blenders}\label{sec:arrayed}

Observe that for any index set  $\I'$ given by Lemma~\ref{lem:V^B}, one can always find another index set  $\I''$ that satisfies the same lemma with $\I'\cap\I''=\emptyset$. Therefore, we have

\begin{lem}\label{lem:arrayedindex}
For any integer $M\geq 1$,  there exist index sets $\I^m=\{i^m_{1},\cdots,i^m_{Q}\}$,  where $m=1,\dots,M$, such that $\I^{m_1}\cap \I^{m_2}=\emptyset$ for  $m_1\neq m_2$, and every $\I^m$ satisfies  Lemma~\ref{lem:V^B}  for all $\rho$ smaller than some constant $\rho_{\a,M}>0$, that is,  for any ss-disc $S:(x,y)=(x^\s(z),y^\s(z))$, if $x^\s(z_0)\in (x_{q-1},x_{q+1})$ for some $z_0\in [-1,1]^{d_\ss}$ and $q\in\{1,\dots,Q\}$, then, for every $m$,  the  preimage $F^{-1}_{i^m_q}(S\cap V^\bb_{i^m_q})$ contains an   ss-disc crossing $\Pi^\bb$.
\end{lem}

\begin{defi}[Arrayed  blenders]\label{defi:arrayed}
Let $\I^m$   be given by   Lemma~\ref{lem:arrayedindex}, and denote
\begin{equation}\label{eq:imq}
\I:=\bigcup_{m=1}^M \I^m=\{i_q^m:1\leq m \leq M, 1\leq q\leq Q\}.
\end{equation}
 For $\rho<\rho_{\a,M}$, the hyperbolic basic set $\Lambda(\I)$ is called an {\em $M$-arrayed  blender} of the NABS $\F_{A,\rho}$. 
\end{defi}

An $M$-arrayed blender is associated with $Q\cdot M$ strips $V^m_{q}=F_{i^m_{q}}(\Pi^\b)$ with $i^m_{q}\in \I$.  
It is obvious from~\eqref{eq:cross} that all strips are ``vertical''  with full $y$-size. So,  each strip $V^m_{q}$ is determined by its $x$-position and $z$-position, which are indicated by the indices $q$ and $m$, respectively. By Remark~\ref{rem:arrayed}, for each fix $q$, the $x$-positions of $V^m_{q}$ are  close, so they form an {\em array} of $M$ strips, namely, $M$ different choices of inverse branches, and an $M$-arrayed blender has $Q$ arrays.

\section{Folding manifolds}\label{sec:folding}

In this section, we introduce folding manifolds for the NABS $\F_{\a,\rho}$. A folding manifold is the union of ss-discs  such that it has a parabola-like shape when projected along the strong-stable directions. We first show that every folding manifold can be iterated backwards by maps associated with an arrayed blender such that the preimages are again folding manifolds. Next, we estimate how the the distance between the folding manifold and an unstable leaf of an arrayed blender changes with iteration. Finally, we deduce   that every folding manifold has a quadratic tangency with some unstable leaf.

\subsection{Itineraries}\label{sec:itineraries}
\begin{defi}[Folding manifolds]\label{defi:folding}
Fix any  $\fd>1$.  A submanifold $\mathcal{S}\subset \Pi^\bb$ of dimension $(d_{\ss}+1)$ is called a {\em  folding manifold} of  $\F_{\a,\rho}$ if
\begin{itemize}[nosep]
\item[(\setword{F1}{word:F1})] $\S=\bigcup_{\mu\in J}S_\mu$, where $J=[\mu^\l,\mu^\r]\subseteq [-1,1]$ and each $S_\mu$ is an ss-disc of $\F_{\a,\rho}$ that crosses $\Pi^\bb$. In particular, $\S$ is given by 
\begin{equation}\label{Sdefi}
\{x=x^\s(z,\mu),y=y^\s(z,\mu): (z,\mu) \in [-1,1]^{d_{\ss}}\times J\},
\end{equation}
where $(x^\s(\cdot,\mu),y^\s(\cdot,\mu))$  is the defining function for $S_\mu$,
\item[(\setword{F2}{word:F2})]  $\inf_z \min\{|\p_\mu x^\s(z,\mu^\l)|,|\p_\mu x^\s(z,\mu^\r)|\}>\sqrt{\rho}$ and $\p_\mu x^\s(z,\mu^\l)\cdot \p_\mu x^\s(z,\mu^\r)<0$,
\item[(\setword{F3}{word:F3})]  $\|\p_\mu x^\s\|<2\sqrt{\rho}$ and $\|\p_\mu y^\s\| <\rho$, 
\item[(\setword{F4}{word:F4})]  $\|\p_z\p_\mu (x^\s,y^\s)\| <\rho$, 
\item[(\setword{F5}{word:F5})] $\inf_{z,\mu} |\p^2_\mu x^\s(z,\mu)| > D$ and $|\p^2_\mu y^\s(z,\mu)|<\sqrt{\rho}|\p^2_\mu x^\s(z,\mu)|$.
\end{itemize}
\end{defi}

Conditions~\eqref{word:F2} and~\eqref{word:F5} say that the intersection 
$\S\cap\{z=\const\}$ has a parabola-like shape. Condition \eqref{word:F4} implies that  the shape does not change much when $z$ varies.

\begin{defi}[Itineraries of folding manifolds]\label{defi:foldingpre}
A sequence  $\ii=(i_n)_{n\geq 1}$ with $i_n\in \I$ is called an {\em itinerary of a folding manifold $\S=\bigcup_{\mu\in J}S_\mu$}  if there exists a sequence $\{J_n(\ii)\subseteq  J\}$ of nested closed intervals   such that, for any finite sequence $(i_1,\dots,i_n)$, the preimage $\S_{-n}(\ii):=F^{-1}_{i_n}\circ\dots\circ F^{-1}_{i_1}(\bigcup_{\mu \in J_n(\ii)}S_\mu)$ is a folding manifold. We call $\S_{-n}(\ii)$ the {\em iterated folding manifolds}. We simply write $J_n$ and $\S_{-n}$ when there is no ambiguity. 
\end{defi}

Let   $\Lambda(\I)$  be an $M$-arrayed blender of $\F_{\a,\rho}$, where $\I=\bigcup \I^m=\{i^m_q\}$ is given by \eqref{eq:imq}.
Our goal is to  iterate  a folding manifold backwards by maps associated with $\I$, and hence obtain an itinerary $\ii=(i_n)\in\I^\mathbb{N}$ of $\S$. By the discussion following Definition~\ref{defi:arrayed}, it is equivalent to choosing the strips $V^{m_n}_{q_n}$ at each step and iterating $\S_{-n+1}\cap V^{m_n}_{q_n}$ by $F^{-1}_{i}$ with $i=i^{m_n}_{q_n}$.

For any integer $p>0$, we denote $\Sigma_p:=\{1,\dots,p\}^\mathbb{N}$.
\begin{defi}[Itineraries involving arrayed blenders]\label{defi:itiarray}
We call each sequence $\m=(m_n)\in \Sigma_M$  a {\em $z$-itinerary}. For a folding manifold $\S$ of $\F_{\a,\rho}$, we call a sequence $\q=(q_n)\in \Sigma_Q$  an {\em $x$-itinerary} of $\S$ if there exists a $z$-itinerary $\m$ such that $\ii(\m,\q):=(i^{m_n}_{q_n})\in \I^\mathbb{N}$ is an itinerary of $\S$.
\end{defi}

\begin{defi}[Closeness]\label{defi:N-close}
Let $\alpha$ and $\beta$ be two sets  of symbols. We say that two sequences $(a_n),(a'_n)\in \alpha^\mathbb{N}$ are {\em $N$-close} if $a_n=a'_n$ for $1\leq n\leq N$. We say that a map $\II: \alpha^\mathbb{N}\to \beta^\mathbb{N}$ {\em preserves  the order of closeness} if, for every $N$,  the sequences $\II((a_n))$ and $\II((a'_n))$ are $N$-close whenever $(a_n)$ and $(a'_n)$ are.
\end{defi}

\begin{prop}\label{prop:foldingarray}
For all sufficiently small  $\rho$,  every pair of a folding manifold $\S$ of $\F_{\a,\rho}$ and an $M$-arrayed blender $\Lambda(\I)$ defines  an itinerary map
\begin{equation*}\label{eq:II}
\II:\quad \Sigma_M \to \I^\mathbb{N},\quad \m\mapsto \ii(\m,\q(\m)),
\end{equation*}
where $\q(\m)$ is the $x$-itinerary of $\S$ corresponding to the $z$-itinerary $\m$. The map $\II$ is injective and preserves the order of closeness.
\end{prop}

This proposition follows from the following result.

\begin{lem}\label{lem:folding2}
The following holds for all sufficiently small $\rho$. For every folding manifold $\S=\bigcup_{\mu\in J}S_\mu$ and  for every $m\in [1,\dots,M]$, there exist  an integer $q$  and  a closed  interval $J_1 \subseteq J$ such that the preimage $\S_{-1}:=F_{i^m_q}^{-1}(\bigcup_{\mu\in J_1}S_\mu)$ is a  folding manifold.
\end{lem}

\begin{proof}
Let us first find the integer $q$ such that we can iterate $\S$ by $F_{i^m_q}^{-1}$.
\begin{claim}\label{claim:folding1}
There exists   $q$ such that, for each $\mu\in J$, the ss-disc $S_\mu$ crosses the  vertical strip $V^\bb_{i^m_q}=F_{i^m_q}(\Pi^\bb)$.
\end{claim}

\begin{proof}
Let $x_q$ be as in Lemma~\ref{lem:V^B} and denote $d=x_{q+1}-x_q$. Take any $z_0$ and $\mu_0$. Since  the intervals $(x_q-2d/3,x_{q}+2d/3)$ cover $\mathbb{X}^\bb$ and $\S\subset \Pi^\bb$, one has $x^\s(z_0,\mu_0)\in (x_q-2d/3,x_{q}+2d/3)$ for some $q\in\{1,\dots,Q\}$.
By \eqref{word:F3}, we have
$$\sup_{\mu_{1,2}\in J}|x^\s(z_0,\mu_1)-x^\s(z_0,\mu_2)| \leq 4 \sqrt{\rho}.$$
Thus, for all sufficiently small $\rho$, we have  $x^\s(z_0,\mu)\in (x_{q-1},x_{q+1})$
for every $\mu\in J$, and the claim follows from Lemma~\ref{lem:arrayedindex}.
\end{proof}

We continue to prove the lemma.
Let $i=i^m_q$ be given by the claim.
We next find   $F_i^{-1}(\S)$. Take points $(\bar x,\bar y,\bar z)\in \S$ and $(x,y,z)\in F_i^{-1}(\S)$.  They are related via~\eqref{eq:cross-}, i.e., one has $(\bar x,\bar y,\bar z)=F_i(x,y,z)$ if and only if  they satisfy \eqref{eq:cross-}.
By definition,   the equation of $\S$ is given by 
\begin{equation}\label{S_est:1}
\bar x = x^\s(\bar z,\mu)
\spc
\bar y = y^\s(\bar z,\mu).
\end{equation}
Since each fixed $\mu$ corresponds to an ss-disc, we have
$$
\|\p^k_{\bar z} (x^\s,y^\s)\|=O(\rho),\quad |k|=1,\dots,r.
$$
So, there exist $C^r$  functions
\begin{equation}\label{tantofold2}
\bar x=\hat x^\s(z,\mu)
\spc
\bar y = \hat y^\s (z,\mu),
\end{equation}
which solve the system consisting of   \eqref{S_est:1} and the $\bar z$-equation in \eqref{eq:cross-}. Using the estimates for $\p^k_{\bar z} (x^\s,y^\s)$ and those in \eqref{word:F4}, \eqref{word:F5} and \eqref{xi-est}, we find
\begin{equation}\label{S_est:1a}
\begin{aligned}
&\p_\mu \hat x^\s=\p_\mu x^\s+O(\rho^2)(|\p_\mu x^\s|+\|\p_\mu y^\s\|)
=\p_\mu x^\s+O(\rho^{5/2}),\\
&\p_\mu \hat y^\s=\p_\mu y^\s+O(\rho^2)(|\p_\mu x^\s|+\|\p_\mu y^\s\|)=
O(\rho),\\
&\p^2_\mu \hat x^\s=(1+O(\rho^2))\,\p^2_\mu  x^\s
+O(\rho^2)\,\p^2_\mu  y^\s+O(\rho^2)=(1+O(\rho^2))\,\p^2_\mu  x^\s+O(\rho^2),\\
&\p^2_\mu \hat y^\s=(1+O(\rho^2))\,\p^2_\mu  y^\s
+O(\rho^2)\,\p^2_\mu  x^\s+O(\rho^2)=O(\sqrt{\rho})\,|\p^2_\mu  x^\s|+O(\rho^2),\\
&\|\p_z\p_\mu (\hat x^\s, \hat y^\s)\|=O(\rho^2),
\end{aligned}
\end{equation}
where  the derivatives on the left-hand side are evaluated at $(z,\mu)$, and those on the right-hand side  are evaluated at $(\xi_{i,3}(\hat x^s,\hat y^s,z),\mu)$. 

Substituting  \eqref{tantofold2} into the $x$- and $y$-equations in \eqref{eq:cross-}, yields the equation for $\S_{-1}$ as
\begin{equation}\label{S_est:2}
\begin{aligned}
x &= x^\s_{-1}(z,\mu):= \a^{-1} \hat x^\s(z,\mu) -\a^{-1} \b_i + \xi_{i,1}(\hat x^\s(z,\mu),\hat y^\s( z,\mu),z), \\
y &=y^\s_{-1}(z,\mu):=\xi_{i,2}(\hat x^\s(z,\mu),\hat y^\s( z,\mu),z). 
\end{aligned}
\end{equation}
Using \eqref{S_est:1a} together with \eqref{word:F2}, \eqref{word:F3} and \eqref{xi-est}, we have for all sufficiently small $\rho$  that
\begin{equation}\label{S_est:3}
\begin{aligned}
&\p_\mu  x^\s_{-1}(z,\mu)=\a^{-1}\,\p_\mu x^\s(\xi_{i,3}(\hat x^s,\hat y^s,z),\mu)+O(\rho^\frac32),\qquad
\|\p_\mu  y^\s_{-1}\|<\rho/2,\\
&\inf_{z,\mu}|\p^2_\mu  x^\s_{-1}|\geq \inf_{z,\mu}|(\a^{-1}+O(\rho))\,\p^2_\mu  x^\s|+O(\rho^2),\\
&\p^2_\mu  y^\s_{-1}(z,\mu)=O(\rho)\,\p^2_\mu  x^\s(\xi_{i,3}(\hat x^s,\hat y^s,z),\mu) +O(\rho^2)=O(\rho)\, |\p^2_\mu x^\s_{-1}(z,\mu)|+O(\rho^2), \\
&\|\p_z\p_\mu (x^\s_{-1}, y^\s_{-1})\|=O( \rho^{3/2}).
\end{aligned}
\end{equation}

It is immediate from  \eqref{S_est:3} that, for all sufficiently small $\rho$, the preimage
$F^{-1}_i(\S)$  satisfies all the conditions in Definition~\ref{defi:folding}, except possibly the condition 
$\|\p_\mu x^\s_{-1}\|<2\sqrt{\rho}$ in \eqref{word:F3}. 
Since $\a^{-1}>1$ and $\p_z \p_\mu x^\s=O(\rho)$, one can find $C>1$ such that, for all sufficiently small $\rho$, the value of $\p_\mu  x^\s_{-1}(z,\mu)$ for any fixed $z$ runs an interval larger than $[-C\sqrt{\rho},C\sqrt{\rho}]$ when $\mu$ varies from $\mu^\l$ to $\mu^\r$. Since $\p_\mu x_{-1}^\s$ changes monotonically by \eqref{word:F5}, it follows that we can achieve $\|\p_\mu x^\s_{-1}\|<2\sqrt{\rho}$, without affecting \eqref{word:F2}, by taking a subinterval  $J_1\subset J$.
\end{proof}

\begin{rem}
By construction, the $q$ found in Claim~\ref{claim:folding1} is independent of $m$, but we will not use this fact. For our purpose, it suffices to know such $q$ exists.
\end{rem}

\begin{proof}[Proof of Proposition~\ref{prop:foldingarray}]
Given any $\m=(m_n)$, we can apply Lemma~\ref{lem:folding2} repeatedly to obtain the $x$-itinerary $\q=(q_n)$ corresponding to $\m$. 
Specifically, suppose that $q_N$ for $1\leq N\leq n$ are defined so that $\S_{-N} \subseteq F^{-1}_{i_N}(\S_{-N+1})$, where $i_N=i^{m_N}_{q_N}$ and $\S_0=\S$. Applying Lemma~\ref{lem:folding2} with $\I^{m_{n+1}}$ and $\S_{-n}$, we obtain $q_{n+1}$ such that   $F^{-1}_{i_{n+1}}(\S_{-n})$ with $i_{n+1}=i^{m_{n+1}}_{q_{n+1}}$ contains the desired iterated folding manifold  $\S_{-n-1}$.
In this way, we define the map $\m\mapsto \q(\m)$, and it preserves the order of closeness since $q_n$ is completely determined by $m_1,\dots,m_{n-1}$ (so in fact it increases the order of closeness by 1). 
This gives   the sought itinerary map  as  $\II: \m\mapsto \ii(\m,\q(\m))$, which preserves the order of closeness. It is injective since $\I^{m_1}\cap \I^{m_2}=\emptyset$ for $m_1\neq m_2$ by  Lemma~\ref{lem:arrayedindex}. 
\end{proof}

\subsection{Splitting distance  between a folding manifold and an unstable leaf}
\label{sec:dist}
In this section, we  show that the splitting distance between a folding manifold and an unstable leaf increases exponentially when one iterates the folding manifold and the leaf backwards (see Lemma~\ref{lem:dist0}). As a consequence, every folding manifold is tangent to an unstable leaf of the arrayed blender (see Proposition~\ref{prop:tangency}).

Let $\S$ be a folding manifold and $\ell^\u$ be an unstable leaf of a hyperbolic set $\Lambda(\I)$ defined by $(x,z)=(x^\u(y),z^\u(y))$. We define the {\em splitting distance} between them by the following procedure. First we 
translate $\ell^\u$ along the $x$-direction to obtain a ``center-unstable surface''. Specifically, since the first derivative of $x^\u$  is small by~\eqref{leavesEST},   the union over $\nu\in[-2,2]$ of the shifted leaves
\begin{equation}\label{L}
\ell^\u+\nu=\{(x,z)=(x^\u(y)+\nu,z^\u(y)): y\in [-1,1]^{d_\u}\}
\end{equation}
contains a piece that is a graph over $(x,y)\in[-x^\bb,x^\bb]\times [-1,1]^{d_\u}$. We denote this graph by $\mathcal{L}(\ell^\u)$, or simply $\mathcal{L}$ when there is no ambiguity.

The intersection
$\S\cap \L$ is a one-dimensional curve $c$.
Since $\L$ is parametrized by the coordinates $(y,\nu)$, the unstable
leaf $\ell^\u$ inside $\L$ is the hyperplane $\{\nu=0\}$, and $c$ is a parabola-like curve
by the definition of a folding manifold. Since we are interested in
non-transverse intersections between $\S$ and $\ell^\u$, we define the
splitting distance between $\S$ and $\ell^\u$ as the distance between the tip of the parabola $c$ and $\ell^\u$. 
\begin{defi}[Splitting distance]\label{defi:dist}
For any folding manifold $\S$  and any unstable leaf  $\ell^\u$, the {\em splitting distance} between them is the unique real number $\nu^*$ such that $\S$ intersects   $\ell^\u+\nu^*$ at exactly one point $p$, which corresponds to a quadratic tangency of $\S$ with $\ell^\u+\nu^*$.
\end{defi}

It is convenient to measure the distance in the coordinates where   $\ell^\u$ is straightened, i.e.,
\begin{equation}\label{diststrai}
x^\new = x- x^\u(y),\qquad z^\new = z-z^\u(y).
\end{equation}

\begin{lem}\label{lem:straighten}
For all sufficiently small $\rho$, any folding manifold $\S$ of $\F_{\a,\rho}$   
 keeps its form \eqref{Sdefi} in the  straightened coordinates \eqref{diststrai}, with the opposite signs in \eqref{word:F2}, and satisfies 
 \begin{equation}\label{dist00}
\| \p_{z} x^\s,\p_{z}\p_\mu x^\s, \p_{z} y^\s,\p_\mu y^\s\|=O(\rho), \qquad
\|\p_{\mu} x^\s\|=O(\sqrt{\rho}),\qquad
\inf_{z,\mu} |\p^2_{\mu} x^\s(z,\mu)|>1/2.
\end{equation}
\end{lem}

\begin{proof}
By \eqref{Sdefi}, a folding manifold $\S$ in the new coordinates is given by
\begin{equation}\label{diststrai1}
x= x^\s(z+z^\u(y),\mu) - x^\u(y),\qquad
y=y^\s(z+z^\u(y),\mu).
\end{equation}
 Using \eqref{word:F3}, \eqref{word:F4} and the estimates $\|\p_y z^\u\|=O(\rho)$ by Lemma~\ref{lem:leavesEST}, we express $y$ as a function of $(z,\mu)$, say  $ y=\hat y^\s(z,\mu)$, which satisfies
\begin{equation}\label{diststrai2}
\p^{k_1}_z \p^{k_2}_\mu \hat y^\s(z,\mu)=(1+O(\rho^2))\p^{k_1}_z \p^{k_2}_\mu   y^\s(z+z^\u(\hat y^\s),\mu)+O(\rho^3),\qquad   0\leq |k_1|+ k_2\leq  2.
\end{equation}

Substituting $y=\hat y^\s(z,\mu)$ into the first equation in \eqref{diststrai1}, yields
$$
x=x^\s(z+z^\u(\hat y^\s(z,\mu)),\mu) - x^\u (\hat y^\s(z,\mu))=:\hat x^\s(z,\mu).
$$
So, $\S$ in the straightened coordinates is given by $(x,y)=(\hat x^\s(z,\mu),\hat y^\s(z,\mu))$, having the same form as \eqref{Sdefi}.
By \eqref{leavesEST}, \eqref{diststrai2}  and the estimates  in Definition~\ref{defi:folding}, we have, for all sufficiently small $\rho$, that
\begin{equation}\label{diststrai3}
\begin{aligned}
&\p^{k_1}_z \p^{k_2}_\mu \hat x^\s(z,\mu)=(1+O(\rho^2))\,\p^{k_1}_z \p^{k_2}_\mu   x^\s(z+z^\u(\hat y^\s),\mu)  + O(\rho^2),\qquad  0<|k_1|+k_2,\;  |k_1|\leq 1,\; k_2\leq  1,\\
&\p^2_\mu \hat x^\s(z,\mu) =(1+O(\rho^2))\,\p^2_\mu   x^\s(z+z^\u(\hat y^\s),\mu) +O(\rho)\,\p^2_\mu \hat y^\s(z,\mu)+ O(\rho^2),
\end{aligned}
\end{equation}
which, together with the $y$-equation in \eqref{diststrai2} and \eqref{word:F5},  gives the lemma. 
\end{proof}

In the straightened coordinates, $\L=\{z=0\}$ and, by Lemma~\ref{lem:straighten},   $\S$ is still given by \eqref{Sdefi}. As a result, the intersection curve $c$ is given by  
\begin{equation}\label{nu}
\begin{aligned}
x= x^\s(0,\mu)=:\nu(\mu),\qquad  y=y^\s(0,\mu).
\end{aligned}
\end{equation}
Since the leaf $\ell^\u$ inside $\L$ is given by $\{x=0\}$,  the distance between the tip of $c$ and $\ell^\u$ is the $x$ value  at   the tip, i.e., at the solution  of 
\begin{equation}\label{eq:dnudmu}
0=\p_\mu \nu(\mu).
\end{equation}
Lemma~\ref{lem:straighten} ensures the existence of a  unique solution $\mu=\mu^*$ by continuity.

We call $\mu^*$ the {\em contact position} for the leaf $\ell^\u$.
The splitting distance is given by
\begin{equation}\label{nu*}
\nu^*:=\nu(\mu^*).
\end{equation}
Again by the last inequality in \eqref{dist00}, we have a quadratic tangency when $\nu^*=0$.

\subsection{Iterated splitting distances}\label{sec:iterdist}

\begin{defi}[Iterated splitting distances]\label{defi:distcode}
Let $\Lambda(\I)$ be an arrayed blender and $\ii=(i_n)\in \I^\mathbb{N}$ be an itinerary  of a folding manifold $\S$. For the unstable leaf $\ell^\u(\ii)$ realizing the itinerary $\ii$ (i.e., its code is $\ii$, see Section~\ref{sec:leaves}), we call the splitting distance between the backward iterate $\ell^\u_{-n}= F^{-1}_{i_n}\circ \dots\circ F^{-1}_{i_1}(\ell^\u)$ and the iterated folding manifold $\S_{-n}$  the {\em iterated splitting distance} (or simply \emph{iterated distance}) between $\ell^\u(\ii)$ and  $\S$,  denoted by $\nu_{-n}^*$, where $\nu^*_0:=\nu^*$ .
\end{defi}

\begin{lem}\label{lem:dist0}
 For  every folding manifold $\S$, every arrayed blender $\Lambda(\I)$ and every itinerary $\ii$ of $\S$, the iterated distances between $\S$ and the leaf $\ell^\u(\ii)$  satisfy
\begin{equation}\label{eq:nudecay}
\nu^*_{-n} = (\a+O(\rho)) \nu^*_{-n-1}.
\end{equation}
\end{lem}

Note that the iterated folding manifolds  $\S_{-n}$ of $\S$ and the backward iterates  $\ell^\u_{-n}$ of $\ell^\u$ all lie in the unit cube $\Pi$, so the distances $\nu^*_{-n}$ are uniformly bounded.  We thus have $\nu^*=0$ since $|\nu^*|<|(\a+O(\rho))^n\nu^*_{-n}|$ for any $n>0$ by
Lemma~\ref{lem:dist0}. Thus, when $M\geq 2$, the lemma shows the existence of uncountably many tangencies between $\S$ and the unstable leaves of the arrayed blender $\Lambda(\I)$:

\begin{prop}\label{prop:tangency}
Let $\S$ be any folding manifold and $\Lambda(\I)$ be  any arrayed blender, and let $\II_\S$ be the itinerary map given by Proposition~\ref{prop:foldingarray}.
For any $\ii \in \II_\S(\Sigma_M)$, the folding manifold $\S$ has a quadratic tangency with the unstable leaf $\ell^\u(\ii)$.
\end{prop}

\begin{proof}[Proof of Lemma~\ref{lem:dist0}]
We prove \eqref{eq:nudecay} for $n=0$; the computations for $n\geq 1$ are exactly the same.
 Let $\S_{-1}\subseteq F_i^{-1}(\S)$ be the folding manifold given by Lemma~\ref{lem:folding2} for some $i\in \I $. Recall that we denote  by $\ell^\u_{-1}$ the unstable leaf such that $F_i(\ell^\u_{-1})= \ell^\u$, and by $\nu^*_{-1}$ its splitting distance to $\S_{-1}$.

We use two sets of coordinates, $(x,y,z)$ for $\S_{-1}$ and $\ell^\u_{-1}$, and $(\bar x,\bar y, \bar z)$ for $\S$ and $\ell^\u$, which are related by \eqref{eq:cross}.  By Lemma~\ref{lem:leavesEST}, the unstable leaves $\ell^\u_{-1}$ and  $ \ell^\u$ are  given by $( x,z)=(x_{-1}^\u(y),z_{-1}^\u(y))$ and $(\bar x,\bar z)=(x^\u(\bar y),z^\u(\bar y))$, respectively. 
We straighten the coordinates by 
$$x^{\mathrm{new}}=x- x_{-1}^\u(y), \quad
 z^{\mathrm{new}}=z- z_{-1}^\u(y),\quad
  \bar x^{\mathrm{new}}=\bar x- x^\u(\bar y), \quad
  \bar z^{\mathrm{new}}=\bar z- z^\u(\bar y).$$
  
In the new coordinates, one has $\ell^\u_{-1}=\{x=0,z=0\}$ and $\ell^\u=\{\bar x=0,\bar z=0\}$.
Since the functions $ x_{-1}^\u, z_{-1}^\u,x^\u,z^\u$ satisfy~\eqref{leavesEST}, it is easy to check that relation \eqref{eq:cross} keeps the same form  with the same derivative 	estimates (possibly with a constant factor in front of $\rho$ in \eqref{normI}). 
 By Lemma~\ref{lem:straighten}, $ \S$ is given by $(\bar x,\bar y)=(x^\s(\bar z,\mu),y^\s(\bar z,\mu))$, satisfying \eqref{dist00} with $\p_{\bar z}$ and $\p_{\bar z}\p_\mu$ in place of $\p_{ z}$ and $\p_{ z}\p_\mu$.

By definition, $\hat \ell^\u_{-1}:=\{x=\nu^*_{-1},z=0\}$  is tangent to $\S_{-1}$ at some point $p=(\nu^*_{-1},y^*_{-1},0)$. Denote $\bar p:=F_i(p)=(\bar x^*_{-1},\bar y^*_{-1},\bar z^*_{-1})$. By \eqref{eq:cross}, we have
\begin{equation}\label{dist0a}
\bar x^*_{-1}=\a \nu^*_{-1} + \b_i+ \psi_{i,1}(\nu^*_{-1},\bar y^*_{-1},0),\qquad
\bar z^*_{-1}=\psi_{i,3}(\nu^*_{-1},\bar y^*_{-1},0).
\end{equation}
Since $\bar p$ also lies in $\S$, there is $\mu_{-1}^*$ such that   
\begin{equation}\label{eq:barp}
\bar x^*_{-1}=x^\s(\bar z^*_{-1},\mu_{-1}^*),\qquad 
\bar y^*_{-1}=y^\s(\bar z^*_{-1},\mu_{-1}^*).
\end{equation}
In what follows, we first express $x^\s(\bar z^*_{-1},\mu_{-1}^*)$ and $\p_\mu x^\s(\bar z^*_{-1},\mu_{-1}^*)$ in terms of $\nu^*_{-1}$, and then use them to establish the sought relation between $\nu^*_{-1}$ and $\nu^*$.

Let us first find  $x^\s(\bar z^*_{-1},\mu_{-1}^*)$. Since $F_i$ takes $\ell^\u_{-1}$ to $\ell^\u$,  relation \eqref{eq:cross} gives 
$
0=\b_i + \psi_{i,1}(0,\bar y,0)$ and 
$0=\psi_{i,3}(0,\bar y,0),
$
which implies
\begin{equation}\label{dist2}
 \psi_{i,1}(x,\bar y,0)=-\b_i+ O(\rho) x ,\qquad
\psi_{i,3}(x,\bar y,0)= O(\rho )x.
\end{equation}
Substituting  the above expression for $ \psi_{i,1}$ into the first equation in \eqref{dist0a}, we obtain
\begin{equation}\label{dist3}
x^\s(\bar z^*_{-1},\mu_{-1}^*)=(\a+O(\rho))\nu^*_{-1}.
\end{equation}

We proceed to compute $\p_\mu x^\s(\bar z^*_{-1},\mu_{-1}^*)$. 
By \eqref{dist0a} and \eqref{dist2}, we have
\begin{equation}\label{eq:derilost1}
\p_{\bar y} \bar x|_{(\nu^*_{-1},\bar y,0)}=\p_{\bar y}\psi_{i,1}|_{(\nu^*_{-1},\bar y ,0)}
=O(\rho)\nu^*_{-1},\quad
\p_{\bar y} \bar z|_{(\nu^*_{-1},\bar y,0)}=\p_{\bar y}\psi_{i,3}|_{(\nu^*_{-1},\bar y,0)}
=O(\rho)\nu^*_{-1}.
\end{equation}
This means that  the image  $F_i(\hat\ell^\u_{-1})$ is defined by an equation where $\bar x$ and $\bar z$ are functions of $\bar y$ satisfying
\begin{equation}\label{dist4}
d\bar x =O(\rho)\nu^*_{-1} \cdot d\bar y,\qquad
d\bar z =O(\rho)\nu^*_{-1} \cdot d\bar y.
\end{equation}
In particular, this holds at the tangency point $\bar p$.
Differentiating \eqref{eq:barp}, we obtain
\begin{equation}\label{dist4a}
d\bar x = \p_{\bar z} x^\s|_{\bar p} \cdot d\bar z+\p_{\mu} x^\s|_{\bar p} \cdot d\mu,\qquad
d\bar y = \p_{\bar z} y^\s|_{\bar p} \cdot d\bar z+\p_{\mu} y^\s|_{\bar p} \cdot d\mu.
\end{equation}
Since  $F_i(\hat\ell^\u_{-1})$ is tangent to $\S$ at $\bar p$, the system consisting of \eqref{dist4} and \eqref{dist4a} must have a non-zero solution $(d\bar x,d\bar y, d\bar z,d \mu)$.

Substituting the second equation in \eqref{dist4} into the second one in \eqref{dist4a}, yields $d\bar y =O(\rho)d\mu$. Combining this with the  expressions for $d\bar x$, yields
$$
O(\rho^2)\nu^*_{-1} \cdot d \mu= O(\rho^2)\nu^*_{-1}\cdot d\mu+ \p_\mu x^\s|_{\bar p}\cdot d\mu, 
$$
and hence 
\begin{equation}\label{dist4b}
\p_\mu x^\s(\bar z^*_{-1},\mu_{-1}^*)=\p_\mu x^\s|_{\bar p}=O(\rho^2)\nu^*_{-1}.
\end{equation}

By definition of the splitting distance, there is $\mu^*$ such that $\S$ is tangent to  $\{\bar x=\nu^*,\bar z=0\}$ at the point $(x^\s(0,\mu^*),y^\s(0,\mu^*),0)$, satisfying $x^\s(0,\mu^*)=\nu^*$ and $\p_\mu x^\s(0,\mu^*)=0$.
Using the Cauchy mean value theorem and \eqref{dist00}, we obtain
\begin{equation}\label{eq:cauchy}
\begin{aligned}
x^\s(0,\mu_{-1}^*) -x^\s(0,\mu^*)&=(\p_\mu x^\s(0,\mu_{-1}^*) -\p_\mu x^\s(0,\mu^*))
O(\|{\p_\mu x^\s}/{\p^2_\mu  x^\s}\|)\\
&=\p_\mu x^\s(0,\mu_{-1}^*)\cdot O(\rho^{1/2}).
\end{aligned}
\end{equation}

Now, by \eqref{dist00} and \eqref{dist2}, we have
\begin{align}
x^\s(\bar z^*_{-1},\mu_{-1}^*)- x^\s(0,\mu_{-1}^*) 
&=
O(\|\p_{\bar z}x^\s\|)\cdot\psi_{i,3}(\nu^*_{-1},\bar y^*_{-1},0)=O(\rho^2)\nu^*_{-1},\nonumber\\
\p_\mu x^\s(\bar z^*_{-1},\mu_{-1}^*)- \p_\mu x^\s(0,\mu_{-1}^*) 
&=
O(\|\p_{\bar z}\p_\mu x^\s\|)\cdot\psi_{i,3}(\nu^*_{-1},\bar y^*_{-1},0)=O(\rho^2)\nu^*_{-1}.\label{eq:derilost2}
\end{align}
Substituting \eqref{dist3} and \eqref{dist4b} into  these two equations, yields
$$
x^\s(0,\mu_{-1}^*) =(\a + O(\rho))\nu^*_{-1},\qquad
\p_\mu x^\s(0,\mu_{-1}^*) = O(\rho^2)\nu^*_{-1}.
$$
This together  with \eqref{eq:cauchy}  gives
\begin{equation}\label{dist6}
\nu^* =x^\s(0,\mu^*)= (\a + O(\rho))\nu^*_{-1},
\end{equation}
which completes the proof.
\end{proof}

\subsection{Arrayed blenders for diffeomorphisms and robust  tangencies}\label{sec:pertarrayed}

Let $f\in\diff^r(\M)$ have an NABS $\F_{\a,\rho}$. By Definition~\ref{defi:NABSdiff}, there exists a sequence  $\{n_i\}$ of positive integers such that, in some chart, $F_i=f^{n_i}|_{U_i} $ for $F_i\in \F_{\a,\rho}$, where $U_i=\dom F_i$. As a result, for any index set $\I$, the hyperbolic basic set $\Lambda(\I)$   of the map $F(\I)$ defined by \eqref{g} gives a hyperbolic basic set $\hat\Lambda(\I):=\bigcup_{i\in\I}\bigcup_{j=0}^{n_i-1} f^{j}(\Lambda(\I)\cap  U_i)$ of $f$, and we say that $\hat\Lambda(\I)$ is an arrayed blender of $f$ whenever $\Lambda(\I)$ is an arrayed blender as in Definition~\ref{defi:arrayed}. For simplicity, we will abuse notation by writing $\Lambda(\I)$ for $\hat\Lambda(\I)$.

Let  $\Lambda(\I)$  be an $M$-arrayed blender of $f$. 
For a diffeomorphism $g$ close to $f$, we define for each $ i\in\I$  the continuation $F_{i,g}$ of $F_i$ by
$
F_{i,g}:=g^{n_i}|_{U_{i,g}},
$
where $U_{i,g}$ is the connected component of $g^{-n_i}(\Pi)\cap\Pi$ corresponding to $U_i$.
The hyperbolic continuation $\Lambda_g(\I)$ of $\Lambda(\I)$ for $g$ is defined in the same way as $\Lambda(\I)$, by using $F_{i,g}$  instead of  $F_{i}$.

When $g$ is sufficiently $C^1$-close to $f$, the set $\Lambda_g(\I)$ obviously remains an $M$-arrayed blender (i.e., Lemma~\ref{lem:arrayedindex} holds); when the closeness is in $C^r$ with $r\geq 2$, the results involving folding manifolds in Sections~\ref{sec:itineraries}--\ref{sec:iterdist} also hold. Indeed, the cross-form  for each $F_{i,g}$ is still given by \eqref{eq:cross} with the same $\a$ and $\b_i$, and functions $\psi_{i,j}$, $j=1,2,3$, replaced by their perturbations  $\psi_{i,j,g}$, which remain $\rho$-small in the sense of \eqref{normI} for $i\in\I$ when $g$ is sufficiently close to $f$ in $C^r$. Thus, we have

\begin{lem}\label{lem:blenderperturb}
Let $f$ have an $M$-arrayed blender $\Lambda(\I)$ obtained from an NABS $\F_{\a,\rho}$. For all sufficiently small $\rho$, there exists a $C^r$ neighborhood $\mathcal U$ of $f$, which  depends on $\rho$, such that  the continuation $\Lambda_g(\I)$ for $g\in\mathcal{U}$ is an $M$-arrayed blender satisfying Proposition~\ref{prop:foldingarray} and Lemma~\ref{lem:dist0} for every folding manifold of $\F_{\a,\rho}$ and all unstable leaves of $\Lambda_g(\I)$.
\end{lem}

By this lemma, we can extend Proposition~\ref{prop:tangency} as follows.
\begin{prop}\label{prop:robutangency}
For all $g\in \mathcal{U}$ given by Lemma~\ref{lem:blenderperturb}, every folding manifold $\S$ of $\F_{\a,\rho}$ has a quadratic tangency with every unstable leaf of  $\Lambda_g(\I)$ that realizes an itinerary of $\S$.
\end{prop}

Note that the allowed itineraries of $\S$ are determined by the position of the fold after each iteration, so they are, in general, different for $f$ and $g\in \mathcal{U}$. As a result, the itinerary map $\II$ for $g$ is different from that for $f$. Hence,  $\S$ is  not guaranteed to be tangent to the continuation of the same unstable leaf of $\Lambda(\I)$  to which it was originally tangent.

\begin{rem}
The notion of an arrayed blender was first introduced in \citep{Li:24b} in a more  geometric setting to produce uncountably many $C^1$-robust tangencies between $W^\u(\Lambda)$ and a folding manifold. Here  we focus on the more special parabola-like folding manifolds, whose definition involves second order derivatives, and thus obtain $C^2$-robustness in Proposition~\ref{prop:robutangency}. 
\end{rem}

\subsection{Creation of folding manifolds}

\begin{lem}\label{lem:tantofold}
Let $f\in \diff^r(\M)$ have  an  NABS  $\F_{\a,\rho}$, and let $f$ have a saddle $O$ with a $(d^\ss+1)$-dimensional stable manifold $W^\s(O)$.
For all sufficiently small $\rho$, if $W^\s(O)$ has a tangency with $W^\u(\Lambda(\I))$, where $\Lambda(\I)$ is an arrayed blender of $\F_{\a,\rho}$, then there exist a map $g$ arbitrarily $C^r$-close to $f$, a
 connected piece  $W^\s$ of $W^\s(O_g)$, and an integer $n \geq 0$ such that $g^{-n}(W^\s)$ is a folding manifold of $\F_{\a,\rho}$. Here $O_g$ denotes the continuation of $O$ for $g$.
\end{lem}

\begin{proof}
Take a periodic point $P\in\Lambda(\I)$ whose orbit by $\{F_i\}$ lies in $\Pi^\bb$.
Since $\Lambda(\I)$ is a basic set, $W^\u(P)$ is dense in $W^\u(\Lambda(\I))$ (see \citep[Theorem~6.4.15]{KatHas:95}).
Hence, up to an arbitrarily $C^r$-small perturbation, we can assume that the tangency is between $W^\s(O)$ and $W^\u(P)$.
As a result, $W^\s(O)$ contains a piece $W^\s\subset\Pi^\bb$ that is tangent to $W^\u_\loc(P)$ at some point $Q$.

Let us work in the straightened coordinates \eqref{diststrai} where  $W^\u_\loc(P)=\{x=\const,z=0\}$.
We  perturb the tangency so that it becomes quadratic and the common tangent space $T_QW^\s\cap T_QW^\u_\loc(P)$ is one-dimensional. 
It follows that $W^\s$ can be parametrized by the $z$-coordinates and one of the components, say $y_j$, of the $y$-coordinates.
More specifically, we can find a cube $\Z\subseteq[-1,1]^{d_\ss}$ and an interval $\Y_j=[y_j^\l,y_j^\r]\subseteq[-1,1]$ such that $W^\s$ is given by
$$
(x,y_1,\ldots,y_{j-1},y_{j+1},\ldots,y_{d_\u})
    =w^\s(z,y_j),\qquad (z,y_j)\in\Z\times\Y_j,
$$
with $\p_{y_j}x|_Q=0$  and $\p_{y_j}^2x|_Q\ne0$, where for the latter we also make $T_Q W^\s$ be transverse to the sum of the $y$-directions and the $x$-direction in the above perturbation.
Setting $\mu=y_j$, we see that $W^\s$ has the form
$$
x=x^\s(z,\mu),\qquad y=y^\s(z,\mu),
$$
which is the same as \eqref{Sdefi}, with $\Z\times\Y_j$ in place of $[-1,1]^{d_\ss}\times J$.
Up to shrinking $\Z\times\Y_j$, we have
$$
\p_\mu x^\s(z,y_j^\l)\,\p_\mu x^\s(z,y_j^\r)<0,\qquad
\inf_{\Z\times\Y_j}|\p_\mu^2x^\s|>C>0.
$$
Below we show that $W^\s$ becomes a folding manifold after finitely many backward iterations.

Take the above perturbations sufficiently small so that the corresponding maps $F_i$ for $i\in\I$ still satisfy \eqref{word:S3}.
We  perform the same computation as in the proof of Lemma~\ref{lem:folding2} to compute $F_i^{-1}(W^\s)$.
The calculation leading to \eqref{S_est:3} shows that   $\p_\mu^2x^\s$ is multiplied by $\a^{-1}+O(\rho)$.
The $y$-equation in \eqref{S_est:2} gives $\|\p_\mu^2y^\s\|/|\p_\mu^2x^\s|=O(\rho)$ after sufficiently many returns.
Together with the $z$-derivative estimates of Lemma~\ref{lem:ssdiscEST}, this shows that 
A sufficiently late backward iterate $\widetilde W^s$ satisfies \eqref{ssdiscEST}, the second condition in \eqref{word:F2} and \eqref{word:F5}.

To fulfill \eqref{word:F1}, we may replace $\widetilde W^s$  by a further backward iterate which is defined for all $z\in [-1,1]^{d_\ss}$.  For the domain estimate we use \eqref{eq:cross-} in the original coordinates.
Note that $\widetilde W^s$ has a defining function  of the form \eqref{S_est:2},  whose domain is determined by  that of the intermediate functions $\hat x^\s$ and $\hat y^\s$ (see \eqref{tantofold2}). 
It is obvious from \eqref{eq:cross-} that their shared domain increase by a factor $C\rho^{-1}$ for some $C>0$ uniformly  in all $z$-directions. Thus  the region $[-1,1]^{d_\ss}$ will be covered by some finite backward iterate $\widehat W^s$. This together with  Remark~\ref{rem:createfold} implies that  $\widehat W^s$ satisfies \eqref{word:F1}. 

To obtain the first condition in \eqref{word:F2}, it suffices to take a subinterval $\widehat \Y_j$ of $\Y_j$, as at the end of the proof of Lemma~\ref{lem:folding2}.
Indeed, at a fixed $z$, we truncate each end when $|\p_\mu x^\s|$ reaches $3\sqrt\rho/2$.
By \eqref{S_est:2} and \eqref{xi-est}, as long as
$\|\p_\mu y^\s\|>|\p_\mu x^\s|$, each backward return contracts
$\|\p_\mu y^\s\|$ by a factor $O(\rho)$. Once
$\|\p_\mu y^\s\|\leq|\p_\mu x^\s|$, the same equations give
$\|\p_\mu y^\s_{-1}\|\leq C\rho|\p_\mu x^\s_{-1}|$ and this persists under backward iteration, giving
$\|\p_\mu y^\s\|\leq 2C\rho^{3/2}<\rho$ on $\widehat \Y_j$. 
The same argument applies to
$
\|\p_\mu y^\s\|+\|\p_z\p_\mu(x^\s,y^\s)\|
$
by the calculation leading to~\eqref{S_est:3}. Thus, both \eqref{word:F3} and \eqref{word:F4} hold.
Take the final iterate so that $\inf|\p_\mu^2x^{\s}|>2D$. By \eqref{leavesEST}, undoing the change of coordinates \eqref{diststrai} preserves  all the properties, and hence renaming $\widehat W^s$ by $W^\s$ gives the lemma.
\end{proof}

As discussed (see \eqref{eq:cross-}), if $f$ has a cu-NABS, then $f^{-1}$ has a cs-NABS. So, all the notions introduced  for  a cs-NABS have their counterparts for a cu-NABS by considering $f^{-1}$.
Recall that $O_1$ denotes the smaller-index saddle in a heterodimensional cycle, and $O_2$ denotes the larger-index one. The following result is an immediate consequence of Lemmas~\ref{lem:hdctonabs} and~\ref{lem:tantofold},  the $\lambda$-lemma and an arbitrarily small local perturbation.

\begin{cor}\label{cor:hdctoall}
Let $f\in \diff^r(\M)$ have  a homoclinic tangency to a main saddle $O$  involved in a heterodimensional cycle. For any $C^r$-neighborhood $\mathcal{U}$ of $f$, the following holds for all sufficiently small $\rho>0$.
\begin{itemize}[nosep]
\item In the real-center case, there exists   $\a\in \mathbb{R}\setminus \{0,\pm 1\}$ such that  $\mathcal{U}$ contains a    map $g$  with  an NABS $\F_{\a,\rho}$ such that
\begin{itemize}[nosep]
\item if the center is contracting, then $|\a|\in (0,1)$ and  $W^\s(O_g)$ contains a folding manifold;
\item if the center is expanding, then $|\a|\in  (1,\infty)$  and  $W^\u(O_g)$ contains a folding manifold.
\end{itemize}
\item In the complex-center case, there exist   $\a_1$ and $\a_2$  with $|\a_1|\in (0,1)$ and  $|\a_2|\in (1,\infty)$   such that  $\mathcal{U}$ contains a    map $g$  with   NABS $\F_{\a_i,\rho}$, $i=1,2$, such that
\begin{itemize}[nosep]
\item if $O=O_1$, then $W^\s(O_{1,g})$ contains a folding manifold of $\F_{\a_1,\rho}$;
\item if $O=O_2$, then $W^\u(O_{2,g})$ contains a folding manifold of $\F_{\a_2,\rho}$.
\end{itemize}
\end{itemize}
Moreover, given any finite collection of arrayed blenders obtained from the above NABS, up to a further arbitrarily $C^r$-small perturbation of $g$, each of these blenders is homoclinically related to the saddle of the cycle having the same index.
\end{cor}

\section{Creation of parablenders and paratangencies}\label{sec:paratangency}

In view of the Whitney embedding theorem, we  assume from now on that $\t$ is a compact set in $\mathbb{R}^{d_t}$ for some $d_t\in \mathbb{N}$. Moreover, we may assume that $\t$ is a finite union of closed balls. Indeed, by
a standard extension argument, any $C^{K,r}$ family defined on
$\t$ admits a $C^{K,r}$ extension to an open neighborhood of
$\t$ in $\mathbb{R}^{d_t}$.

\subsection{General perturbation scheme: Proof of Theorem~\ref{thm:main:paratan}}\label{sec:pertsche}

We begin to introduce the several concepts involved in the construction of a parablender.

\subsubsection{$\eps$-Stationary families with arrayed blenders}
Take integers $r$ and $K$ such that  $r\geq 3$ and $1\leq K \leq r-2$. The case of $K=0$ is covered in Proposition~\ref{prop:robutangency}.
Let $d_t\geq 1$ be the dimension  of the parameter space.  Let $f\in\diff^r(\mathcal M)$ have an NABS $\F_{\a,\rho}$  with  $\a\in (0,1)$. Set
\begin{equation}\label{M}
M= (1+2\floor{4 \a^{-1}})^{\sum_{j=1}^K \begin{psmallmatrix}
j+d_t -1 \\ j
\end{psmallmatrix}};
\end{equation}
this choice is explained in Section~\ref{sec:poly}.
For $\rho<\rho_{\a,M}$ (see Definition~\ref{defi:arrayed}),  let  $\Lambda(\I)$ be an $M$-arrayed blender of  $f$, and let  $\mathcal{U}$ be the neighborhood of $f$ given by Lemma~\ref{lem:blenderperturb}.

Consider any family $\{\hat f_t\in \mathcal{U}\}\in \DD(\t,\M)$ for some compact set $\t \subseteq \mathbb{R}^{d_t}$.
As discussed in Section~\ref{sec:pertarrayed}, we define  $\hat F_{i,t}$ with $i\in\I$ for this family  as the restriction of $\hat f^{n_i}_t$ to the corresponding component of $\hat f_t^{-n_i}(\Pi)\cap\Pi$, where $\{n_i\}$ is the sequence of integers used to define $F_i$ (see  Definition~\ref{defi:NABSdiff}).    The formula for $\hat F_{i,t}$ can be written in the form
\begin{equation}\label{cross_intermediate}
\begin{aligned}
\bar x &= \a x + \b_i + \hat \psi_{i,1}(x,\bar{y},z,t), \\
y &=\hat \psi_{i,2}(x,\bar{y},z,t), \qquad
\bar z =\hat  \psi_{i,3}(x,\bar{y},z,t),
\end{aligned}
\end{equation}
where $\a$ and $\b_i$ are independent  of $t$.
\begin{defi}[Stationary families]\label{defi:satfam}
Let $\eps>0$. We say that $\{\hat f_t\in \mathcal{U}\}\in \DD(\t,\M)$ is an {\em $\eps$-stationary family} for $\Lambda(\I)$ if $\hat\psi_{i,j}$ in \eqref{cross_intermediate} satisfy
$$\max_{j=1,2,3}\| \p_t\hat \psi_{i,j}\|_\Coo < \eps^2$$
for all $i\in \I$.
\end{defi}

\subsubsection{Activation of the arrayed blender by the Berger perturbation.}
\label{sec:polydefi}
We fix polynomials $P^m(t)$ of degree at most $K$ satisfying $P^m(0)=0$, where $m=1,\dots,M$. These polynomials will be specified in Section~\ref{sec:poly}, whose coefficients depend only on $\a,K$ and $d_t$ (for each fixed $K$ and $d_t$, the coefficients stay bounded when $\a$ is bounded away from 0).

Let $\t$ be contained in a sufficiently small ball centered at 0 such that, for all $t\in\t$,
\begin{equation}\label{eq:polycon}
 \max_{\substack{|k|=0,\dots,K \\ m=1,\dots,M}}
|\partial^k_t P^m(t)-\partial^k_t P^m(0)|
 <\dfrac{\a^2}{4}.
\end{equation}
Recall that we label the indices in $\I$ as $i=i^m_q$ (see \eqref{eq:imq}).
Let us denote
\begin{equation}\label{eq:polymi}
P_{i}(t):=P^m(t),\qquad  i=i^m_q\in \I.
\end{equation}

By construction,  for each fixed $t$, the vertical strips  $ \hat F_{i,t}(\Pi)$, $i\in\I$, are closed and pairwise disjoint.  Up to shrinking $\mathcal{U}$, we can find disjoint open sets $V_i$ and disjoint open sets $\hat V_i$ such that
\begin{equation}\label{eq:hatV}
\bigcup_{t\in\t}\hat F_{i,t}(\Pi)\subset \overline{V_i}  \subset \hat V_i
\end{equation}
uniformly for the maps $\hat F_{i,t}$ associated with all $\hat f\in \mathcal{U}$. We choose the sets $\hat V_i$ at positive pairwise distances from one another and disjoint from all intermediate iterates of the chosen return strips.
For sufficiently small $\eps>0$, we take a smooth family of diffeomorphisms $\pp_{t,\eps}$ such that
\begin{equation}\label{eq:bump}
\pp_{t,\eps}(x,y,z)=
\begin{cases}
(x+\eps P_i(t),y,z) &\quad\mbox{if}\quad (x,y,z)\in V_i, \quad i\in\I,\\
(x,y,z) &\quad \mbox{if}\quad (x,y,z)\notin \bigcup_{i\in\I}\hat V_i.
\end{cases}
\end{equation}
It is easy to see that $\|\pp_{t,\eps}-\mathrm{id}\|_\C = O( \sep_{\Lambda(\I)}^{-r}\cdot \ptt)$, where
$$\sep_{\Lambda(\I)}:=\inf_{\substack{i,j\in\I\\i\ne j}} \mathrm{dist}(\hat V_i,\hat V_j) $$
is the  {\em separation constant} of the blender $\Lambda(\I)$, and the bound in the $O(\cdot)$ term depends only on $\a,K,r$ and $d_t$.

\begin{defi}[Activated families]\label{defi:actfam}
For an $\eps$-stationary family $\{\hat f_t\}$,
the perturbed family $\{\pp_{t,\eps}\circ \hat f_t\}$ with $\pp_{t,\eps}$ given by \eqref{eq:bump} is called an  {\em $\eps$-activated family} for the arrayed blender $\Lambda(\I)$.
\end{defi}

The activated family $\{\pp_{t,\eps}\circ \hat f_t\}$ is different from  $\{\hat f_t\}$ only in
\begin{equation}\label{eq:supp}
V_{\Lambda(\I)}:=\bigcup_{i\in\I,\,t\in\t} \hat f_t^{-1}(\hat V_i),
\end{equation}
where $\hat V_i$ are as in \eqref{eq:hatV}, that is,  $\pp_{t,\eps}\circ \hat f_t=\hat f_t$ on $\M\setminus V_{\Lambda(\I)}$ for all $t\in\t$. We call $V_{\Lambda(\I)}$ the {\em perturbation support} associated with    the arrayed blender $\Lambda(\I)$. By construction, the sets $\hat V_i$ are chosen uniformly for all $\eps$-stationary families $\{\hat f_t\}$ with $\hat f_t\in \mathcal{U}$.  The following estimate is immediate:
 \begin{lem}\label{lem:hateps}
The  $\eps$-activated family $\{\pp_{t,\eps}\circ \hat f_t\}$ is   $\hat\eps$-close in the $\C$ topology to $\{\hat f_t\}$, where
\begin{equation}\label{eq:sizeofpurt}
\hat \eps=\|\pp_{t,\eps}\circ \hat f_t - \hat f_t\|_\C \leq C_{K,r,d_t,\{\hat f_t\}}\cdot \sep_{\Lambda(\I)}^{-r}\cdot \ptt,
\end{equation}
for some constant  $C_{K,r,d_t,\{\hat f_t\}}$.
\end{lem}

Consider a small neighborhood $\mathbf{U}\subset \DD(\t,\M)$ of an $\eps$-activated family  $\{\pp_{t,\eps}\circ \hat f_t\}$. Let us take an arbitrary family $\{f_t\}\in \mathbf{U}$. Denote by $F_{i}$  the restriction of $f^{n_i}_t$ to the corresponding component of $f^{-n_i}_t(\Pi)\cap\Pi$ for $i\in\I$. By the construction of the perturbation, the maps  $F_i$   are  given by
\begin{equation}\label{psifam}
\begin{aligned}
\bar x &= \a x + \b_i+ \eps P_i(t) + \psi_{i,1}(x,\bar{y},z,t), \\
y &=\psi_{i,2}(x,\bar{y},z,t), \qquad
\bar z = \psi_{i,3}(x,\bar{y},z,t),
\end{aligned}
\end{equation}
where  $\a,\b_i$  and $ P_i(t)$ are the same as in~\eqref{cross_intermediate} and~\eqref{eq:bump}. When $\mathbf{U}$ is sufficiently small, we have
\begin{equation}\label{psifambound}
\max_{i\in \I,j=1,2,3}\| \p_t \psi_{i,j}\|_\Coo < \eps^2.
\end{equation}

\subsubsection{Paratangencies and parablender neighborhoods}

\begin{defi}[Folding manifold families]\label{defi:foldingfam}
We say that a family $\{\S_t\}_{t\in\t}$ of folding manifolds  of $\F_{\a,\rho}$ (see Definition~\ref{defi:folding}) is  {\em $\eps$-stationary}  if it is given by
\begin{equation}\label{eq:Sfamily}
\begin{aligned}
x=x^\s(z,\mu,t),\qquad y=y^\s(z,\mu,t),
\end{aligned}
\end{equation}
where $x^\s$ and $y^\s$ are $\C$ functions defined on $z\in [-1,1]^{d_\ss},\mu \in J \subseteq [-1,1]$ and $t\in\t$, satisfying
\begin{equation}\label{Sest}
\|\p_t(x^\s, y^\s)\|_{\Coo}<3\a \eps,\qquad
\|\p_z\p^k_t x^\s\|<\a^2\eps/4, \qquad  1\leq |k|\leq K.
\end{equation}
We say that $R$ is a $C^{K+2}$   {\em parametrization  bound} of the folding manifold if
\begin{equation}\label{eq:Rbound}
\sup_{t\in\t}\max_{|k_1|+k_2\leq K+2}
\|\p_z^{k_1}\p_\mu^{k_2}(x^\s,y^\s)(\cdot,\cdot,t)\|\leq R.
\end{equation}
We will simply call $\{\S_t\}$ an  $R$-folding manifold family.
\end{defi}

The notions of a paratangency and a parablender were introduced by Berger in \citep{Ber:16}. We recall them below with slight modifications to suit our construction.
For each fixed $t$, we can define the distance between $\S_t$ and an unstable leaf of $\Lambda_t(\I)$ as in Section~\ref{sec:dist}, which now depends on $t$ and is denoted by $\nu^*(t)$ (see \eqref{nu*(t)}).

\begin{defi}[Paratangencies]\label{defi:paratan-n}
For $j\geq 0$ and $t_0\in\t$, we say that $\S_{t_0}$ has a $C^j$-paratangency with an unstable leaf $\ell^\u_{t_0}$ if
$$
\p^k_t \nu^*(t_0)=0,\qquad 0\leq |k|\leq j.
$$
\end{defi}

\begin{defi}[Parablenders]\label{defi:parablender}
Let $\{f_t\}$ be a family close to the $\eps$-activated family $\{\pp_{t,\eps}\circ \hat f_t\}$ for the arrayed blender $\Lambda(\I)$, and let $\Lambda_t(\I)$ be the continuation of $\Lambda(\I)$ for $f_t$. For $0<\eta\leq1$, the family $\{\Lambda_t(\I)\}$ is called an {\em $(\eps,\eta,R)$-$C^K$-parablender} of $\{f_t\}$ if, for every   $\eta\eps$-stationary $R$-folding manifold family $\{\S_t\}$  and for every $t_0\in \t$, there exists an unstable leaf $\ell^\u_t$ of $\Lambda_t(\I)$ such that  $\S_{t_0}$ has a $C^K$-paratangency  with   $\ell^\u_{t_0}$.
\end{defi}

\begin{defi}[Parablender neighborhoods]\label{defi:paranhd}
 We call a neighborhood $\mathbf{U}\subset \DD(\t,\M)$  of the $\eps$-activated family $\{\pp_{t,\eps}\circ \hat f_t\}$ an {\em $(\eps,\eta,R)$-$C^K$-parablender neighborhood} associated with the arrayed blender $\Lambda(\I)$ if, for every family $\{f_t\}\in \mathbf{U}$,   the family $\{\Lambda_t(\I)\}$ is  an   $(\eps,\eta,R)$-$C^K$-parablender.
\end{defi}

\begin{prop}\label{prop:paratangency}
For any $\a,K,r,d_t$ as above, the following holds for all sufficiently small $\rho>0$. Given any $R>0$, one can find $0<\eta<1$ and $\eps^*>0$ such that, for every $\eps<\eps^*$, the neighborhood $\mathbf U$ in which every family $\{f_t\}$ satisfies~\eqref{psifam} and~\eqref{psifambound} is an $(\eps,\eta,R)$-$C^K$-parablender neighborhood.
\end{prop}

This proposition is the key result of Section~\ref{sec:paratangency}, which is proved in
Sections~\ref{sec:foldingfam}--\ref{sec:proofpara}.
Let us now  summarise  the whole construction.
We start from a map $f$ with an NABS $\F_{\a,\rho}$,  take any $M$-arrayed blender $\Lambda(\I)$ from   $\F_{\a,\rho}$ with $M$  given by  \eqref{M},   consider an $\eps$-stationary family $\{\hat f_t\}$ where each $\hat f_t$ is close to $f$, build the activated family $\{\pp_{t,\eps}\circ \hat f_t\}$ where     the size of the perturbation is estimated by Lemma~\ref{lem:hateps}, and finally prove that a small neighborhood $\mathbf{U}$  of $\{\pp_{t,\eps}\circ \hat f_t\}$ is a parablender neighborhood by Proposition~\ref{prop:paratangency}. We have thus established the following

\begin{thm}\label{thm:paratan1}
For any $\a\in(0,1)$ and any integers $K,r,d_t$ satisfying $0\leq K\leq r-2$ and $d_t\geq1$, let $M$ be given by~\eqref{M}. The following holds for all sufficiently small $\rho>0$ and all sufficiently small balls $\mathbb B\subset\mathbb R^{d_t}$ centered at $0$.
For any $f\in\diff^r(\M)$ having an NABS $\F_{\a,\rho}$ and any $M$-arrayed blender $\Lambda$ obtained from $\F_{\a,\rho}$, take a sufficiently small neighborhood $\mathcal U(f)$ of $f$.
Given any $R>0$, one can find $0<\eta<1$ and $\eps^*>0$ such that, for every $0<\eps<\eps^*$ and every closed ball $\t\subset\mathbb B$, any $\eps$-stationary family
$
\{\hat f_t\in\mathcal U(f)\}\in \DD(\t,\M)
$
admits a perturbation $\{f_t\}\in \DD(\t,\M)$ such that
\begin{itemize}[nosep]
\item $\{f_t\}$ has an $(\eps,\eta,R)$-$C^K$-parablender neighborhood associated with $\Lambda$,
\item $\|f_t-\hat f_t\|_{\C}\leq C^*\cdot\sep_{\Lambda}^{-r}\cdot\eps$, and
\item $f_t=\hat f_t$ on $\M\setminus V_{\Lambda}$,
\end{itemize}
where $C^*>0$ depends only on $K,r,d_t$ and $\{\hat f_t\}$, and $V_\Lambda$ is the perturbation support defined in~\eqref{eq:supp}.
\end{thm}

\begin{rem}\label{rem:cover}
It is immediate that  Theorem~\ref{thm:paratan1} holds for any set $\t$ that admits a finite covering   of   disjoint balls whose diameters are smaller than $\diam(\mathbb{B})$, provided that the covering is well separated, namely, the minimum distance between  any two balls is larger than $\diam(\mathbb{B})$.
\end{rem}

The remark allows us  to extend the result to    arbitrary compact parameter sets $\t\subset \mathbb{R}^{d_t}$.    Note that two blenders $\Lambda(\I)$ and $\Lambda(\I')$ are disjoint if and only if $\I\cap \I'=\emptyset$.  In this case,  we can also take $V_{\Lambda(\I)}$ and $V_{\Lambda(\I')}$ disjoint.
By Lemma~\ref{lem:arrayedindex}, one can find infinitely many disjoint $M$-arrayed blenders from an NABS.

For a collection $\mathbf{L}$ of finitely many disjoint $M$-arrayed blenders $\Lambda(\I_n)$ from the same  NABS $\F_{\a,\rho}$, we define the separation constant for this collection  as
$$
\sep_{\mathbf{L}}:=\inf_{\substack{i,j\in\bigcup_n\I_n\\i\ne j}}\mathrm{dist}(\hat V_i,\hat V_j).
$$
For a set $\mathbf{U}\subset \DD(\t,\M)$ and $\t'\subset \t$, we denote
$$
\mathbf{U}|_{\t'}:=\{\{f_t\}_{t\in\t'}: \{f_t\}\in\mathbf U\}\subset \DD(\t',\M).
$$

\begin{defi}[Blender configurations]\label{defi:config}
For a map $f$ having an NABS $\F_{\a,\rho}$ and a compact set $\t\subset \mathbb{R}^{d_t}$, a {\em blender configuration} is the data consisting of  $N \in\mathbb{N}$  non-empty compact sets $\t_n\subset \t$ satisfying $\bigcup \t_n=\t$, and $N$  non-empty collections $\mathbf{L}_n$  of finitely many  arrayed blenders obtained from $\F_{\a,\rho}$, satisfying that  the collections  $ \mathbf{L}_n$ are pairwise disjoint and so are the blenders in  $\bigcup\mathbf{L}_n$. We denote it by $\{\t_n,\mathbf{L}_n\}_{n=1}^N$.  We say that
\begin{itemize}[nosep]
\item a family of maps close to $f$ verifies $\{\t_n,\mathbf{L}_n\}$  if the blenders in $\bigcup \mathbf{L}_n$ admit continuations for every member of this family for all $t\in\t$ (note that they automatically remain pairwise disjoint),
\item a family  $\{\hat f_t\}\in \DD(\t,\M)$ is an $\eps$-stationary family relative to  $\{\t_n,\mathbf{L}_n\}$ if it verifies the configuration and, for every $n$,  the restriction $\{\hat f_t\}_{t\in\t_n}$ is an $\eps$-stationary family simultaneously for every blender in $\mathbf{L}_n$, and
\item an open set $\mathbf{U}\subset \DD(\t,\M)$ is an $(\eps,\eta,R)$-$C^K$-parablender neighborhood relative to  $\{\t_n,\mathbf{L}_n\}$ if every family in $\mathbf{U}$ verifies the configuration and, for every $n$,   the restriction  $\mathbf{U}|_{\t_n}$ is contained in an $(\eps,\eta,R)$-$C^K$-parablender neighborhood simultaneously for every blender in  $\mathbf{L}_n$.
\end{itemize}
\end{defi}

\begin{thm}\label{thm:paratan2}
For any $\a\in(0,1)$ and any integers $K,r,d_t$ satisfying $0\leq K\leq r-2$ and $d_t\geq1$, let $M$ be given by~\eqref{M}. The following holds for all sufficiently small $\rho>0$ and $q>0$.
Let $f\in\diff^r(\M)$ have an NABS $\F_{\a,\rho}$. Let $\{\t_n,\mathbf L_n\}_{n=1}^N$ be any configuration of $M$-arrayed blenders obtained from $\F_{\a,\rho}$ such that every $\t_n$ admits a well-separated finite covering by balls of diameter smaller than $q$ (see Remark~\ref{rem:cover}), and let $\mathcal U(f)$ be a sufficiently small neighborhood  of $f$.
Given any $R>0$, one can find $0<\eta<1$ and $\eps^*>0$ such that, for every $0<\eps<\eps^*$, any family
$
\{\hat f_t\in\mathcal U(f)\}\in \DD(\t,\M)
$
that is $\eps$-stationary relative to $\{\t_n,\mathbf L_n\}$ admits a perturbation $\{f_t\}\in \DD(\t,\M)$ such that
\begin{itemize}[nosep]
\item $\{f_t\}$ has an $(\eps,\eta,R)$-$C^K$-parablender neighborhood $\mathbf U$ relative to $\{\t_n,\mathbf L_n\}$,
\item $\displaystyle\|f_t-\hat f_t\|_{\C}\leq C^*\cdot\sep_{\bigcup_n\mathbf L_n}^{-r}\cdot\eps$, and
\item $\displaystyle f_t=\hat f_t$ on $\M\setminus\bigcup_{\Lambda\in\bigcup_n\mathbf L_n}V_\Lambda$,
\end{itemize}
where $C^*>0$ depends only on $K,r,d_t,q$ and $\{\hat f_t\}$, and $V_\Lambda$ are the pairwise disjoint perturbation supports defined in~\eqref{eq:supp}.
\end{thm}
\begin{proof}[Proof of Theorem~\ref{thm:paratan2}]
It suffices to prove the theorem for the simple case where each collection contains exactly one blender, i.e., $\mathbf L_n=\{\Lambda_n\}$. Indeed, for the general case, let $\mathbf L_n=\{\Lambda_{n,1},\dots,\Lambda_{n,J_n}\}$ and denote $\t_{n,j}:=\t_n$ for $j=1,\dots,J_n$. The theorem follows by applying the result for the simple case to the configuration $\{\t_{n,j},\{\Lambda_{n,j}\}\}_{n,j}$.

Let us prove the result in the simple case. For $K=0$, it suffices to take $f_t=\hat f_t$ by Proposition~\ref{prop:robutangency}. Suppose $K\geq1$. Take $\mathbb B$ in Theorem~\ref{thm:paratan1} with $\diam(\mathbb B)=q$. Since translations preserve~\eqref{Sest} and the parametrization bound $R$, we can take the same $\eta$ and $\eps^*$ in Theorem~\ref{thm:paratan1} for all the finitely many blenders.

By Remark~\ref{rem:cover}, it suffices to consider the case where each $\t_n$ is contained in a single ball $\mathbb B_n$ of diameter smaller than $q$. Let $t_n$ be the center of $\mathbb B_n$, and let $\mathbb B'_n$ be the concentric ball such that $\diam \mathbb B'_n-\diam \mathbb B_n>q/4$. Consider first the shifted family $\{g_t\}_{t\in\t-t_n}:=\{\hat f_{t+t_n}\}_{t\in\t-t_n}$ for a fixed $n$. The restriction $\{g_t\}_{t\in\t_n-t_n}$ is an $\eps$-stationary family in $\DD(\t_n-t_n,\M)$ such that condition~\eqref{eq:polycon} for the parameter space is satisfied. As in~\eqref{eq:bump}, take a smooth family of diffeomorphisms $\hat\pp_{t,\eps}$ such that
\begin{equation}\label{eq:anyt:1}
\hat\pp_{t,\eps}(x,y,z)=
\begin{cases}
(x+\chi(t)\cdot \eps P_i(t),y,z) & \mbox{if }(x,y,z)\in V_i,\quad i\in\I,\\
(x,y,z) & \mbox{if }(x,y,z)\notin\bigcup_{i\in\I}\hat V_i,
\end{cases}
\end{equation}
where $V_i,\hat V_i$ and the index set $\I$ are associated with $\Lambda_n$, and $\chi$ is a smooth bump function equal to 1 on $\mathbb B_n-t_n$ and supported in $\mathbb B'_n-t_n$. We see that $\hat\pp_{t,\eps}\circ g_t=\pp_{t,\eps}\circ g_t$ for $t\in\t_n-t_n$, so $\{\hat\pp_{t,\eps}\circ g_t\}$ is an $\eps$-activated family in $\DD(\t_n-t_n,\M)$. The construction in Theorem~\ref{thm:paratan1} together with Remark~\ref{rem:cover} then gives an $(\eps,\eta,R)$-$C^K$-parablender neighborhood $\mathbf{U}'_n\subset\DD(\t_n-t_n,\M)$ for $\Lambda_n$. After translation, we obtain a parablender neighborhood $\mathbf{U}_n:=\mathbf{U}'_n+t_n\subset \DD(\t_n,\M)$ of the restriction to $\t_n$ of the translated family $\{h_t\}_{t\in\t}:=\{\hat\pp_{t-t_n,\eps}\circ g_{t-t_n}\}_{t\in\t}$. By construction, we have
\begin{equation}\label{eq:anyt:2}
h_t(P)=\hat f_t(P),\qquad (P,t)\in(\M\times\t)\setminus(V_{\Lambda_n}\times\mathbb B'_n).
\end{equation}

To estimate the size of $\|h_t-\hat f_t\|_\C$, we first note from Lemma~\ref{lem:hateps} that
$$
\|\hat\pp_{t,\eps}\circ g_t-g_t\|_{\C(\t_n-t_n)}\leq C_{K,r,d_t,\{\hat f_t\}}\cdot\sep_{\bigcup_n\mathbf L_n}^{-r}\cdot\eps.
$$
Since translation does not change the norm and we can take $\chi$ with $\|\chi\|_{C^K}$ bounded in terms of $K,d_t$ and $q$, the same calculation gives
\begin{equation}\label{eq:chart-size}
\|h_t-\hat f_t\|_{\C(\t)}=\|\hat\pp_{t,\eps}\circ g_t-g_t\|_{\C(\t-t_n)}\leq C^*\cdot\sep_{\bigcup_n \mathbf L_n}^{-r}\cdot\eps,
\end{equation}
where $C^*$ is as in the statement of the theorem.

Since $V_{\Lambda_n}$ are pairwise disjoint, it follows from~\eqref{eq:anyt:2} that the above construction can be carried out again for $\{h_t\}$ and $n'\neq n$ such that, for the resulting family $\{h'_t\}$, $\mathbf{U}_n$ remains a parablender neighborhood of $\{h'_t\}_{t\in\t_n}$. After finitely many steps, we obtain a family $\{f_t\}$ satisfying the last two assertions of the theorem such that there are parablender neighborhoods $\mathbf{U}_n$ of $\{f_t\}_{t\in \t_n}$. Since $\bigcup \t_n =\t$, we can find $\mathbf{U}$ such that $\mathbf{U}|_{\t_n}\subset\mathbf{U}_n$. Indeed, since the projection map $\pi_n: \{f_t\}_{t\in\t}\mapsto \{f_t\}_{t\in\t_n}$ is continuous, it suffices to take
\begin{equation}\label{eq:chart-neighborhood}
\mathbf U=\bigcap_{n=1}^N\pi_n^{-1}(\mathbf U_n).
\end{equation}
Up to shrinking $\mathbf{U}$, every family in it verifies the configuration, and hence $\mathbf{U}$ is a parablender neighborhood relative to $\{\t_n,\mathbf{L}_n\}$.
\end{proof}

\begin{proof}[Proof of Theorem~\ref{thm:main:paratan}]
By Lemma~\ref{lem:hdctonabs}, up to an arbitrarily small $C^r$ perturbation, $f$ has an NABS with arbitrarily small $\rho$. We consider first a cs-NABS.
By Lemmas~\ref{lem:V^B} and~\ref{lem:arrayedindex}, we can take pairwise disjoint $M$-arrayed blenders $\Lambda_n=\Lambda(\I_n)$, where $M$ is given by~\eqref{M} with  $K=r-2$. By Definition~\ref{defi:arrayed} and Lemma~\ref{lem:hdctonabs}, the arrayed blender
$
\Lambda:=\Lambda\left(\bigcup_n\I_n\right)
$
is, up to a $C^r$-small perturbation of $f$, homoclinically related to the corresponding saddle.

Fix $0<\eps_0<1/2$. Cover $\t$ by finitely many closed balls $\t_n$ of diameter smaller than $q$ in Theorem~\ref{thm:paratan2}.
Given any $R>0$, take $\eta^*$ and $\eps^*\leq 1$ as in Theorem~\ref{thm:paratan2}. The constant family $\{f_t=f\}$ is $(\eps^*\eps')$-stationary relative to any blender configuration for every $0<\eps'\leq \eps_0$. Thus we can apply Theorem~\ref{thm:paratan2}  to $\{\t_n,\{\Lambda_n\}\}$ with $\eps=\eps^*\eps'<\eps^*$.  Since $\Lambda_{n,t}\subseteq\Lambda_t$, the conclusion follows with $\eta=\eta^*\eps^*$.

For a cu-NABS, we apply the same argument to $f^{-1}$ to obtain the sought result. For that, it suffices to first perturb $f$ to be at least $C^{r+1}$ so that it follows from the mean value theorem that
\begin{equation*}
\|(\pp_{t,\eps}\circ f^{-1})^{-1}-f\|_{C^{r-2,r}}
=\|f\circ\pp_{t,\eps}^{-1}-f\|_{C^{r-2,r}}=O(\eps).\qedhere
\end{equation*}
\end{proof}

\subsection{Splitting distance for parametric families}\label{sec:foldingfam}

Let $\{f_t\}$ be a family satisfying \eqref{psifam} and  \eqref{psifambound}, and let $\{\S_t\}$ be a folding manifold  family as in Proposition~\ref{prop:paratangency}. We will simply call $\{\S_t\}$ a folding manifold from now on. In what follows,  we first gather some preliminary estimates for $\S_t$ and $\ell^\u$, which will be used through out the proof of Proposition~\ref{prop:paratangency}. After that, we translate the notions of splitting distance and iterated distance to the parametric setting, and establish a formula similar to \eqref{eq:nudecay} that also involves $t$-derivatives.

\subsubsection{Preliminary estimates}\label{sec:paraIFM}
By the choice of $\mathbf{U}$, all $f_t$ lie in the neighborhood $\mathcal{U}$ of $f$ given by Lemma~\ref{lem:blenderperturb}. Hence, for every $t_0\in\t$, Proposition~\ref{prop:foldingarray} applies to the folding manifold  $\S_{t_0}$ and the $M$-arrayed blender $\Lambda_{t_0}$. Each itinerary $\ii$ given by Proposition~\ref{prop:foldingarray} corresponds to a sequence of iterated folding manifolds $\S_{-n,t_0}$ given by $(x,y)=(x^\s_{-n}(z,\mu,t_0),y^\s_{-n}(z,\mu,t_0))$. These manifolds are obtained inductively by using Lemma~\ref{lem:folding2}. Namely, if $\S_{-n,t_0}$ is defined for $\mu$ values in some interval $J_n$, then there exists $J_{n+1}\subseteq J_n$ such that $\S_{-n-1,t_0}$ is the part of $F_{i_{n+1}}^{-1}(\S_{-n,t_0})$ defined for $\mu\in J_{n+1}$. It is easy to see that  Lemma~\ref{lem:folding2} holds with the same $i_{n+1}$ and $J_{n+1}$ for all folding manifolds sufficiently close to $\S_{-n,t_0}$. Thus, we can find for each $n$ a small ball $\t_n$ around $t_0$ such that $\S_{-n,t}=F^{-1}_{i_n}\circ \dots\circ F^{-1}_{i_1}(\S_t)$ for $t\in \t_n$; it is obvious that these balls are nested and converge to $t=t_0$ as $n\to +\infty$. 
Therefore, in the current parametric setting, we let the iterated folding manifolds also depend on $t$ so that they are given by
\begin{equation}\label{eq:iteratedSfam}
(x,y)=(x^\s_{-n}(z,\mu,t),y^\s_{-n}(z,\mu,t)),\qquad z\in [-1,1]^{d_\ss},\; \mu\in J_n,\; t\in \t_n,
 \end{equation}
which satisfies  the estimates in  Definition~\ref{defi:folding} for all $t\in\t_n$.

 Up to shrinking $\mathcal{U}$ (see Lemma~\ref{lem:blenderperturb}), we can assume that the functions $\psi_{i,j}$ in the cross-form~\eqref{psifam} for $f_t$ satisfy
\begin{equation}\label{psifambound2}
 \|\psi_{i,1}\|_{C^r}<\rho,\qquad \|\p\psi_{i,j}\|_{C^{r-1}}<\rho,\qquad i\in\I,\quad j=2,3 ,
\end{equation}
where the norm is understood as in \eqref{norms}. These are the bounds in \eqref{normI}.
Thus, Lemma~\ref{lem:ssdiscEST} which is used to define ss-discs holds with the same constant $C$ for all $f_t$, and we have 
\begin{equation}\label{leavesESTfam0}
\|\p_z^k (x^\s_{-n},y^\s_{-n})\|=O(\rho),\quad |k|=1,\dots,r.
\end{equation}
 Similarly, the estimates for unstable leaves in Lemma~\ref{lem:leavesEST} hold for all $f_t$. We list them below together with necessary estimates involving the $t$-derivatives.
\begin{lem}\label{lem:leavesESTfam}
For all sufficiently small $\rho,\eps$, an unstable leaf of $\Lambda_t$ is given by
\begin{equation}\label{leavesfam}
x=x^\u(y,t),\qquad z=z^\u(y,t),
\end{equation}
where, for $1\leq |k_1|+|k_2|\leq r $ with $|k_2|\leq K$, we have
\begin{equation}\label{leavesESTfam}
\|\p_y^{k_1}\p^{k_2}_t x^\u\|=
\begin{cases}
O(\rho),  & |k_1|\geq 1, |k_2|=0,\\
O(\eps), &  |k_1|=0, |k_2|\geq 1,\\
O(\rho\eps+\eps^2), & |k_1|\geq 1 ,|k_2|\geq 1,
\end{cases}
\qquad
\|\p_y^{k_1}\p^{k_2}_t z^\u\|=
\begin{cases}
O(\rho),  & |k_1|\geq 1, |k_2|=0 ,\\
O(\rho\eps+\eps^2), &  |k_1|\geq 0, |k_2|\geq 1.
\end{cases}
\end{equation}
\end{lem}
\begin{proof}
We repeat the computation in the proof of Lemma~\ref{lem:leavesEST}, with \eqref{psifam} in place of \eqref{eq:cross}. The estimates for derivatives involving only $y$ are the same as before. 
We prove below the estimates involving $t$. Recall that an unstable leaf with code $\ii$ can be obtained as the limit of the images by $F_{i_1}\circ\cdots\circ F_{i_n}$ of the disc $\ell:=\{x=0,z=\const\}$. 
We first estimate the derivatives after one application of $F_i$.

Substituting \eqref{leavesfam} in
\eqref{psifam} gives
\begin{align}
 y&=\psi_{i,2}\lp x^\u(y,t),\bar y,z^\u(y,t),t\rp,
 \label{eq:leaf-input}\\
 \bar x^\u(\bar y,t)&=\a x^\u(y,t)+\b_i+\eps P_i(t)+\psi_{i,1},
 \qquad \bar z^\u(\bar y,t)=\psi_{i,3},
 \label{eq:leaf-image}
\end{align}
where $\psi_{i,1}$ and $\psi_{i,3}$ have  the same
arguments as $\psi_{i,2}$. By~\eqref{leavesEST} and~\eqref{psifambound2},  the $y$-derivative of the right-hand side of~\eqref{eq:leaf-input} is $\p_x\psi_{i,2}\,\p_y x^\u+\p_z\psi_{i,2}\,\p_y z^\u=O(\rho^2)$.
So, we can  find $y=y(\bar y,t)$ solving~\eqref{eq:leaf-input}. The same $O(\rho^2)$ factor appears in the   derivative of $y$ at each order, and hence gives
\begin{equation}\label{eq:leaf-input-spatial}
 \|\p_{\bar y}^k y\|\leq C\rho,\qquad 1\leq |k|\leq r.
\end{equation}

The goal is to  prove the bounds
in \eqref{leavesESTfam} for  $ \bar x^\u$ and $ \bar z^\u$ with $|k_2|\geq 1$.  This is achieved by an induction together with $y(\bar y,t)$. More precisely, the hypotheses are
\begin{equation}\label{eq:leaf-induction}
\begin{aligned}
\|\p_{\bar y}^a\p_t^b\bar x^\u\|
&\leq
\begin{cases}
C\eps, & |a|=0,\\
C(\rho\eps+\eps^2), & |a|\geq 1,
\end{cases}\\
\|\p_{\bar y}^a\p_t^b\bar z^\u\|
+\|\p_{\bar y}^a\p_t^b y\|
&\leq C(\rho\eps+\eps^2),
\end{aligned}
\end{equation}
where $1\leq |b|\leq K$ and either
$$
 |a|+|b|<|k_1|+|k_2|
 \quad\text{or}\quad
 |a|+|b|=|k_1|+|k_2|\ \text{and}\ |b|<|k_2|.
$$
The calculation   is a similar (and simpler) systematic application of the chain rule as in    the  derivation of \eqref{eq:app:28} and~\eqref{eq:app:29} for $|k_1|=0$ and of \eqref{eq:app:34} for $|k_1|\geq1$. The uniform bounds for $n$ steps are then obtained by the same   summation as in~\eqref{eq:app:25}, with contraction coefficient $\a+C\rho$ for $|k_1|=0$ and $C\rho$ for $|k_1|\geq1$.  We  omit the details.

As a result, estimates in  \eqref{leavesESTfam} hold for the defining function $(x_n,z_n)$ of $\ell_n:=F_{i_1}\circ\cdots\circ F_{i_n}(\ell)$ uniformly for all $n$.
Since $\ell^u_t= \lim \ell_n$ by the  $C^{K,r}$ convergence of graphs, we obtained the same estimates for $(x^\u,z^\u)$.
\end{proof}

\subsubsection{Iterated distances}\label{sec:distfam}
Exactly as in Section~\ref{sec:dist}, the splitting distance between $\S_t$ and an unstable leaf $\ell^\u_t$ is defined as the value of the function (see \eqref{nu})
$$
\nu(\mu,t)=x^{\s}(0,\mu,t)
$$
evaluated at the solution of $\p_\mu\nu(\mu,t)=0$, where $x^\s$ is written in coordinates straightening the leaf, as in Definition~\ref{defi:dist}.  Since $\S_t$ satisfies \eqref{word:F2} and \eqref{word:F5}, there exists a unique non-degenerate solution $\mu=\mu^*(t)$, so the  distance  is 
\begin{equation}\label{nu*(t)}
\nu^*(t) = x^\s(0,\mu^*(t),t).
\end{equation}

Take any $t\in\t$. Let $\ii$ be an itinerary of $\S_{t_0}$, and let $\ell^u_t$ be the unstable leaf with code $\ii$. (Note that $\ell^u_t$ has the same code for all $t$ since the neighborhood $\mathcal{U}$ of $f$ to which all $f_t$ belong is small, so  $\ell^u_t$ is just the continuation of the leaf $\ell^u$ of $f$.)
As mentioned, each iterated folding manifold $\S_{-n,t}$ associated with $\ii$ is defined for $t$ values in a  neighborhood containing $t_0$. The iterated distances are defined as the splitting distances between  $\S_{-n,t}$ and the backward iterates $\ell^\u_{-n,t}$ of $\ell^u_t$, which are denoted by $\nu^*_{-n}(t)$,  with $\S_{0,t}=\S_t,\ell^\u_{0,t}=\ell^\u_{t}$ and $\nu^*_{0}(t)=\nu^*(t)$. By \eqref{eq:iteratedSfam},  the functions $\nu^*_{-n}(t)$ are defined on  nested neighbourhoods of $t=t_0$.

\begin{lem}\label{lem:dist2}
For any integer $0\leq K' \leq K$, if $\p^k_t \nu^*_{-n}(t_0)=0$  for all $n\geq 0$ and  all $k$ with $0\leq |k|\leq K'-1$, then 
 \begin{equation}\label{distderi} 
  \p^k_t\nu^*_{-n}(t_0) = (\a+O(\rho))\cdot \p^k_t\nu^*_{-n-1}(t_0)
 \end{equation}
 for all $n\geq 0$ and all $k$ with $|k|=K'$. 
\end{lem}

\begin{proof}
It follows from \eqref{psifambound2}, \eqref{psifambound} and \eqref{leavesESTfam} that estimates used in the proof of Lemma~\ref{lem:dist0} do not change in the current parametric setting, and the only difference is that the functions there now depend on $t$.
It is evident the from the computation that, in the $t$-dependent case, we lose at most two derivatives, which occur in~\eqref{eq:derilost1}, \eqref{eq:cauchy} and~\eqref{eq:derilost2}.
Thus, the same computation leads to (see~\eqref{dist6})
$$
\nu^*_{-n}(t)=(\a+h(t))\cdot\nu^*_{-n-1}(t),
$$
where $h(t)=O(\rho)$ is some $C^K$ function. This implies \eqref{distderi} by assumption. Indeed, since all lower derivatives of $\nu^*_{-n-1}$ vanish at $t=t_0$, we have
\begin{equation*}
\p_t^k(h\cdot \nu^*_{-n-1})(t_0)
     =h(t_0)\cdot\p_t^k \nu^*_{-n-1}(t_0).\qedhere
\end{equation*}
\end{proof}

\begin{cor}\label{cor:paratan}
If $\S_t$ has a $C^j$-paratangency with $\ell^\u_{t}(\ii)$ at some $t=t_0\in\t$ for some itinerary $\ii$, then the corresponding iterated distances satisfy
$$
\p_t^k \nu^*_{-n}(t_0)=0,\qquad n\geq 0,\quad 0\leq |k|\leq j.
$$
\end{cor}

\subsection{Tangent hyperplanes}\label{sec:S-nt}
We aim to achieve a uniform upper bound for $\p^k_t\nu^*_{-n}(t_0)$ by considering an unstable leaf $\ell^\u_t$ that realizes some suitable itinerary of $\S_{t_0}$. If the lower-order derivatives of $\nu^*$ vanish at $t_0$, this implies the vanishing of  $\p^k_t\nu^*(t_0)$  by Lemma~\ref{lem:dist2}. 
To find such a leaf, we start by iterating $\S_t$ together with  a suitable collection of unstable leaves each of which realizes an itinerary, and find a subcollection of their preimages to iterate again with $\S_{-1,t}$, and so on. The sought unstable leaf will then be found in the limit.  
A key step in this approach is to calculate the difference between the splitting distances associated to different leaves. These distances are measured in  different straightened coordinates associated to the leaves. To compare them in the same set of coordinates, we use
the means of tangent hyperplanes introduced below.

\subsubsection{Hyperplanes containing tangent spaces of folding manifolds}
When a folding manifold has a tangency with an unstable leaf, it follows from \eqref{ssdiscEST} and \eqref{leavesEST} that their tangent spaces at the tangency point span   a  hyperplane  over $(y,z)$. We  denote it by $dx=p\d y+q\d z$, where $p$ and $q$ are  vectors and are called the \emph{$y$-slope} and \emph{$z$-slope}, respectively. The computation leading to \eqref{dist4} in Lemma~\ref{lem:dist0} gives $\partial_\mu x^\s=p\,\partial_\mu y^\s$ at the tangency. Different unstable leaves can give different values of $p$. Thus, to describe the possible contact positions on the folding manifold, we let $p$ vary.

Fix a folding manifold family $\S_t$.
Let $z\in[-1,1]^{d_{\ss}}$ as in \eqref{Sdefi}, and let $p$ range over a fixed small  closed cube    $\mathbb{P}\subset\mathbb R^{d_{\u}}$ centered at  $0$. We call their product 
\begin{equation}\label{eq:zpdomain}
\Pi_H:=[-1,1]^{d_{\ss}}\times \mathbb{P}
\end{equation}
the $(z,p)$-domain. 
Consider 
\begin{equation}\label{eq:mucurve}
 \p_\mu x^\s(z,\mu,t)-p\,\p_\mu y^\s(z,\mu,t)=0 .
\end{equation}
Since the left-hand side has opposite signs at the endpoints of $J$ by  \eqref{word:F2} and \eqref{word:F3}  and the derivative $\p_\mu^2x^\s$ is bounded from below, this equation admits, for all  sufficiently small $\rho$, a unique solution 
$$
\mu=\mu'(z,p,t)
$$
defined for every $(z,p)\in\Pi_H $.
Note that $(z,\mu'(z,p,t))$ determines a point on $\S_t$. Geometrically, it means that the tangent to the $\mu$-curve on $\S_t$ passing through this point lies in   the   hyperplane $dx=p\d y+q\d z$ with arbitrary $q$. Among these planes, there is unique one containing the tangent space of $\S_t$ at  $(z,\mu'(z,p,t))$ given by
\begin{equation*}
H_{z,p}(t): \quad dx=p\d y+q'(z,p,t)\d z,
\end{equation*}
where $q'$ solves the equation
\begin{equation}\label{eq:q'}
\p_z x^\s(z,\mu',t)-p\,\p_z y^\s(z,\mu',t)=q'(z,p,t).
\end{equation}
 We call $H_{z,p}(t)$ the \emph{$(z,p)$-hyperplane} and $\mu'(z,p,t)$ its \emph{contact position} in the slice of $\S_t$ at $z$. Denote
 \begin{equation}\label{eq:x'y'}
 \omega:=(z,p),\qquad
 x'(\omega,t):= x^\s(z,\mu'(\omega,t),t),\qquad
 y'(\omega,t):=y^\s(z,\mu'(\omega,t),t).
 \end{equation}
 We will use both  $\omega$ and $(z,p)$ depending on the situation.
The point  $(x',y',z)$ is called a  the \emph{contact point} of  $\S_t$ with $H_{z,p}(t)$.
 
Let $d_\omega$ be the differentiation with respect to $\omega$. We have
\begin{equation}\label{eq:domega}
\begin{aligned}
 &d_\omega\left(x^\s(z,\mu'(z,p,t),t)-p\,y^\s(z,\mu'(z,p,t),t)\right)\\
 &\qquad=(\p_z x^\s-p\,\p_z y^\s)\d z
       +(\p_\mu x^\s-p\,\p_\mu y^\s)\d_\omega\mu'
       -y^\s\d p ,
\end{aligned}
\end{equation}
where $y^\s\d p=\sum_j y^\s_j\d p_j$, and, on the right-hand side, 
 $y^\s, \p_z x^\s, \p_z y^\s,\p_\mu x^\s, \p_\mu y^\s $ are evaluated at the point $(z,\mu'(z,p,t),t)$, and $d_\omega\mu'$ at $(z,p,t)$.  Substituting \eqref{eq:mucurve} and \eqref{eq:q'} into \eqref{eq:domega}, yields
\begin{equation}\label{eq:dx'}
 d_\omega (x'-py')=q'\d z- y'\d p .
\end{equation}
This equation shows how the contact point moves when we change $\omega$.
Applying $\p_t^k$ at fixed $(z,p)$ to both sides, we further obtain
\begin{equation}\label{eq:topbot:3}
d_\omega(\p_t^k x'-p\,\p_t^k y')=\p_t^k q'\d z-\p_t^k y'\d p.
\end{equation}
This is the key identity to compute the variation of the derivatives of splitting distances associated with two different leaves, as shown in the proof of Lemma~\ref{lem:topbottom}.

Define
\begin{equation}\label{foldingfamstrai}
 \Theta(\omega,t):=\lp x'(\omega,t),y'(\omega,t),q'(\omega,t)\rp
  =\left.(x^\s,y^\s,\p_z x^\s-p\,\p_z y^\s)\right|_{(z,\mu'(z,p,t),t)} .
\end{equation}
Since $\mu'$ solves \eqref{eq:mucurve}, we have 
$\p_\omega \mu'=O(\rho)$ by \eqref{word:F3}--\eqref{word:F5}.  This, together with 
 \eqref{ssdiscEST}   and \eqref{word:F4}, implies
\begin{equation}\label{eq:contactderi}
 \|\p_\omega\mu'\|+\|\p_\omega\Theta\| =O(\rho),
\end{equation}
uniform for all folding manifolds  (independent of their $C^{K+2}$ bound).

Let $\ell^\u_t$ be any unstable leaf. By Definition~\ref{defi:dist}, the translated leaf $\ell^\u_t+\nu^*(t)$, defined by $x=\nu^*(t)+x^\u(y,t)$ and $z=z^\u(y,t)$, is tangent to $\S_t$ at some point $Q(\ell^u_t)$, with contact position $\mu^*(t)$ defined  in \eqref{nu*(t)}.  
\begin{lem}\label{lem:contactplane}
There exists a $C^K$ function $\omega=\omega(t)=(z(t),p(t))$ such that $z(t)$ is the $z$-coordinate of $Q(\ell^u_t)$, and $H_{\omega(t)}(t):=H_{z(t),p(t)}(t)$ is spanned by the tangent spaces at $Q(\ell^u_t)$ to the ss-disc and to the translated leaf $\ell^\u_t+\nu^*(t)$. Moreover, 
$\mu^*(t)=\mu'(z(t),p(t),t)$.
\end{lem}
\begin{proof}
Let $(x^\s,y^\s)$ be the defining function of $\S_t$. The coordinates of the tangency point satisfy
$$\begin{aligned} x&=x^\u(y,t)+\nu^*(t)=x^\s\lp z^\u(y,t),\mu^*(t),t\rp,\\ 
y&=y^\s\lp z^\u(y,t),\mu^*(t),t\rp,\qquad
 z=z^\u(y,t). \end{aligned}$$

At this point, the tangent spaces to the ss-disc of $\S_{t}$ through the tangency point and to the translated leaf span a hyperplane over $(y,z)$ by \eqref{ssdiscEST} and \eqref{leavesESTfam}, which is $H_{z^\u(y,t),p}(t)$ for some $p$.  The $\mu$-tangent vector of $\S_{t}$ also lies in this hyperplane and has zero $z$-component. Hence $\p_\mu x^\s(z,\mu^*(t),t)-p\,\p_\mu y^\s(z,\mu^*(t),t)=0$. Since $z=z^\u(y,t)$, uniqueness of the solution to \eqref{eq:mucurve}  gives 
$$\mu^*(t)=\mu'(z^\u(y,t),p,t).$$ 

By \eqref{foldingfamstrai}, the $y$-coordinate of the contact point is $y=y'(\omega,t)$ and the $z$-slope is $q'(\omega,t)$. Substituting $y=y'(\omega,t)$ into $z=z^\u(y,t)$, and  the  tangent vector to the translated leaf into  $dx=p\d y+q'(\omega,t)\d z$ gives
\begin{equation}\label{eq:Sstrait:2}
\begin{aligned} 
z=z^\u\lp y'(\omega,t),t\rp, \qquad
p=\p_y x^\u\lp y'(\omega,t),t\rp-q'(\omega,t)\,\p_y z^\u\lp y'(\omega,t),t\rp. \end{aligned}
\end{equation}
Using \eqref{leavesESTfam}, \eqref{foldingfamstrai} and \eqref{eq:contactderi}, one readily find the solution $\omega(t)$ to~\eqref{eq:Sstrait:2}. Since the equations in~\eqref{eq:Sstrait:2} are $C^K$, so is $\omega(t)$.
\end{proof}

\subsubsection{Iterations of hyperplanes}\label{sec:ithyperplane}
We next study the hyperplanes of the iterated folding manifolds $\S_{-n,t}(\ii)$ defined via an itinerary $\ii$. We omit $\ii$ when there is no need to specify it. The hyperplanes to $\S_{-n,t}$ are defined in the same way as for $\S_t$.
However, since $\S_{-n,t}$ is defined only for $\mu\in J_n\subset J$  (see Definition~\ref{defi:foldingpre}), we need to verify that the contact position $\mu'$ given by \eqref{eq:mucurve}  lies in $J_n$. This is always true since conditions \eqref{word:F2}--\eqref{word:F5} also hold on $J_n$, which are used to solve \eqref{eq:mucurve}. Thus, we can find a hyperplane to $\S_{-n,t}$ for every $(z,p)\in \Pi_H$ (see \eqref{eq:zpdomain}). 

When we iterate a hyperplane $H_{z,p}$ by $DF_i$, the latter is evaluated at the contact point $(x',y',z)$ of $H_{z,p}$. The contact point $(\bar x',\bar y', \bar z)$ of the image hyperplane $H_{\bar z,\bar p}$ is just the image of $( x', y',z)$ by $F_i$.

\begin{lem}\label{lem:planeimage}
Let $\ii$ be any itinerary given by Proposition~\ref{prop:foldingarray} at $t=t_0$, and let $\S_{-n,t}(\ii)$ and $\S_{-n-1,t}(\ii)$ be any two consecutive iterated folding manifolds. The following holds for all $t$ sufficiently close to $t_0$.   For each $(z,p)\in \Pi_H$, there exists a unique $(\bar z,\bar p)\in \Pi_H$ such that  the hyperplane $H_{z,p}$ of $\S_{-n-1,t}(\ii)$ is mapped to  $H_{\bar z,\bar p}$ of $\S_{-n,t}(\ii)$, i.e., 
\begin{equation}\label{eq:planeimage}
DF_i\lp H_{z,p}(t)\rp=H_{\bar z,\bar p}(t),\qquad (\bar z,\bar p)=\zeta_{-n-1}(\omega,t)
\end{equation}
where $i=i_{n+1}$ and $\zeta_{-n-1}(\cdot,t)$ is defined on $\Pi_H$.
\end{lem}

\begin{proof}
 Write the equation of the image hyperplane as $a\d\bar x=b\d\bar y+c\d\bar z$, with $(a,b,c)\ne0$. The goal is to show that $a\neq 0$ and $\bar p:=b/a$ is small so that it lies in $\mathbb{P}$.

Take a vector $(dx,dy,0)\in H_{z,p}(t)$, and let $(d\bar x, d\bar y,d\bar z) $ be its image under $F_i$. By definition of $H_{z,p}(t)$, we have $dx=p\d y$.
 Differentiating $y=\psi_{i,2}(x,\bar y,z,t)$ in~\eqref{psifam}  and substituting $dx=p\d y$ and $dz=0$ into the resulting equation, yields
$$(1-p\,\p_x\psi_{i,2})\d x=p\,\p_{\bar y}\psi_{i,2}\d\bar y.$$
Here the derivatives   are evaluated at the contact point $(x', \bar y',z,t)$ of $H_{z,p}$. By~\eqref{psifambound2}, the above equation implies   
\begin{equation}\label{eq:planeimage:1}
|dx|=O(\rho)\|d\bar y\|.
\end{equation}
 The equations for $\bar x$ and $\bar z$ in~\eqref{psifam} give
$$d\bar x=(\a+\p_x\psi_{i,1})\d x+\p_{\bar y}\psi_{i,1}\d\bar y,\qquad d\bar z=\p_x\psi_{i,3}\d x+\p_{\bar y}\psi_{i,3}\d\bar y.$$
By~\eqref{eq:planeimage:1} and~\eqref{psifambound2}, we then have $|d\bar x|+\|d\bar z\|=O(\rho)\|d\bar y\|$. Substituting this into $b\d\bar y=a\d\bar x-c\d\bar z$ gives 
\begin{equation}\label{eq:planeimage:2}
\|b\|=O(\rho)\cdot (|a|+\|c\|).
\end{equation}

Since $DF_i(H_{z,p}(t))$ contains the tangent space of $\S_{-n,t}(\ii)$ at the image point $(\bar z,\mu)$. the tangent vectors to the ss-disc through this point give
$$c=a\,\p_{\bar z}x^\s_{-n}(\bar z,\mu,t)-b\,\p_{\bar z}y^\s_{-n}(\bar z,\mu,t).$$
Hence $\|c\|=O(\rho)\cdot (|a|+\|b\|)$ by~\eqref{ssdiscEST}. Substitution this into \eqref{eq:planeimage:2} gives  $\|b\| = O(\rho)|a|$.
Thus,  $a\neq 0$, for otherwise $b=c=0$ and $DF_i(H_{z,p})$ is not a hyperplane. Thus $DF_i(H_{z,p})$ has $y$-slope $\bar p:=b/a=O(\rho)$, which lies in $\mathbb P$ for sufficiently small $\rho$.
Since $DF_i(H_{z,p}(t))$ is tangent to $\S_{-n,t}(\ii)$ in the slice $\bar z$ and has $y$-slope $\bar p\in\mathbb P$, it is $H_{\bar z,\bar p}(t)$ determined by~\eqref{eq:mucurve} and~\eqref{foldingfamstrai}, proving~\eqref{eq:planeimage}.
\end{proof}

For the iterated folding manifolds $\S_{-n,t}$ of some itinerary, we   define 
 their \emph{iterated contact functions} as in \eqref{foldingfamstrai} and denote them by $\Theta_{-n}=(x'_{-n},y'_{-n},q'_{-n})$. By our convention \eqref{norms}, we denote by $\|\Theta_{-n}\|_{C^r}$  the  $C^r$ norm of $\Theta_{-n}$ as a function of $\omega$ varying in the $\Pi_H$.

\begin{lem}\label{lem:fulldericontrol}
Let $\S_t$ have  $C^{K+2}$ parametrization bound  $R$ and $\rho$ be sufficiently small. 
There exist constants $C,C_R$ such that, for every $t_0\in \t$, every itinerary of $\S_{t_0}$ given by Proposition~\ref{prop:foldingarray} and every $n\geq 0$, we have
\begin{equation}\label{eq:scalarspatial} 
\|\p_\omega\zeta_{-n-1}\|\leq C\rho,\qquad
\|\Theta_{-n}(\cdot,t_0)\|_{C^{K+1}}\leq C_R,
\end{equation}
where $\zeta_{-n-1}$ is as in \eqref{eq:planeimage} and $C>0$ depends only on $A,K,d_t$.
For every $0<\eta\leq1$, if $\S_t$ is $\eta\eps$-stationary, then
\begin{equation}\label{eq:scalarroot} 
\|\p_t^k\Theta_0\|_{C^{K+1-|k|}}\leq 
C_R\cdot \eta\eps,\qquad 1\leq|k|\leq K. 
\end{equation}
\end{lem}

\begin{lem}\label{lem:fulldericontrol2}
Fix $C_1>0$. The following hold for  any itinerary segment $(i_m)_{m=1}^n$ and any $1\leq |k|\leq K$. Suppose that
\begin{equation}\label{eq:lower}
 \max_{0\leq m\leq n}\|\p_t^{k_1}\Theta_{-m}\|_{C^{K+1-|k_1|}}\leq C_1\eps,\qquad 1\leq|k_1|<|k|. 
 \end{equation}
Then, there exists $C_{R,C_1}>0$ such that, with $C$ in \eqref{eq:scalarspatial}  and
\begin{equation}\label{eq:UV}
U_k:= \max_{0\leq m\leq n}\|\p_t^k x'_{-m}\|,\qquad
V_k:= \max_{0\leq m\leq n}\|\p_t^k(y'_{-m},q'_{-m})\|,
\end{equation}
we have
\begin{gather}
\max_{0\leq m < n}\big\|\a\,\p_t^k x'_{-m-1}-(\p_t^k x'_{-m})\circ \zeta_{-m-1}+\eps\,\p_t^kP_{i_{m+1}}\big\|
\leq C\rho(U_k+V_k+\eps)+C_{R,C_1}\cdot\eps^2, \label{eq:error1} \\
V_k\leq \|\p_t^k(y'_0,q'_0)\|+C\rho(U_k+\eps)+C_{R,C_1}\cdot\eps^2,\label{eq:error2} \\[5pt]
 \max_{0\leq m\leq n}\|\p_t^k\Theta_{-m}\|_{C^{K+1-|k|}}\leq C_{R,C_1}\lp\|\p_t^k\Theta_0\|_{C^{K+1-|k|}}+U_k+V_k+\eps\rp.\label{eq:grad}
\end{gather}
In particular, the estimates \eqref{eq:error1}--\eqref{eq:grad} hold automatically when $|k|=1$.
Let $\omega(t)$ be  given by Lemma~\ref{lem:contactplane} for the $n$-th backward iterate $\ell^\u_{-n,t}$ of the leaf. If \eqref{eq:lower} holds at $m=n$, then, for $1\leq |k_1|<|k|$, we have
\begin{equation}\label{eq:tiplowercontact}
\|\p_t^{k_1}\omega(t_0)\|+\left\|\left.\p_t^{k_1}\Bigl[\lp y'_{-n}(\omega(t),t),q'_{-n}(\omega(t),t )\rp\Bigr]\right|_{t=t_0}\right\|\leq C_{R,C_1}\cdot\eps.
\end{equation}
\end{lem}

The proofs of Lemmas~\ref{lem:fulldericontrol} and~\ref{lem:fulldericontrol2} are an exercise of the chain rule using~\eqref{psifam}, where we express the contact point $(x',y',z)$ as a function of $\omega=(z,p)$ and $t$ by~\eqref{eq:mucurve} and~\eqref{foldingfamstrai}.
We prove these two lemmas in the \hyperref[app:jet-estimates]{Appendix}.

\subsection{Estimates for iterated distances}
Let $\ell^\u_t$ be an unstable leaf realizing an itinerary of $\S_t$.
Below we first express  $\p^k_t\nu^*_{-n}$ in terms of the defining functions for $\S_{-n,t}$ and $\ell^\u_{-n,t}$, and then   use  hyperplanes to  compare  $\p^k_t\nu^*_{-n}$ associated with different unstable leaves.

Recall that the iterated distance between $\S_{-n,t}$ and $\ell^\u_{-n,t}$ is measured in the coordinates which straighten $\ell^\u_{-n,t}$. By \eqref{leavesfam}, the coordinates are given by
\begin{equation}\label{straightenpara2}
X = x- x^\u_{-n}(y,t) ,\qquad Z = z - z^\u_{-n}(y,t),
\end{equation}
where $(x^\u_{-n},z^\u_{-n})$ is the defining function for $\ell^\u_{-n,t}$.
By \eqref{eq:iteratedSfam}, the iterated folding manifold $\S_{-n,t}$ in the straightened coordinates is given by
\begin{equation}\label{eq:Sstrait:00}
\begin{aligned}
X
&=
 x^\s_{-n}(Z+z^\u_{-n}(y,t),\mu,t)
-(x^\u_{-n}(y,t)-x^\u_{-n}(0,t))
-x^\u_{-n}(0,t),\\
y
&=
y^\s_{-n}(Z+z^\u_{-n}(y,t),\mu,t).
\end{aligned}
\end{equation}
Since $\|\p_z y^\s_{-n}\|=O(\rho)$ and $\|\p_y z^\u_{-n}\|=O(\rho)$ by \eqref{leavesESTfam0} and, respectively, \eqref{leavesESTfam}, we  can   find
 $y=\hat y^\s(Z,\mu,t)$ from the second equation. Substitute it into the first equation, and define
\begin{equation*}
\begin{aligned}
\mathring x^\s_{-n}(Z,\mu,t)
&:=
 x^\s_{-n}
(Z+z^\u_{-n}(\hat y^\s(Z,\mu,t),t),\mu,t)-
(x^\u_{-n}(\hat y^\s(Z,\mu,t),t)-x^\u_{-n}(0,t)).
\end{aligned}
\end{equation*}
In the straightened coordinates, the $X$-component of the defining function of $\S_{-n,t}$ is then given by $X=\mathring{x}_{-n}^\s(Z,\mu,t) -x^\u_{-n}(0,t)$.

By \eqref{nu*(t)}, evaluating this function at $Z=0$ and $\mu=\mu^*_{-n}(t)$  gives the iterated distance as
\begin{equation}\label{eq:paratan:1}
\nu^*_{-n}(t) = x^{*}_{-n}(t)-x^\u_{-n}(0,t),
\end{equation}
where $x^\u_{-n}$ is the $x$-component of the defining function for $\ell^\u_{-n,t}$, and
\begin{equation*}\label{eq:paratan:2}
x^{*}_{-n}(t):=\mathring x^\s_{-n}(0,\mu^*_{-n}(t),t).
\end{equation*}

Let $\omega(t)$ be given by Lemma~\ref{lem:contactplane}. This lemma says that  the tangency point of $\S_{-n,t}$ with $\ell^u_{-n,t}+\nu^*_{-n}(t)$ is also the contact point of $S_{-n,t}$ with the hyperplane $H_{\omega(t;\ii)}(t)$. Equating the $x$-components of these two points, yields
$$
x^{\u}_{-n}(y^*_{-n}(t),t)+\nu^*_{-n}(t;\ii)=x'_{-n}(\omega(t),t).
$$
Denoting
$$y^*_{-n}(t):=y'_{-n}(\omega(t),t),$$
and using \eqref{eq:paratan:1}, we find
\begin{equation}\label{eq:scalar-tip}
 x^*_{-n}(t)=x'_{-n}(\omega(t),t)-x^\u_{-n}(y^*_{-n}(t),t)+x^\u_{-n}(0,t).
\end{equation}
We separate $x^\u_{-n}(0,t)$ in~\eqref{eq:paratan:1} so that the unstable leaf enters~\eqref{eq:scalar-tip} as a difference of two values of $x^\u_{-n}$. 
While $\p_t^k x^\u_{-n}(0,t)=O(\eps)$ by \eqref{leavesESTfam}, the same estimate implies
\begin{equation}\label{eq:Sstrait:4a}
\p_t^k\lp x^\u_{-n}(y,t)-x^\u_{-n}(0,t)\rp=\int_0^1\p_y\p_t^k x^\u_{-n}(sy,t)\,y\d s=O(\rho\eps+\eps^2).
\end{equation}

We now write explicitly the dependence of all equations on the unstable leaf, i.e., on the itinerary $\ii$.
Let $\II_{t_0}$ be the itinerary map of Proposition~\ref{prop:foldingarray} at a fixed $t_0$.
\begin{lem}\label{lem:tipcomp}
Let $\{\S_t\}$ be any  $R$-folding manifold family. For every $t_0\in \t$,  $\ii\in \II_{t_0}(\Sigma_M)$, $n\geq 0$ and $k$ with $1\leq |k|\leq K$, if  for some $C_R>0$ depending on $R$,
\begin{equation}\label{eq:tip-lower} 
\|\p_t^{k_1}\Theta_{-n}(\cdot,t_0;\ii)\|_{C^{K+1-|k_1|}}\leq C_R\cdot \eps,\qquad 1\leq |k_1|<|k|, \end{equation}
then 
\begin{equation}\label{eq:tipcomparison} 
\p_t^k x^*_{-n}(t_0;\ii)=\left.(\p_t^k x'_{-n}-p\,\p_t^k y'_{-n})\right|_{(\omega(t_0;\ii),t_0)}+O(\rho\eps)+O_R(\eps^2),
\end{equation}
where $\omega(t;\ii)$ is given by Lemma~\ref{lem:contactplane} at the tangency point   of $\S_{-n,t}$ with the translated unstable leaf $\ell^\u_{-n,t}(\ii)+\nu^*_{-n}(t;\ii)$, and  the constant in $O(\rho\eps)$ is independent of $R$. In particular, the estimate \eqref{eq:tipcomparison}  holds automatically when $|k|=1$.
\end{lem}

\begin{proof}
Since $\ii$ is fixed, we omit it in the proof.

\noindent\textbf{(1) First derivatives.} 
Substituting the contact function $(x'_{-n},y'_{-n},q'_{-n})$ of $\S_{-n,t}$ into \eqref{eq:topbot:3} with setting $k=0$, and expanding $d_\omega$, yields
\begin{equation}\label{eq:tipcomp:1} 
\p_z x'_{-n}=q'_{-n}+p\,\p_z y'_{-n},\qquad \p_p x'_{-n}=p\,\p_p y'_{-n}.
 \end{equation}
Denote  $q^*_{-n}(t):=q'_{-n}(\omega(t),t)$. Recall that by our convention $\p_t$ means the first derivative  $\p_{t_j}$ for some $j$ when $d_t>1$. Differentiating the first term of~\eqref{eq:scalar-tip} and using \eqref{eq:tipcomp:1}  gives
\begin{equation}\label{eq:tipcomp:2} 
\begin{aligned} 
\p_t\bigl[x'_{-n}(\omega(t ),t)\bigr] & = \left.\p_t x'_{-n}\right|_{(\omega,t)}+q^*_{-n}\,\p_t z(t )+p\,\left.\p_\omega y'_{-n}\right|_{(\omega,t)}\,\p_t \omega(t )\\ & = \left.(\p_t x'_{-n}-p\,\p_t y'_{-n})\right|_{(\omega,t)}+q^*_{-n}\,\p_t z(t )+p\,\p_t y^*_{-n}(t ), 
\end{aligned}
 \end{equation} 
where the last line is obtained  by differentiating $y^*_{-n}(t )=y'_{-n}(\omega(t ),t)$.

 The first equation in~\eqref{eq:Sstrait:2} gives $z(t )=z^\u_{-n}(y^*_{-n}(t ),t)$, where $z^\u_{-n}$ is the $z$-component of $\ell^\u_{-n,t}$. We have 
 $$
\p_t z(t ) = \left.\p_t z^\u_{-n}\right|_{(y^*_{-n},t)}+\left.\p_y z^\u_{-n}\right|_{(y^*_{-n},t)}\,\p_t y^*_{-n}(t ).
 $$
Substituting this into \eqref{eq:tipcomp:2}, yields
\begin{equation}\label{eq:tipcomp:3} 
\begin{aligned}
 \p_t\bigl[x'_{-n}(\omega(t),t)\bigr] &= \left.(\p_t x'_{-n}-p\,\p_t y'_{-n})\right|_{(\omega,t)}+q^*_{-n}\,\left.\p_t z^\u_{-n}\right|_{(y^*_{-n},t)} \\ &\quad+\Bigl(p+q^*_{-n}\,\left.\p_y z^\u_{-n}\right|_{(y^*_{-n},t)}\Bigr)\,\p_t y^*_{-n}(t). 
 \end{aligned} 
 \end{equation}

Differentiating the second term of~\eqref{eq:scalar-tip}, we get	
\begin{equation}\label{eq:tipcomp:4} 
\begin{aligned} 
\p_t \bigl[x^\u_{-n}(y^*_{-n}(t ),t)\bigr]  = \left.\p_t x^\u_{-n}\right|_{(y^*_{-n},t)}+\left.\p_y x^\u_{-n}\right|_{(y^*_{-n},t)}\,\p_t y^*_{-n}(t ).
\end{aligned}
 \end{equation}
The sought $\p_t x^*_{-n}$ is obtained by subtracting \eqref{eq:tipcomp:4} from  \eqref{eq:tipcomp:3} and then adding $\p_t x^\u_{-n}(0,t)$. Using the second equation in~\eqref{eq:Sstrait:2}, we find that  the coefficient of $\p_t y^*_{-n}(t )$ vanishes, and hence 
\begin{equation}\label{eq:tipcomp:5} 
\begin{aligned} 
\p_t x^*_{-n}(t ) & = \left.(\p_t x'_{-n}-p\,\p_t y'_{-n})\right|_{(\omega,t)}+q^*_{-n}\,\left.\p_t z^\u_{-n}\right|_{(y^*_{-n},t)}\\ &\quad -\left.\p_t x^\u_{-n}\right|_{(y^*_{-n},t)}+\p_t x^\u_{-n}(0,t). 
\end{aligned} 
\end{equation}

\noindent\textbf{(2) Higher derivatives.} 
Now suppose $|k|\geq 2$.
We apply the remaining $|k|-1$ derivatives of $\p_t^k$ to~\eqref{eq:tipcomp:5} and set $t=t_0$.  Using~\eqref{eq:tipcomp:5}, we find
\begin{equation}
\label{eq:tipcomp:6}
\begin{aligned}
\p_t^k x^*_{-n}(t_0;\ii)=&\left.(\p_t^k x'_{-n}-p\,\p_t^k y'_{-n})\right|_{(\omega(t_0),t_0)}+q^*_{-n}(t_0)\,\left.\p_t^k z^\u_{-n}\right|_{(y^*_{-n}(t_0),t_0)}\\
&-\left.\p_t^k x^\u_{-n}\right|_{(y^*_{-n}(t_0),t_0)}+\p_t^k x^\u_{-n}(0,t_0) + \sum Q.
\end{aligned}
\end{equation}
Here, each term $Q$ in the last sum has a factor $Q_1$ which is a derivative of $\omega(t)$, $p(t)$, $y^*_{-n}(t)$ or $q^*_{-n}(t)$. This derivative has order between $1$ and $|k|-1$, so \eqref{eq:tip-lower} allows us to apply~\eqref{eq:tiplowercontact} to get an $O_R(\eps)$ bound for $Q_1$ (recall that $y^*,q^*$ are just the short expressions of $y',q'$ in the definition of $\Theta$, see \eqref{foldingfamstrai}).

The term $Q$ also has a factor $Q_2$ that is a component of one of the derivatives
$$
\left.\p_\omega^a\p_t^{k_1}(x'_{-n},y'_{-n})\right|_{(\omega(t_0),t_0)}
\qquad\text{or}\qquad
\left.\p_y^a\p_t^{k_1}(x^\u_{-n},z^\u_{-n})\right|_{(y^*_{-n}(t_0),t_0)},
$$
where $1\leq |k_1|\leq |k|-1$ and $|a|+|k_1|\leq |k|$.   The first one is $O_R(\eps)$ by~\eqref{eq:tip-lower}, and the second is $O(\eps)$ by~\eqref{leavesESTfam}. Thus each product contains two factors of order $O_R(\eps)$. The remaining factors in \(Q\) are uniformly bounded by \eqref{eq:zpdomain}, \eqref{eq:q'} and \eqref{eq:tiplowercontact}.
As a result,   the term $Q$ has order $O_R(\eps^2)$, and so is the sum.

The difference of $\p^k_t x^\u_{-n}$ in the second line of \eqref{eq:tipcomp:6} is bounded by $O(\rho\eps+\eps^2)$ by \eqref{eq:Sstrait:4a}. By \eqref{leavesESTfam} and the boundedness of  $q^*_{-n}$ just showed, the  second term in the first line is also bounded by $O(\rho\eps+\eps^2)$. We therefore obtain \eqref{eq:tipcomparison}.
\end{proof}

\begin{lem}\label{lem:topbottom}
Fix any $C_1,C_2>0$. For all sufficiently small $\rho$ and any $R>0$, there exist $\eps_{_R}>0$ and $0<\eta_{_R}<1$ such that the following holds for every $0<\eps<\eps_{_R}$, every $t_0\in \t$, and every $\eta_{_R}\eps$-stationary folding manifold family $\{\S_t\}$ with $C^{K+2}$ parametrization bound $R$.  For any $\ii,\ii'\in\II_{t_0}(\Sigma_M)$, we have
\begin{equation}\label{eq:topbottom00}
 |\p_t^k x^*_0(t_0;\ii)|<A\eps,\qquad
 |\p_t^k x^*_0(t_0;\ii)-\p_t^k x^*_0(t_0;\ii')|<C_2\eps,
 \qquad 1\leq |k|\leq K.
\end{equation}
If, for some $n\geq1$ and $1\leq j\leq K$, an itinerary $\ii\in\II_{t_0}(\Sigma_M)$ satisfies
\begin{equation}\label{eq:topbottom0}
 |\p_t^k x^*_{-n}(t_0;\ii)|\leq C_1\eps,\qquad 1\leq |k|\leq j,
\end{equation}
then, for every $\ii'\in\II_{t_0}(\Sigma_M)$ that is $n$-close to $\ii$ in the sense of Definition~\ref{defi:N-close}, we have
\begin{equation}\label{eq:topbottom2}
 |\p_t^k x^*_{-n}(t_0;\ii)-\p_t^k x^*_{-n}(t_0;\ii')|<C_2\eps,\qquad 1\leq |k|\leq j.
\end{equation}
\end{lem}

\begin{proof}
We first prove~\eqref{eq:topbottom00}. At $n=0$, choose $0<\eta_{_R}<1$ so that $C_R\cdot\eta_{_R}\leq\rho$, where $C_R$ is the constant in~\eqref{eq:scalarroot}. Since $\{\S_t\}$ is $\eta_{_R}\eps$-stationary,  $\|\p_t^k\Theta_0\|_{C^{K+1-|k|}}\leq \rho\eps$ for each $1\leq |k|\leq K$ by~\eqref{eq:scalarroot}. Thus, the condition~\eqref{eq:tip-lower} of Lemma~\ref{lem:tipcomp} holds at every $k$ and  \eqref{eq:tipcomparison}  holds. Since $x'_{0}$ and $y'_{0}$ are components of $\Theta_0$, the different on the right-hand side of \eqref{eq:tipcomparison} is also $O(\rho\eps)$. As a result, we have, for every itinerary $\ii\in\II_{t_0}(\Sigma_M)$,
\begin{equation}\label{eq:topbot:1}
|\p_t^k x^*_0(t_0;\ii)|\leq C\rho\eps+C_R\cdot\eps^2<\min\{A,C_2/2\}\eps,\qquad 1\leq|k|\leq K,
\end{equation}
for all sufficiently small $\rho$ and  $\eps_{_R}$. This proves both inequalities in~\eqref{eq:topbottom00}.

We next prove \eqref{eq:topbottom2}, using the following result.
\begin{claim*}
There exists $C>0$, independent of $R,t_0,\ii,n,j$ chosen in the lemma, such that the following hold for all $1\leq |k|\leq j$:
\begin{gather}
\max_{0\leq m\leq n}\|\p_t^k\Theta_{-m}(\cdot,t_0;\ii)\|_{C^{K+1-|k|}}\leq C_R\cdot\eps,
\label{eq:topbot:4a}\\[5pt]
U_k\leq C\eps+C_R\cdot\eps^2,\qquad V_k\leq C\rho\eps+C_R\cdot\eps^2, \label{eq:topbot:6}
\end{gather}
where $U_k$ and $V_k$ are defined in \eqref{eq:UV}.
\end{claim*}

Estimate \eqref{eq:topbot:4a} shows that the condition of Lemma~\ref{lem:tipcomp} is satisfied for all $1\leq |k|\leq j$ and hence~\eqref{eq:tipcomparison} holds for all those $k$.
Take any $\ii'$ that is $n$-close to $\ii$. Their first $n$ symbols give the same iterated folding manifold $\S_{-n,t}$ near $t_0$ by~\eqref{eq:iteratedSfam}. Since  definition \eqref{foldingfamstrai} of $\Theta_{-m}$ does not depend on unstable leaves, for each $0\leq m\leq n$,  it is the same for $\ii$ and $\ii'$. Applying~\eqref{eq:tipcomparison} to both $\ii$ and $\ii'$, subtracting and then integrating~\eqref{eq:topbot:3} along the segment from $\omega(t_0;\ii')$ to $\omega(t_0;\ii)$, we obtain
\begin{equation}\label{eq:topbot:7}
\begin{aligned}
&\p_t^k x^*_{-n}(t_0;\ii)-\p_t^k x^*_{-n}(t_0;\ii')\\
&\quad=\Bigl(\int_{\omega(t_0;\ii')}^{\omega(t_0;\ii)}\p_t^k q'_{-n}(\omega,t_0)\d z-\p_t^k y'_{-n}(\omega,t_0)\d p\Bigr)+O(\rho\eps)+O_R(\eps^2),
\end{aligned}
\end{equation}
which, together with \eqref{eq:UV} and \eqref{eq:topbot:6},  implies
\begin{equation}\label{eq:topbot:15}
\begin{aligned}
\bigl|\p_t^k x^*_{-n}(t_0;\ii)-\p_t^k x^*_{-n}(t_0;\ii')\bigr|
&\leq C\rho\eps+C_R\cdot\eps^2.
\end{aligned}
\end{equation}
This gives \eqref{eq:topbottom2} for all sufficiently small $\rho$ and $\eps_{_R}$, with possibly a different $C$.

We now prove the claim.
We first estimate the variation of $\p_t^k x'_{-m}(\cdot,t_0;\ii)$ on $\Pi_H$.
Substituting $x'_{-m},y'_{-m},q'_{-m}$ into~\eqref{eq:topbot:3} and then integrating both sides along a segment connecting   $\omega_1,\omega_2\in \Pi_H$, we obtain
\begin{equation*}
\begin{aligned}
&\lp\p_t^k x'_{-m}(\omega_2,t_0;\ii)-p_2\,\p_t^k y'_{-m}(\omega_2,t_0;\ii)\rp -\lp\p_t^k x'_{-m}(\omega_1,t_0;\ii)-p_1\,\p_t^k y'_{-m}(\omega_1,t_0;\ii)\rp\\
&=\int_{\omega_1}^{\omega_2}\p_t^k q'_{-m}(\omega,t_0;\ii)\d z-\p_t^k y'_{-m}(\omega,t_0;\ii)\d p.
\end{aligned}
\end{equation*}
With $V_k$ defined in~\eqref{eq:UV}, the integral and $p\,\p_t^k y'_{-m}$  are  bounded by $CV_k$, since $p$ varies in a compact set. Hence
\begin{equation}\label{eq:topbot:4}
\big|\p_t^k x'_{-m}(\omega_1,t_0;\ii)-\p_t^k x'_{-m}(\omega_2,t_0;\ii)\big|\leq CV_k,\qquad
1\leq |k|\leq j,\quad
 0\leq m\leq n.
\end{equation}

In what follows, we prove \eqref{eq:topbot:4a} and~\eqref{eq:topbot:6} by  induction on $|k|$. We begin with the induction step, as the base case will follow by the same argument.

\noindent\textbf{(1) Preliminaries for the induction step.} Fix $k$ with $2\leq |k|\leq j$. Assume that~\eqref{eq:topbot:4a} and~\eqref{eq:topbot:6} hold for every $k_1$ with $1\leq |k_1|<|k|$.  Observe that our hypothesis on \eqref{eq:topbot:4a} implies that condition~\eqref{eq:lower} of Lemma~\ref{lem:fulldericontrol2} and condition~\eqref{eq:tip-lower} of Lemma~\ref{lem:tipcomp} are both satisfied with the $n$-segment of $\ii$. Thus, the estimates \eqref{eq:error1}--\eqref{eq:grad} and \eqref{eq:tipcomparison} are valid for order $|k|$. Moreover, by~\eqref{eq:scalarroot} and the  choice of $\eta_{_R}$ in the proof of \eqref{eq:topbottom00}, we have
\begin{equation}\label{eq:topbot:8}
\|\p_t^k\Theta_0(\cdot,t_0)\|_{C^{K+1-|k|}}\leq C_R\cdot\eta_{_R}\eps\leq\rho\eps.
\end{equation}

\noindent\textbf{(2) Induction step.} We  first estimate $\p_t^k x'_{-m}$ for $0\leq m\leq n$. The constant $C>0$ below can change from line to line.
Solving  \eqref{eq:tipcomparison} for $\p_t^k x'_{-n}$, with using   \eqref{eq:topbottom0} and $\|\p_t^k y'_{-n}(\cdot,t_0)\|\leq V_k$ by~\eqref{eq:UV}, we find
\begin{equation}\label{eq:topbot:9}
\bigl|\p_t^k x'_{-n}(\omega(t_0;\ii),t_0)\bigr|\leq C_1\eps+CV_k+C\rho\eps+C_R\cdot\eps^2.
\end{equation}
Applying the variation estimate~\eqref{eq:topbot:4} between $\omega(t_0;\ii)$ and any $\omega\in\Pi_H$, yields
\begin{equation}\label{eq:topbot:10}
\|\p_t^k x'_{-n}(\cdot,t_0)\|\leq C_1\eps+CV_k+C\rho\eps+C_R\cdot\eps^2.
\end{equation}

Next, fix  an $m$ with $0\leq m<n$ and take $\omega\in\Pi_H$. Since $\|\p_t^k x'_{-m-1}\|
\leq U_k$ by~\eqref{eq:UV} and $\p_t^k P_{i_{m+1}}$ is uniformly bounded by~\eqref{eq:polycon}, sorting terms in~\eqref{eq:error1} gives
\begin{equation*}\label{eq:topbot:11}
\begin{aligned}
\bigl|\p_t^k x'_{-m}(\zeta_{-m-1}(\omega,t_0),t_0)\bigr|
&\leq (\a+C\rho)U_k+C\rho V_k+C\eps+C_R\cdot\eps^2.
\end{aligned}
\end{equation*}
 Applying~\eqref{eq:topbot:4} between the point $\zeta_{-m-1}(\omega,t_0)$  and any point of $\Pi_H$, yields
\begin{equation}\label{eq:topbot:12}
\|\p_t^k x'_{-m}(\cdot,t_0)\|\leq(\a+C\rho)U_k+CV_k+C\eps+C_R\cdot\eps^2,\qquad 0\leq m<n.
\end{equation}

Taking the maximum of~\eqref{eq:topbot:10} and~\eqref{eq:topbot:12} over $0\leq m\leq n$, we get
\begin{equation}\label{eq:topbot:5}
U_k\leq(\a+C\rho)U_k+CV_k+C(1+C_1)\eps+C_R\cdot\eps^2.
\end{equation}
Since $y'_0,q'_0$ are components of $\Theta_0$, we find from \eqref{eq:error2} and estimate~\eqref{eq:topbot:8} that
\begin{equation}\label{eq:topbot:13}
\begin{aligned}
V_k&\leq C\rho U_k+C\rho\eps+C_R\cdot\eps^2.
\end{aligned}
\end{equation}
Combining~\eqref{eq:topbot:13} with \eqref{eq:topbot:5}  gives \eqref{eq:topbot:6}.
Estimate \eqref{eq:topbot:4a} then follows from substituting~\eqref{eq:topbot:8} and~\eqref{eq:topbot:6} into~\eqref{eq:grad}. 

\noindent\textbf{(3) Base of the induction.} 
When $|k|=1$, \eqref{eq:topbottom0} and \eqref{eq:topbot:8} hold immediately. Since the conditions of Lemma~\ref{lem:fulldericontrol2} and  Lemma~\ref{lem:tipcomp} are now satisfied vacuously, we also have \eqref{eq:error1}--\eqref{eq:grad} and \eqref{eq:tipcomparison}. Thus,  all the  estimates required for the above argument  hold for  $|k|=1$.
\end{proof}

\begin{lem}\label{lem:keyrelation}
Take any $t_0\in\t$, integer $0\leq j\leq K-1$ and any folding manifold family $\{\S_t\}$ as in Proposition~\ref{prop:paratangency}. Suppose that there exists a $C^j$-paratangency between $\S_t$ and $\ell^\u_t$ at $t=t_0$ on a selected itinerary $\ii=(i_{n})$. Then, for all $n\geq0$ and $|k|=j+1$, we have
\begin{equation}\label{eq:key:1}
\p^k_t x^*_{-n-1}(t_0;\ii) = \lp\a^{-1}+O(\rho)\rp\,\p^k_t x^*_{-n}(t_0;\ii) - \a^{-1}\eps \,\p^k_t P_{i_{n+1}}(t_0)+O(\rho\eps+\eps^2).
\end{equation}
\end{lem}
\begin{proof}
Since $\ii$ is fixed, we omit it below. Fix $n\geq0$ and write $i=i_{n+1}$. The backward iterates $\ell^\u_{-n,t}$ and $\ell^\u_{-n-1,t}$ satisfy $\ell^\u_{-n,t}=F_i(\ell^\u_{-n-1,t})$, where $F_i$ is given by~\eqref{psifam}. As in~\eqref{straightenpara2}, we straighten the domain and image coordinates by writing
\begin{equation}\label{eq:key:1a}
\begin{aligned}
X&=x-x^\u_{-n-1}(y,t), & Z&=z-z^\u_{-n-1}(y,t),\\
\bar X&=\bar x-x^\u_{-n}(\bar y,t), & \bar Z&=\bar z-z^\u_{-n}(\bar y,t).
\end{aligned}
\end{equation}
In these coordinates, $\ell^\u_{-n-1,t}$ is given by $\{X=0,Z=0\}$ and $\ell^\u_{-n,t}$ by $\{\bar X=0,\bar Z=0\}$. The first line of formula~\eqref{psifam} now takes the form
\begin{equation}\label{eq:key:2}
\bar X+x^\u_{-n}(0,t)=\a X+\a x^\u_{-n-1}(0,t)+\b_i+\eps P_{i_{n+1}}(t)+\hat\psi_{i,1}(X,\bar y,Z,t),
\end{equation}
where 
$\hat\psi_{i,1}$ is the sum of $\a(x^\u_{-n-1}(y,t)-x^\u_{-n-1}(0,t))-(x^\u_{-n}(\bar y,t)-x^\u_{-n}(0,t))$ and $\psi_{i,1}$ with the substitution \eqref{eq:key:1a}, and satisfies
$$
|\p_t^k\hat\psi_{i,1}(X,\bar y,Z,t)|=O(\rho\eps+\eps^2),\qquad 1\leq |k|\leq K.
$$
This bound can be obtained by similar arguments as in the proof of Lemma~\ref{lem:leavesESTfam}, which we hence omit.
Since $F_i(\ell^\u_{-n-1,t})=\ell^\u_{-n,t}$, setting $X=Z=\bar X=\bar Z=0$ in~\eqref{eq:key:2} gives, for every fixed $\bar y$,
\begin{equation}\label{eq:key:3}
x^\u_{-n}(0,t)=\a x^\u_{-n-1}(0,t)+\b_i+\eps P_{i_{n+1}}(t)+\hat\psi_{i,1}(0,\bar y,0,t).
\end{equation}

For $|k|=j+1$, applying~\eqref{eq:paratan:1} to $\nu^*_{-n-1}$ gives
$$
\p_t^k x^*_{-n-1}(t_0)=\p_t^k\nu^*_{-n-1}(t_0)+\p_t^k x^\u_{-n-1}(0,t_0).
$$
By Corollary~\ref{cor:paratan}, the value and all derivatives of $\nu^*_{-n-1}$ through order $j$ vanish at $t_0$. Thus the hypothesis of Lemma~\ref{lem:dist2} holds, and solving~\eqref{distderi} for $\p_t^k\nu^*_{-n-1}(t_0)$ gives
$$
\p_t^k\nu^*_{-n-1}(t_0)=\lp\a^{-1}+O(\rho)\rp\,\p_t^k\nu^*_{-n}(t_0).
$$
Hence
\begin{equation}\label{eq:key:4}
\begin{aligned}
\p_t^k x^*_{-n-1}(t_0)
&=\lp\a^{-1}+O(\rho)\rp\,\p_t^k\nu^*_{-n}(t_0)+\p_t^k x^\u_{-n-1}(0,t_0)\\
&=\lp\a^{-1}+O(\rho)\rp\,\p_t^k x^*_{-n}(t_0)+O(\rho)\,\p_t^k x^\u_{-n}(0,t_0)\\
&\quad-\a^{-1}\,\p_t^k x^\u_{-n}(0,t_0)+\p_t^k x^\u_{-n-1}(0,t_0),
\end{aligned}
\end{equation}
where we used~\eqref{eq:paratan:1} for the second equality. Finally, differentiating~\eqref{eq:key:3} at fixed $\bar y$ and substituting for $\p_t^k x^\u_{-n}(0,t_0)$ in the second equality of~\eqref{eq:key:4} yields
$$
\begin{aligned}
\p_t^k x^*_{-n-1}(t_0)
&=\lp\a^{-1}+O(\rho)\rp\,\p_t^k x^*_{-n}(t_0)+O(\rho)\,\p_t^k x^\u_{-n}(0,t_0)\\
&\quad-\a^{-1}\lp\eps\,\p_t^k P_{i_{n+1}}(t_0)+\p_t^k\hat\psi_{i,1}(0,\bar y,0,t_0)\rp.
\end{aligned}
$$
This proves~\eqref{eq:key:1}, since $\p_t^k x^\u_{-n}(0,t_0)=O(\eps)$ by~\eqref{leavesESTfam} and $\p_t^k\hat\psi_{i,1}(0,\bar y,0,t_0)=O(\rho\eps+\eps^2)$.
\end{proof}

\subsection{Construction of the polynomial perturbations}\label{sec:poly}
We now define the perturbation polynomials $P^m$ in~\eqref{psifam}, which will be used to control the derivatives $\p_t^k x^*_{-n}$ and hence $\p_t^k\nu^*_{-n}$ by~\eqref{eq:paratan:1}. We will show that, at each step $n$ and for a set of itineraries $\ii$, the values $(\a\eps)^{-1}\,\p_t^k x^*_{-n}(t_0;\ii)$ under consideration lie in a fixed interval $I$. We cover $I$ by several overlapping subintervals $I_w$ and, for each $k$ with $1\leq |k|\leq K$ and $t_0\in\t$, choose one subinterval containing the values for all  $n$-close itineraries. We then associate one polynomial $P^{m(\w)}$ with each combination of choices of such subintervals. The polynomial will be constructed so that $|(\a\eps)^{-1}\,\p_t^k x^*_{-n}(t_0;\ii)-\a^{-1}\,\p_t^k P^{m(\w)}(t_0)|<5\a/4$. Let us explain this precisely below.

Recall that the parameter $t$ belongs to a ball $\t\subset \mathbb{R}^{d_t}$.
Set $\K_0=\emptyset$. For $1\leq j\leq K$, denote
$$
\K_{ j}:=\{k \in \mathbb{N}_0^{d_t}: 1\leq |k|\leq j\},\qquad
\K:=\K_K,
$$
where $\mathbb{N}_0=\mathbb{N}\cup\{0\}$.
We  enumerate the multi-indices in $\K$ as $k(\ell)$ such that
\begin{equation}\label{enumk}
\K_{j} =\{k(\ell)\}_{\ell=1}^{|\K_j|}.
\end{equation}
So, the indices $k$ of order $1\leq |k|\leq j$ are exactly the first $|\K_j|$ indices. For $k\in\K$, we also use the map
$$
k\mapsto \ell(k)
$$
to retrieve the position of the multi-index $k$ in the above enumeration.

Denote
 \begin{equation}\label{Sigmaw}
W:=\floor{4 \a^{-1}},\qquad
 \Omega_{\K}:= \{-W,-W +1,\dots,W\}^{|\K|}\subset \mathbb{Z}^{|\K|}.
 \end{equation}
  Since the number of different multi-indices $k$ of order $j$ is  $\begin{psmallmatrix}
j+d_t -1 \\ j
\end{psmallmatrix}$,  we have $|\Omega_\K|=M$ by \eqref{M}.  Each element of $ \Omega_\K$ is a sequence $\w=(w_\ell)$ of $|\K|$ integers in $[-W,W]$. Let us  fix any  bijection
\begin{equation}\label{enumm}
 \Omega_\K \to  \{1,2,\dots,M\},\qquad \w=(w_\ell)\mapsto m(\w).
\end{equation}
We define the polynomials $P^m(t)$ in Section~\ref{sec:polydefi} as
\begin{equation}\label{poly2}
P^{m(\w)}(t)
= \a^{2}\sum_{\ell=1}^{|\K|}  \dfrac{w_\ell}{k(\ell)!}  t^{k(\ell)},
\end{equation}
where  $k(\ell)!=k_{1}(\ell)!\cdots  k_{d_t}(\ell)!$ with $k(\ell)=(k_{1}(\ell),\dots, k_{d_t}(\ell))$. We note the simple fact that, for any multi-index $k\in\K$,
\begin{equation}\label{poly3}
 \p_t^k P^{m(\w)}(0)=\a^2 w_{\ell(k)}.
\end{equation}

\begin{lem}\label{lem:polyderi2}
Take any $t_0\in\t$ and any $k\in\K$. Consider any scalar function $u(t)$ satisfying
$$
|\p_t^k u(t_0)|\leq 3.
$$
Then there exists an integer $a\in[-W,W]$ such that, for any $\w=(w_\ell)\in\Omega_\K$ with $w_{\ell(k)}=a$, one has
\begin{equation}\label{eq:polyderi:1}
|\p_t^k u(t_0)-\a^{-1}\,\p_t^k P^{m(\w)}(t_0)|<5\a/4.
\end{equation}
If $v(t)$ is any function satisfying
$$
|\p_t^k u(t_0)-\p_t^k v(t_0)|<\a/2,
$$
then~\eqref{eq:polyderi:1} also holds for $v$ with the same integer $a$.
\end{lem}

\begin{proof}
By~\eqref{eq:polycon}, it suffices to show that
$$
|\p_t^k u(t_0)-\a^{-1}\,\p_t^k P^{m(\w)}(0)|<\a
$$
and that the same inequality holds for $v$. Since $|\p_t^k u(t_0)|\leq 3<\a W$ by~\eqref{Sigmaw}, there exists an integer $a\in[-W,W]$ with $|\p_t^k u(t_0)-\a a|\leq\a/2$. Hence
$$
\p_t^k u(t_0)\in(\p_t^k u(t_0)-\a/2,\p_t^k u(t_0)+\a/2)\subset(\a a-\a,\a a+\a).
$$
By assumption, $\p_t^k v(t_0)$ also lies in the first interval. For every $\w$ with $w_{\ell(k)}=a$, formula~\eqref{poly3} gives $\a^{-1}\,\p_t^k P^{m(\w)}(0)=\a a$, proving the lemma.
\end{proof}

\subsection{Creation of paratangencies: Proof of Proposition~\ref{prop:paratangency}}\label{sec:proofpara}
We begin with some notation.
For an integer $L$ with $0\leq L\leq |\K|$, we say that $C\subset \Omega_\K$ is an $L$-cylinder if $C$ consists of all sequences in $\Omega_\K$ with the same first $L$ symbols. In particular, $C=\Omega_\K$ when $L=0$.

We consider marked trees $\T$ whose vertices are labelled by cylinders of $\Omega_\K$ and whose edges are labelled by elements of $\Omega_\K$. A vertex labelled by a cylinder $C$ has exactly $|C|$ edges starting from it, which are labelled by distinct sequences $\w\in C$.

A tree $\T$ is called an $L$-tree if all the labelling cylinders are $L$-cylinders. With the root of the tree at level 1, the $n$-th level of an $L$-tree has $(2W+1)^{(|\K|-L)(n-1)}$ vertices. Note that the 0-tree is uniquely defined up to permutation of the edges, as all labelling cylinders are equal to $\Omega_\K$. Note also that any $|\K|$-tree consists of just one path.

For $n\geq 1$,   denote by $\Q_n$ the collection of cylinders that label the vertices at level $n$ of $\T$, and also write $\T=\{\Q_n\}$. Note that two vertices at the same level can be labelled by the same cylinder, and we count them separately in $\Q_n$,
The first collection $\Q_1$ contains one cylinder, denoted by $C_\emptyset$, i.e., $\Q_1=\{C_\emptyset\}$.
Each cylinder in $\Q_{n+1}$ is labelled by the unique path leading to it. Namely,
for $C\in \Q_{n+1}$, if $\w_s$ labels the $s$-th edge ($1\leq s\leq n$) in the path leading to $C$, then we write $C=C_{m_1\cdots m_n}$, where $m_s=m(\w_s)$ and the map $m(\w)$ is defined by \eqref{enumm}. So,
\begin{equation*}
\Q_{n+1}= \{C_{m_1\cdots m_n}: m_s=m(\w_s),\;\w_s\in C_{m_1\cdots m_{s-1}}\in \Q_s,\; 1\leq s\leq n \}.
\end{equation*}

We say that an infinite sequence $\m=(m_n)\in \Sigma_M$ (recall that $\Sigma_M=\{1,\dots,M\}^\mathbb{N}$) is {\em admissible} for a tree $\T$ if the tree contains the path $\w_1\cdots\w_n\cdots$ such that $m_n=m(\w_n)$, i.e., the path
\begin{equation}\label{eq:path}
C_\emptyset
\xlongrightarrow{\w_1}
C_{m_1}\in\Q_2
\xlongrightarrow{\w_2} C_{m_1 m_2}\in\Q_3
\xlongrightarrow{\w_3} \cdots
\xlongrightarrow{\w_n} C_{m_1\cdots m_n} \in\Q_{n+1}
\xlongrightarrow{\w_{n+1}} \cdots.
\end{equation}
Similarly, we define finite admissible sequences $\m_n=(m_1,\dots,m_n)$ by paths of length $n$ that start from level 1. We denote the sets of infinite and length-$n$ admissible sequences by $\Adm(\T)$ and $\Adm_n(\T)$, respectively.

For the 0-tree $\T^0$, it is immediate from \eqref{enumm} that
\begin{equation}\label{eq:tree0}
\Adm(\T^0)=\Omega_\K^\mathbb{N}=\Sigma_M.
\end{equation}
 Set $\K_0=\emptyset$, so $|\K_0|=0$.

\begin{lem}\label{lem:paratan}
Take any $t_0\in\t$ and  integer $0\leq j \leq K-1$.
Suppose that there exists a $|\K_j|$-tree $\T$ such that, for every  $\m\in\Adm(\T)$,  the folding manifold $\S_t$ has  a $C^j$-paratangency at $t=t_0$ with the leaf $\ell^\u_t(\II_{t_0}(\m))$, where $\II_{t_0}$ is the itinerary map given by  Proposition~\ref{prop:foldingarray}.
Then, there exists a $|\K_{j+1}|$-subtree $\T'$ of $\T$ such that
$\S_t$ has  a $C^{j+1}$-paratangency at $t=t_0$ with  $\ell^\u_t(\II_{t_0}(\m'))$ for every $\m'\in\Adm(\T')$.
\end{lem}

The proposition follows immediately from this lemma.

\begin{proof}[Proof of Proposition~\ref{prop:paratangency}]
It follows from Lemma~\ref{lem:blenderperturb} and Proposition~\ref{prop:tangency} that, for every $t_0\in\t$, $\S_t$ has a $C^0$-paratangency  with $\ell^\u_t(\ii)$  at $t=t_0$ for every $\ii\in \II_{t_0}(\Sigma_M)$. For $K=0$ this proves the proposition. For $K\geq 1$, by \eqref{eq:tree0}, the 0-tree $\T^0$ satisfies the condition of Lemma~\ref{lem:paratan} with $j=0$. This gives a $|\K_1|$-subtree $\T^1$ with $C^1$-paratangencies.
Applying Lemma~\ref{lem:paratan} repeatedly $K-1$ more times, we obtain a $|\K|$-tree $\T^K$  such that  $\S_t$ has a $C^K$-paratangency  with $\ell^\u_t(\ii)$  at $t=t_0$ for every $\ii\in \II_{t_0}(\Adm(\T^K))$.
\end{proof}

\begin{rem}\label{rem:uncount2}
Since a $|\K|$-tree is just a path, there is a unique sequence $\m$ such that $\Adm(\T^K)=\{\m\}$ in the proof of Proposition~\ref{prop:paratangency}, giving an itinerary  $\II_{t_0}(\m)$. By enlarging the arrays in the current $M$-arrayed blender,  one can produce uncountably many $C^K$-paratangencies. For example, take $\K^\new=\{k\in\mathbb N_0^{d_t}:1\leq |k|\leq K+1\}$. Perform the same construction as for $C^{K+1}$-paratangencies, and stop once $\T^K$ is obtained  in the proof of Proposition~\ref{prop:paratangency}. We then have
$$
\card\Adm(\T^K)=\card \Bigl( \lp \{-W,\dots,W\}^{|\K^\new|-|\K_K| }\rp^\mathbb{N} \Bigr).
$$
The uncountability of $\II_{t_0}(\Adm(\T^K))$ then follows from the injectivity of $\II_{t_0}$ in Proposition~\ref{prop:foldingarray}.
\end{rem}

\begin{proof}[Proof of Lemma~\ref{lem:paratan}]
We drop the dependence of $\II$ on $t_0$ for brevity.
It suffices to show that there exists a $|\K_{j+1}|$-subtree $\T'$ such that, for every $\m\in\Adm(\T')$,
\begin{equation}\label{eq:treen:1}
 |\p_t^k x^*_{-n}(t_0;\II(\m))|<2A\eps,
 \qquad n\geq1,\quad |k|=j+1.
\end{equation}
Indeed, take any $\ii\in\II(\Adm(\T'))$. Since $\p_t^k x^\u_{-n}(0,t_0;\ii)$ satisfies~\eqref{leavesESTfam}, it follows from~\eqref{eq:paratan:1} and~\eqref{eq:treen:1} that
$$
 |\p_t^k\nu^*_{-n}(t_0;\ii)|<c,\qquad |k|=j+1,\quad n\geq1,
$$
for some constant $c$ uniform in $n$ and for all sufficiently small $\rho$ and $\eps$.
By assumption, there is already a $C^j$-paratangency between $\S_t$ and $\ell^\u_t(\ii)$ since $\II(\Adm(\T'))\subseteq\II(\Adm(\T))$. Therefore, by Corollary~\ref{cor:paratan}, we can apply Lemma~\ref{lem:dist2} with $|k|=j+1$. Taking $\rho$ small we find from \eqref{distderi} that
$$
 |\p_t^k\nu^*(t_0;\ii)| \leq  (A+C\rho)^n \cdot c \longrightarrow 0
 \qquad \text{as} \qquad  n\to\infty.
$$
This proves the sought $C^{j+1}$-paratangency.

\noindent\textbf{(1) Set up for the induction.}
We carry out the proof by induction on $n\geq1$ in the following way. Start with $\T_0:=\T$. Let $\Q_n$ be the collection of $|\K_j|$-cylinders at level $n$ in the tree $\T$. At level 1, we relabel the root by a $|\K_{j+1}|$-subcylinder $C'_\emptyset\subset C_\emptyset$, and trim the tree by cutting the edges that start from the root and are labelled by sequences not in $C'_\emptyset$. We also remove the corresponding child trees. This gives a trimmed tree $\T_1$. Inductively, let $\T_n$ be the tree that has been trimmed $n$ times. We relabel the vertices of $\T_n$ at level $n+1$ by $|\K_{j+1}|$-subcylinders, and then trim $\T_n$ accordingly to obtain $\T_{n+1}$.

Precisely, suppose that the collections $\Q'_1,\dots,\Q'_n$ of $|\K_{j+1}|$-cylinders are constructed such that, for the subtree
$$
 \T_n:=\{\Q'_1,\dots,\Q'_n,\Q^{(n)}_{n+1},\Q^{(n)}_{n+2},\dots\}\subseteq\T,
$$
one has for every $\m\in\Adm(\T_n)$ that
\begin{equation}\label{eq:treehypo}
 |\p_t^k x^*_{-s}(t_0;\II(\m))|<2A\eps,
 \qquad 1\leq s\leq n,\quad |k|=j+1.
\end{equation}
Here $\Q^{(n)}_s$, for $s\geq n+1$, consists of the cylinders in $\Q_s$ that remain after the trimming done at the previous $n$ steps.
The goal is to find a collection $\Q'_{n+1}$ of $|\K_{j+1}|$-cylinders, one for each vertex at level $n+1$ of $\T_n$, such that each $C'\in \Q'_{n+1}$ is a subcylinder of some $C\in \Q^{(n)}_{n+1}$, and,  for the subtree
$$
 \T_{n+1}:=\{\Q'_1,\dots,\Q'_n,\Q'_{n+1},\Q^{(n+1)}_{n+2},\dots\},
$$
inequality~\eqref{eq:treehypo} holds with $1\leq s\leq n+1$ for all $\m\in\Adm(\T_{n+1})$.

\noindent\textbf{(2) Induction step.}
Fix any admissible sequence $\m_n\in\Adm_n(\T_n)$ of length $n$, and let $\m\in\Adm(\T_n)$ be an infinite admissible sequence extending $\m_n$, i.e., its first $n$ symbols are given by $\m_n$. By assumption, there is a $C^j$-paratangency between $\S_t$ and $\ell^\u_t(\ii)$ at $t=t_0$, where $\ii=\II(\m)$. So, Lemma~\ref{lem:keyrelation} applies to all such leaves $\ell^\u_t(\ii)$. Using \eqref{eq:treehypo} at $s=n$, we can rewrite \eqref{eq:key:1} as
\begin{equation}\label{eq:treen:2}
 \p_t^k x^*_{-n-1}(t_0;\ii)=\a^{-1}\,\p_t^k x^*_{-n}(t_0;\ii)
 -\a^{-1}\eps\,\p_t^k P^{m_{n+1}}(t_0)+O(\rho\eps+\eps^2),\qquad |k|=j+1.
\end{equation}
By Proposition~\ref{prop:foldingarray}, the symbol $i_{n+1}$ of $\ii$ belongs to row $m_{n+1}$, so $P_{i_{n+1}}=P^{m_{n+1}}$ by \eqref{eq:polymi}.

Let us verify condition~\eqref{eq:topbottom0} of Lemma~\ref{lem:topbottom} through order $j+1$. For $|k|=j+1$, it is satisfied for any $C_1>2\a$ by setting $s=n$ in \eqref{eq:treehypo}. For $1\leq|k|\leq j$, the assumed $C^j$-paratangency gives $\p_t^k\nu^*_{-n}(t_0;\ii)=0$ by Corollary~\ref{cor:paratan}. Hence, by \eqref{eq:paratan:1} and \eqref{leavesESTfam},
$$
 \p_t^k x^*_{-n}(t_0;\ii)=\p_t^k x^\u_{-n}(0,t_0;\ii)=O(\eps).
$$
Thus~\eqref{eq:topbottom0} holds for $\ii=\II(\m)$ by choosing $C_1>2\a$ also larger than  the constant in the above $O(\eps)$ term. For any other $\m'\in\Adm(\T_n)$ extending $\m_n$, the itineraries $\II(\m')$ and $\ii=\II(\m)$ are $n$-close by Proposition~\ref{prop:foldingarray}. Applying~\eqref{eq:topbottom2} with $C_2=A^2/2$ gives
\begin{equation}\label{eq:treen:3}
 |\p_t^k x^*_{-n}(t_0;\II(\m))-\p_t^k x^*_{-n}(t_0;\II(\m'))|
 <A^2\eps/2,\qquad |k|=j+1.
\end{equation}

Fix any $k$ with $|k|=j+1$. By~\eqref{eq:treehypo}, the function $u(t):=(\a\eps)^{-1}x^*_{-n}(t;\II(\m))$ satisfies $|\p_t^k u(t_0)|<2$. Dividing~\eqref{eq:treen:3} by $\a\eps$ gives a difference smaller than $\a/2$ for every $\m'$ extending $\m_n$. Hence Lemma~\ref{lem:polyderi2} gives an integer $a\in[-W,W]$ such that, for every such $\m'\in\Adm(\T_n)$,
\begin{equation}\label{eq:treen:4}
 |\a^{-1}\,\p_t^k x^*_{-n}(t_0;\II(\m'))-\a^{-1}\eps\,\p_t^k P^{m(\w)}(t_0)|<5A\eps/4
\end{equation}
for any $\w=(w_\ell)$ with $w_{\ell(k)}=a$ (recall that $\ell(k)$ is the position of $k$ in the enumeration \eqref{enumk}).

Repeating this procedure for all $k$ with $|k|=j+1$, we find integers $a_k$ such that \eqref{eq:treen:4} holds for every $|k|=j+1$ and any $\w\in C^*:=\{\w\in\Omega_\K: w_{\ell(k)}=a_k\ \text{for every } |k|=j+1\}$. Let $C_{\m_n}$ be the $|\K_j|$-cylinder of $\Q^{(n)}_{n+1}$ corresponding to the path $\m_n$ (see \eqref{eq:path}). We set
$$
 C'_{\m_n}:=C_{\m_n}\cap C^*.
$$
This intersection is nonempty since the positions $\ell(k)$ for $|k|=j+1$ are precisely $|\K_j|+1,\dots,|\K_{j+1}|$ by~\eqref{enumk}, and a $|\K_j|$-cylinder has no restriction on symbols after position $|\K_j|$. By replacing all cylinders $C_{\m_n}\in\Q^{(n)}_{n+1}$ in $\T_n$ with the corresponding cylinders $C'_{\m_n}$ and trimming the tree accordingly, we obtain the subtree $\T_{n+1}$, where
$$
 \Q'_{n+1}:=\{C'_{\m_n}:\m_n\in\Adm_n(\T_n)\}.
$$
Since by construction every $\m\in \Adm(\T_{n+1})$ extends some  $\m_n\in\Adm_n(\T_n)$,  inequality \eqref{eq:treen:4} holds for all $\ii\in\II(\Adm(\T_{n+1}))$. Substituting \eqref{eq:treen:4} into \eqref{eq:treen:2}, we obtain \eqref{eq:treehypo} at $s=n+1$ by taking $\rho$ and then $\eps$ sufficiently small. For $1\leq s\leq n$ the bound follows from $\Adm(\T_{n+1})\subseteq\Adm(\T_n)$. The induction step is now complete.

\noindent\textbf{(3) Base of the induction.}
With the two estimates in \eqref{eq:topbottom00} in place of~\eqref{eq:treehypo} at $s=n$ and~\eqref{eq:treen:3} and $\m_0$ denoting the empty sequence so that any $\m\in\Adm(\T)$ extends $\m_0$, we can repeat the construction in Step~(2) with $n=0$ to obtain the cylinder $C^*$. With $C_\emptyset$ the unique cylinder in $\Q_1$, we then set
$$
 \Q'_1=\{C_\emptyset\cap C^*\}.
$$
Trimming the root gives $\T_1$ with \eqref{eq:treehypo} at $s=1$.

Finally, we conclude the proof of the lemma by taking $\T':=\{\Q'_1,\Q'_2,\dots\}$ with the edges left by the successive trimmings.
\end{proof}

\section{From paratangencies to infinitely many sinks}\label{sec:sinks}

It is well known that sinks can be created at the bifurcation of  a homoclinic  tangency. For a  family $\{g_t\}$ that generically unfolds  a quadratic homoclinic tangency to a strongly  dissipative saddle at $t=0$, there are parameter regions  $\Delta_n$ accumulating on $t=0$ such that $g_t$ has a sink for every $t\in \Delta_n$. However, the widths of these regions in the unfolding direction tend to zero, so we cannot directly use the classical result  to establish the genericity required in Theorem~\ref{thm:main:sinks}.  To overcome this difficulty, we will  create sinks on parameter regions of a fixed size  by using   the paratangencies constructed in Section~\ref{sec:paratangency}.

\subsection{Non-splitting tangencies from paratangencies: Proof of Theorem~\ref{thm:main:tangency}}\label{sec:non-splittan}

Let $\Lambda$ be an arrayed blender obtained from the NABS $F_{\a,\rho}$ of the original map $f$, where we omit the index set. Let   $\{g_t\}\in \DD(\t,\M)$ be any family of maps close to $f$ so that the continuation $\Lambda_t$ of  $\Lambda$ for $g_t$ is defined. Whenever we talk about an unstable leaf of $\Lambda_t$, we mean the local one, namely, the connected  piece of an unstable leaf that contains a point of $\Lambda_t$ and lies inside the   region $\Pi$ associated with $F_{\a,\rho}$.

We continue to use the notation in Section~\ref{sec:paratangency}.  
For the Lemmas~\ref{lem:flatten}--\ref{lem:flatten3} below, we take any folding manifold family  $\{S_t\}$ that is a compact piece of the stable manifold of a saddle $\hat O$ of $g$. So, this family admits a continuation $\{S'_t\}$ for any map $g'$ close to $g$.

\begin{lem}\label{lem:flatten}
Take any $C>0$ and any family $\{S_t\}$  of folding manifolds  of $\F_{\a,\rho}$. For all sufficiently small $\delta>0$ and $t^*\in \mathbb{R}^{d_t}$, if   $S_{t_0}$ has a $C^K$-paratangency with an unstable leaf $\ell^\u_{t_0}$ of $\Lambda_{t_0}$ for some $t_0\in  \t\cap [t^*-\delta,t^*+\delta]^{d_t}$, then  one can find a family $\{g'_t\}$ such that 
 \begin{itemize}[nosep]
 \item $\S'_t$ has a   non-splitting quadratic tangency with  $\ell^{\u\prime}_{t}$  on $\t\cap [t^*-\delta,t^*+\delta]^{d_t}$, where $\ell^{\u\prime}_t$ is the continuation of $\ell^\u_{t_0}$ for $g'_t$,
   \item $g'_t(P)  = g_t(P)$  if $P\notin U$ or $t\notin (t^*-4\delta,t^*+4\delta)^{d_t}$, where $U$ is a ball of radius at most $C$ around the tangency point on $g_{t_0}^{-1}(\ell^\u_{t_0})$, and
 \item $ \|g'_t- g_t\|_\C=o(1)_{\delta\to 0}$.
 \end{itemize}
\end{lem}
\begin{proof}
Let  $\nu^*(t)$ be  the splitting distance corresponding to the paratangency. By Definition~\ref{defi:dist},  the translated leaf $\ell^\u_t+\nu^*(t)$  (see \eqref{L}) has a quadratic tangency  with $\S_t$ at some point $Q_t$. 
It is clear from the construction that $Q_t$ is $C^K$ with respect to $t$. 
By compactness, we can take $\delta$ sufficiently small so that $Q_t \in g(U)$ for all $t\in\t\cap [t_0-3\delta,t_0+3\delta]^{d_t}$.
Take two small neighborhoods $V$ and $V'$ of $Q_t$ such that  $g_t^{-1}(\overline{V})\subset g_t^{-1}( V')\subset U$.  
Define
\begin{equation*}
\pp_{t}(x,y,z)=
\begin{cases}
(x+\chi(t)\cdot \nu^*(t),y,z) &\quad\mbox{if}\quad (x,y,z)\in V,\\
(x,y,z) &\quad \mbox{if}\quad (x,y,z)\notin V',
\end{cases}
\end{equation*}
where $\chi$ is a $C^K$ bump function such that 
$$
\chi(t)=
\begin{cases}
0 &\quad\mbox{if}\quad t\in \t\setminus (t_0-3\delta,t_0+3\delta)^{d_t},\\
1 &\quad \mbox{if}\quad t\in \t\cap [t_0-2\delta,t_0+2\delta]^{d_t}.
\end{cases}
$$
Since $[t^*-\delta,t^*+\delta]^{d_t}\subset [t_0-2\delta,t_0+2\delta]^{d_t}$ and the assumption of the paratangency gives $\nu^*(t)=o(\|t-t_0\|^K)$ by Definition~\ref{defi:paratan-n},  by taking $g'_t:=\pp_t\circ g_t$, the conclusions of the lemma hold with $S_{t}$ and $\pp_{t}(\ell^\u_{t})$.

What remains is to show that, near $Q_t$, the manifolds $\S_t$ and $\pp_t(\ell_t^\u)$ coincide with the continuations $\S'_t$ and $\ell_t^{\u\prime}$, respectively. It suffices to note that, since $\S_{t_0}\subset W^\s(\hat O_{t_0})$ by assumption, the point $Q_{t_0}$ converges forward to $\hat O_{t_0}$ and backward to $\Lambda_{t_0}$, and hence is non-recurrent. As a result, for all sufficiently small $U$ and $\delta$, the above perturbation does not change the pieces of $\S_t$ and $g_t^{-1}(\ell_t^\u)$ near $Q_{t_0}$ and $g_{t_0}^{-1}(Q_{t_0})$, respectively.
\end{proof}

To cover the full parameter set $\mathcal T$, we use a lattice-based perturbation scheme, similar to the one used in \citep{Ber:16}.
Let $f$ have $4^{d_t}$ pairwise disjoint arrayed blenders obtained from $\F_{\a,\rho}$, which are labelled as $\Lambda_{\tau}$ with $\tau \in  \{0,2,4,6\}^{d_t}$. Denote their continuations for $g_t$  by $\Lambda_{\tau,t}$.  Consider the following lattices:
\begin{equation}\label{eq:lattice}
L_{\tau,\delta}:=\delta\cdot (8\mathbb{Z}^{d_t} + \tau),\qquad
L^*_{\tau,\delta}:=\{t^*\in L_{\tau,\delta}:\t\cap [t^*-\delta,t^*+\delta]^{d_t} \neq \emptyset\}.
\end{equation}

\begin{lem}\label{lem:flatten2}
For any $C>0$, the following holds for all sufficiently small $\delta>0$.
If, for every $\tau\in  \{0,2,4,6\}^{d_t}$ and  every $t^*\in L^*_{\tau,\delta}$, there exists $t_0\in \t\cap [t^*-\delta,t^*+\delta]^{d_t}$ such that the folding manifold $S_{t_0}$ has a $C^K$-paratangency with an unstable leaf  $\ell^\u_{\tau,t_0}$ of $\Lambda_{\tau,t_0}$, then  there exists  a family $\{g'_t\}$  such that 
\begin{itemize}[nosep]
\item for every $\tau\in  \{0,2,4,6\}^{d_t}$ and  every $t^*\in L^*_{\tau,\delta}$,
 $\S'_t$ has a  non-splitting quadratic tangency with  $\ell^{\u\prime}_{\tau,t}$ on $\t_{\tau,t^*,\delta}:=\t\cap [t^*-\delta,t^*+\delta]^{d_t}$,
\item  $g'_t(P)=g_t(P)$ for all $(P,t)\notin \bigcup_{\tau,t^*} ( U_{\tau,t^*} \times (t^*-4\delta,t^*+4\delta)^{d_t})$, where   $U_{\tau,t^*}$ is a ball of radius at most $C$ around the tangency point on $g_{t_0}^{-1}(\ell^\u_{\tau,t_0 })$.
\end{itemize} 
Moreover, $ \|g'_t- g_t\|_\C=o(1)_{\delta\to 0}$.
\end{lem}

\begin{proof}
Fix some $\tau, t^*$ and $t_0\in \t_{\tau,t^*,\delta}$ as in the assumption. Applying Lemma~\ref{lem:flatten} to the paratangency between $\S_{t_0}$ and $\ell^\u_{\tau,t_0}$ yields a family $\{  g'_t\}$, which is $o(1)_{\delta\to 0}$-close to $\{g_t\}$, such that $\S'_t$ has a non-splitting  quadratic tangency with  $\ell^{\u\prime}_{\tau,t}$  for  every $t\in \t_{\tau,t^*,\delta}$, and, moreover, $ g'_t(P)  = g_t(P)$  for  $(P,t)\notin  U_{\tau,t^*}\times (t^*-4\delta,t^*+4\delta)^{d_t}$.
Observe that $(t^*-4\delta,t^*+4\delta)^{d_t}\cap (t^{*\prime}-4\delta,t^{*\prime}+4\delta)^{d_t}=\emptyset $ for any $t^*,t^{*\prime}\in L^*_{\tau,\delta}$ with $t^*\neq t^{*\prime}$. Thus, keeping $\tau$ fixed,  we can apply Lemma~\ref{lem:flatten} repeatedly   with every $t^*\in L^*_{\tau,\delta}$, without affecting the tangencies obtained in the previous steps. In the end, we find an $o(1)_{\delta\to 0}$-close family, still denoted by $\{  g'_t\}$, such that  $\S'_t$ has a non-splitting  quadratic tangency with  $\ell^{\u\prime}_{\tau,t}$ on $\t_{\tau,t^*,\delta}$   for every $t^*\in L^*_{\tau,\delta}$ for the given $\tau$.

Since the blenders $\Lambda_{\tau,t}$ are pairwise disjoint, the    tangency points corresponding to different $\tau$ cannot belong to the same orbit, as their backward iterations tend to different blenders. As discussed at the end of proof of Lemma~\ref{lem:flatten}, we can thus take the perturbation supports sufficiently small, independently of $\delta$, so that the above perturbations can be carried out independently for different $\tau$.  We thus obtain the sought family after finitely many steps. 
\end{proof}

	Now let $\t,\{\t_n,\mathbf{L}_n\}, \F_{\a,\rho},f,\mathcal{U},R,\eta,\eps,$ and $\mathbf{U}$  be as in Theorem~\ref{thm:paratan2},  where each collection $\mathbf{L}_n$ contains $  4^{d_t}$   blenders,  $\Lambda_{n,\tau}$  with $\tau\in \{0,2,4,6\}^{d_t}$. Additionally, we assume that  $f$ has a   saddle $O$   homoclinically related to  $\Lambda_{n,\tau}$ for each $n$ and $\tau$, and the saddle and homoclinic relations persist for every map in $\mathcal{U}$.

\begin{lem}\label{lem:flatten3}
Take any family $\{g_t\}\in \mathbf{U}$ and any $\eta\eps$-stationary $R$-folding manifold family $\{\S_t\}$ of $\F_{\a,\rho}$.
For all sufficiently small $\delta>0$, there exists   $\{g'_t\}\in \mathbf{U}$  such that, for every $n$ and every $\tau\in  \{0,2,4,6\}^{d_t}$, the folding manifold $\S'_t$ has a non-splitting quadratic tangency with  $W^\u(O'_{t})$    on 
$ \bigcup_{t^*\in L^*_{\tau,\delta}} \t_n\cap [t^*-\delta,t^*+\delta]^{d_t},$
where $O'_{t}$ denotes the continuation of $O$ for $g'_t$.
Moreover,  $ \|g'_t- g_t\|_\C=o(1)_{\delta\to 0}$.
\end{lem}

\begin{proof}
For a fixed $n$, we apply Lemma~\ref{lem:flatten2} to $\t_n$ and obtain a family $\{g'_t\}\in\mathbf{U}$, which is $o(1)_{\delta\to 0}$-close to $\{g_t\}$, such that $\S'_t$ has a non-splitting quadratic tangency with an unstable leaf of $\Lambda'_{n,\tau,t}$ on $\t_n\cap [t^*-\delta,t^*+\delta]^{d_t}$ for every $\tau$ and every $t^*\in L^*_{\tau,\delta}$. Since the blenders in $\bigcup_n\mathbf{L}_n$ are pairwise disjoint, the above construction can be carried out simultaneously for all $n$, as in the proof of Lemma~\ref{lem:flatten2}.
By the $\lambda$-lemma, $W^\u(O'_t)$ accumulates on every unstable leaf of $\Lambda'_{n,\tau,t}$ in the $\C$ topology. 
By taking a piece $W^\u$ of $W^\u(O'_t)$ sufficiently close to the unstable leaf $\ell^\u_t$ of non-splitting tangency,   we can transfer the tangency to $W^\u$  by an arbitrarily $\C$-small perturbation as in the proof of Lemma~\ref{lem:flatten}.
\end{proof}

\begin{proof}[Proof of Theorem~\ref{thm:main:tangency}]

By Corollary~\ref{cor:hdctoall}, we can perturb $f$ so that it has an NABS $\F_{\a,\rho}$ for arbitrarily small $\rho$ and, moreover,  $W^\s(O)$ contains a folding manifold $W^\s$ of  $\F_{\a,\rho}$.  Denote the perturbed map by $\hat f$. We assume that $\F_{\a,\rho}$ is a cs-NABS; for a cu-NABS, it suffices to consider $f^{-1}$.  We will apply Theorem~\ref{thm:paratan2}  for $K=r-2$, the blender  configuration as above Lemma~\ref{lem:flatten3}, and $R$ strictly larger than the $C^r$-parametrization bound of $W^\s$. 
Again by Corollary~\ref{cor:hdctoall}, up to a further arbitrarily $C^r$-small perturbation of $\hat f$, the saddle $O$ is homoclinically related to every $\Lambda_{n,\tau}$ in the blender configuration. We still denote the map by $\hat f$.

 The constant family $\{\hat f_t=\hat f\}$ is an $\eps$-stationary family required in Theorem~\ref{thm:paratan2} for any $\eps$ and relative to any blender configuration. Let $\mathbf{U}$ and $\{f_t\}$ be given by Theorem~\ref{thm:paratan2}, and let $O_t$ be the continuation of $O$ for the family $\{f_t\}$.
By taking $n_i$ sufficiently large in Definition~\ref{defi:NABSdiff} (for those $i$ corresponding to the chosen blenders) and  taking the perturbation supports $V_\Lambda$ in the third statement of Theorem~\ref{thm:paratan2} sufficiently small, we can ensure that  $W^\s$ is contained in $W^\s(O_t)$ for every $t\in\t$. 
Since the family  $\{W^\s\}$  is constant, by shrinking $\mathbf{U}$, we can ensure its continuation for every family in $\mathbf{U}$ is an $\eta\eps$-stationary $R$-folding manifold family. The theorem then follows immediately from  Lemma~\ref{lem:flatten3}.
\end{proof}

\subsection{Parametric Newhouse phenomenon: Proof of Theorem~\ref{thm:main:sinks}}\label{sec:thm:sink}

We first recall  the  result of Gonchenko \citep{Gon:83} on the creation of sinks from homoclinic bifurcations. Let $g\in\diff^r(\M)$, $r\geq 2$, have  a strongly-dissipative saddle $O$ whose multipliers 
$\lambda_1,\dots,\lambda_{d-1},\gamma$ satisfy 
$$
|\gamma|>1>\max |\lambda_i|,\qquad   |\gamma| \cdot \max |\lambda_i|<1.
$$
So,  $O$ has a $(d-1)$-dimensional stable manifold $W^\s(O)$ and a  one-dimensional unstable manifold $W^\u(O)$.

We assume that $g$ has a quadratic homoclinic tangency to $O$, that is, an orbit $\Gamma\subset W^\s(O)\cap W^\u(O)$ such that $W^\s(O)$ is quadratically tangent to $W^\u(O)$ at the points of $\Gamma$. 
 In order to study   bifurcations of the tangency, one defines two maps. 
Take a small neighborhood $U$ of $O$, and let $W^\s_\loc(O)$ and $W^\u_\loc(O)$  be the local invariant manifolds in $U$. 
 The first map is the {\em local map} $G_0:=g^{\mathrm{per}(O)}|_U$, for which $O$ becomes a saddle fixed point.
 The second map concerns orbits close to $\Gamma$.
Take two points $M^+\in \Gamma\cap W^\s_\loc(O)$ and $M^-\in \Gamma\cap W^\u_\loc(O)$ such that $g^N(M^-)=M^+$ for some integer $N$. By shrinking $U$, we have $g^i(M^-)\notin U$ for  $i=1,\dots,N-1$. We define  the {\em transition map} $G_1$ as the restriction of $g^N$ to a small neighborhood of $M^-$, which takes points to a small neighborhood $V$ of $M^+$. 
The return maps $G_1\circ G_0^n$ are defined for all sufficiently large $n$ on subsets $V_n\subset V$ which converge to $W^\s_\loc(O)$.

Now consider a smooth family $\{g_t\}_{t\in\t}  $ with compact $\t$  and  $g_0=g$.
 There exist smooth coordinates $(x,y)\in \mathbb{R}^{d-1}\times \mathbb{R} $ in $U$ such that $W^\s_\loc(O_t)=\{y=0\}$ and $W^\u_\loc(O_t)=\{x=0\}$. 
 Write $M^+=(x^+,0)$ and $M^-=(0,y^-)$. Then, the transition map $G_{1,t}:(x,y)\mapsto (\bar x,\bar y)$ assumes the form 
 \begin{equation}\label{eq:global}
 \begin{aligned}
\bar x - x^+ &= a x + b (y-y^-) + \dots,\\
\bar y  &= \hat \nu(t) + c x + d (y-y^-)^2 + \dots,
\end{aligned}
 \end{equation}
where all coefficients depend on $t$ smoothly. Here the constant $\hat \nu(t) $ is the splitting parameter for the tangency, which measures the signed distance between the tip of $G_{1,t}(W^\u_\loc(O_t))$ and $W^\s_\loc(O_t)$; in particular, $\hat \nu(0)=0$ at the moment of tangency. By the strong dissipativity, there exist  rescaled coordinates where each map $G_1\circ G_0^n$ is close to a one-dimensional parabola map  $y\mapsto \nu - y^2$, with a strong transverse  contraction in $x$.
Here the parameters $\nu$ and  $\hat\nu$ are related as
$\nu\sim \gamma^{2n}\hat \nu + O(\gamma^n)$ (see e.g. \citep{PalVia:94,GonShiTur:08,Ber:18}).
As the parabola map has a stable fixed point for an interval of $\nu$ values, this leads to

\begin{thm}\label{thm:Gon}
For any family $\{g_t\}\in \D^{K,r}(\t,\M)$ where the continuation $O_t$ of $O$ remains strongly dissipative,   there exist  regions $\sigma_n \subset \t\times \mathbb{R}$ converging to $\t\times \{0\}$ such that
\begin{itemize}[nosep]
\item each $\sigma_n$ is bounded by the graphs of two  functions $\nu^+_n,\nu^-_n: \t \to \mathbb{R} $, where $\nu^+_n(t)>\nu^-_n(t)$ for all $t$, and, moreover, $\nu_n^\pm$ are $C^{\min\{r-2,K\}}$ with all derivatives  $o(1)_{n\to +\infty}$,
\item  the map $G_{1,t}\circ G^n_{0,t}$ has a stable fixed point $P_n\in V_n$ whenever $(t,\hat \nu(t))\in \sigma_n$; in particular, the map $g_t$ has a  sink of period $(n\cdot\mathrm{per(O)}+N)$.
\end{itemize}
\end{thm}

This result is a reformulation of the main theorem of \citep{Gon:83}.
One can also recover it from the proof of  \citep[Theorem 5]{GonShiTur:08}. The precise order of smoothness of $\nu_n^\pm$ can be found by employing  a special    $C^{r-2}$  coordinates in a small neighborhood of $O_t$, which are used to study the return maps $G_{1,t}\circ G^n_{0,t}$, see the remark following  \citep[Lemma 6]{GonShiTur:08}. 
The estimates for the derivatives of $\nu_n^\pm$ are obtained from item (i) of \citep[Lemma 1]{GonShiTur:08}.

\begin{lem}\label{lem:sink}
Let $\{g_t\}\in\D^{K,r}(\t,\M)$, $K\leq r-2$, have a strongly dissipative saddle $O_t$ that depends on $t$ continuously in the $C^K$ topology.  
Suppose that
$W^\s(O_t)$ has a non-splitting quadratic tangency with $W^\u(O_t)$ on compact   $\t'\subset \t$ (see Definition~\ref{defi:nonsplittan}). For any neighborhood $\mathcal{R}$ of $\t'$,  any continuous family $\{U_t\}_{t\in\mathcal{R}}$ of neighborhoods   of the tangency point $Q_t$, and any neighborhood $\mathbf{U}$ of $\{g_t\}$, there exists  a family $\{h_t\}\in \mathbf{U}$  such that  
\begin{itemize}[nosep]
\item $h_t$ has a periodic sink $P_t $ for every $t\in \t'$, and
\item $h_t(P)=g_t(P)$ when either $t\notin \mathcal{R}$ or $P\notin U_t$.
\end{itemize}
\end{lem}

\begin{proof}
There exist  $\C$ coordinates  $(x,y)\in \mathbb{R}^{d-1}\times \mathbb{R}$   in a small neighborhood   of $O_t$ such that   $W^\s_\loc(O_t)=\{y=0\}$ is tangent to a parabola-like piece  $W^\u_t$  of $W^\u(O_t)$ at   $Q'_t:=g^j_t(Q_t)$ for some $j>0$  (see also \citep[Lemma 6 and equation (3.7)]{GonShiTur:08}). 
As a result, the  splitting distance $\hat \nu(t)$ near $Q'_t$  between $W^\s_\loc(O_t)$ and $W^\u_t$ is measured in the $y$-coordinate. Thus, to obtain a sink, it suffices to perform a localized perturbation that moves $W^\u_t$ in the $y$-direction. More specifically, let  $V_t$ and $V'_t$ be small neighborhoods of $Q'_t$ satisfying $\overline{V'_t}\subset V_t\subset g_t^j(U_t)$, and let $\nu_n^\pm$ be as in Theorem~\ref{thm:Gon}.   We define
\begin{equation}\label{eq:213213}
\pp_{n,t} (x,y) = 
\begin{cases}
(x, y+ \chi(t)\cdot (\nu^+_n(t)+ \nu^-_n(t))/2) &\quad\mbox{if}\quad (x,y)\in V'_t,\\
(x,y)&\quad\mbox{if}\quad (x,y) \notin V_t,
\end{cases}
\end{equation}
where $\chi(t)$ is a $C^K$ bump function that equals 1 inside $\t'$ and vanishes outside $\mathcal{R}$. Set $h_t=g_t^{1-j}\circ\pp_{n,t}\circ g^j_t$. Clearly, $h_t=g_t$ outside $U_t$.  By taking $V_t$ sufficiently small we can ensure that the transition map for $h_t$ is $\pp_{n,t}\circ G_{1,t}$, while the local map remain unchanged.
 Since the non-splitting tangency implies $\hat \nu(t)=0$ for $t\in \t'$, it follows from  \eqref{eq:global}  and \eqref{eq:213213} 
that  the splitting distance for $h_t$ is
$$
\hat\nu_h(t)=\hat\nu(t)+\chi(t)\cdot (\nu^+_n(t)+ \nu^-_n(t))/2,\qquad  (t,\hat \nu_h(t))\in\sigma_n,
$$
which by  Theorem~\ref{thm:Gon} implies that  $h_t$ has a stable periodic point $P_t$ for every $t\in \t'$.
 Since  $\|g_t-h_t\|_\C=o(1)_{n\to\infty}$ by the same theorem, we also have $\{h_t\}\in \mathbf{U}$ for all sufficiently large $n$. 
\end{proof}

\begin{proof}[Proof of Theorem~\ref{thm:main:sinks}]
Let $\mathbf{U}$ be the set given by Theorem~\ref{thm:main:tangency}.
We will find  open and dense subsets $\mathbf{U}_k \subset \mathbf{U}$ such that $\mathbf{U}_{k+1}\subset \mathbf{U}_{k}$   and every family in $\mathbf{U}_k$ exhibits $k$ different sinks  for every $t\in\t$. It then suffices to take $\mathbf{U}'=\bigcap\mathbf{U}_k $.

We begin to show that $\mathbf{U}_1$ is open and dense. For simplicity, whenever the family under consideration is clear, we always use $O_{t}$ to denote the continuation of $O$ for that family. 
Take any  $\{g_t\} $ from the dense subset of $\mathbf{U}$ given by Theorem~\ref{thm:main:tangency}. By Definition~\ref{defi:nonsplittan}, there exist finitely many compact subsets $\t_n\subset \t$ whose union covers $\t$ such that, for each $n$, the saddle $O_t$ has a non-splitting tangency at $Q_{n,t}$ on $\t_n$.
Denote by $\mathcal{R}_{n,\delta}$ the $\delta$-neighborhoods of $\t_{n}$. 
By the construction in Lemma~\ref{lem:flatten3}, for all sufficiently small $\delta>0$, we can take continuous families $\{U_{n,t}\}_{t\in\mathcal{R}_{n,\delta}}$ of neighborhoods of $Q_{n,t}$ so that the perturbations in Lemma~\ref{lem:sink} can be carried out independently for different $n$, as in the proof of Lemma~\ref{lem:flatten2}.
 Applying Lemma~\ref{lem:sink} to $\{g_t\}$ successively  with setting $\t'=\t_{n},\mathcal{R}=\mathcal{R}_{n,\delta}$ and $U_t =  U_{n,t}$ for all $n$, yields a family $\{h_t\}$ which  has a sink for every $t\in \t$ and is arbitrarily close to $\{g_t\}$. By the compactness of $\t$,  any family sufficiently close to $\{h_t\}$ exhibits a sink for all $t\in\t$. Since $\{g_t\}$ is arbitrary, this implies that $\mathbf{U}_1$ is open and dense in $\mathbf{U}$.

Suppose inductively that the set $\mathbf{U}_k$ is open and dense. Let us find  $\mathbf{U}_{k+1}$. Take any $\{g_t\}\in \mathbf{U}_{k}$. By compactness, there exists  a neighborhood $\hat{\mathbf{U}}\subset \mathbf{U}_{k}$ of $\{g_t\}$  such that the $k$ sinks of $\{g_t\}$ persists for all families in $\hat{\mathbf{U}}$. It  then suffices to repeat the  construction for $\mathbf{U}_1$ with taking  $\delta $ sufficiently small such that the resulting family $\{h_t\}$ lies in $\hat{\mathbf{U}}$.
\end{proof}

\appendix
\par\begingroup
\section*{Appendix. Proofs of Lemmas~\ref{lem:fulldericontrol} and~\ref{lem:fulldericontrol2}}\label{app:jet-estimates}
\phantomsection
\addcontentsline{toc}{section}{Appendix. Proofs of Lemmas~\ref{lem:fulldericontrol} and~\ref{lem:fulldericontrol2}}
\setcounter{equation}{0}
\renewcommand{\theequation}{A.\arabic{equation}}

\begin{proof}[Proof of Lemma~\ref{lem:fulldericontrol}]
We first express $\Theta_{-m-1}$ in terms of $\Theta_{-m}$. Fix $t_0$ and an itinerary of $\S_{t_0}$. Let $i=i_{m+1}$, $\omega=(z,p)$ and $\bar\omega=(\bar z,\bar p)=\zeta_{-m-1}(\omega,t)$. For a positive integer $s$, we denote by $D_\omega^s$ the full derivative of order $s$ with respect to $\omega$ at fixed $t$. Its components are the partial derivatives $\p_\omega^a$ with $|a|=s$. We write $D_\omega$ for $D_\omega^1$ and use the same convention for the   vector variables other than $t$.
 By Lemma~\ref{lem:planeimage}, $F_i$ maps the contact point on $\S_{-m-1,t}$ to the contact point on $\S_{-m,t}$. In finding the equations relating these two points, we omit the primes and denote $v=(y,q)$ and $\bar v=(\bar y,\bar q)$.

Let $(d\bar x,d\bar y,d\bar z)$ be the image of $(dx,dy,dz)$ under $DF_i$ at the contact, with $t$ fixed. Since $DF_i$ takes $H_{z,p}$ to $H_{\bar z,\bar p}$  by~\eqref{eq:planeimage}, we have $d\bar x-\bar p\,d\bar y-\bar q\,d\bar z=C_{A,\rho}(dx-p\,dy-q\,dz)$ for some $C_{A,\rho}\neq 0$ (recall that these are the 1-forms defining $H_{z,p}$ and $H_{\bar z,\bar p}$). Substituting the differentials of~\eqref{psifam} at fixed $t$ and comparing the coefficients of $dx,d\bar y,dz$, respectively, we obtain
\begin{equation}\label{eq:app:14}
\begin{aligned}
C_{A,\rho}(1-p\,\p_x\psi_{i,2})&=\a+\p_x\psi_{i,1}-\bar q\,\p_x\psi_{i,3},\\
\bar p&=D_{\bar y}\psi_{i,1}-\bar q\,D_{\bar y}\psi_{i,3}+C_{A,\rho}p\,D_{\bar y}\psi_{i,2},\\
q&=C_{A,\rho}^{-1}\lp\bar q\,D_z\psi_{i,3}-D_z\psi_{i,1}\rp-p\,D_z\psi_{i,2}.
\end{aligned}
\end{equation}
Since $\a+\p_x\psi_{i,1}$ is bounded away from zero by~\eqref{psifambound2}, we can solve the first equation of~\eqref{psifam} for $x$. Substituting $x$ into the remaining equations of~\eqref{psifam} and into~\eqref{eq:app:14}, we find
\begin{equation}\label{eq:app:15}
\begin{aligned}
x&=\a^{-1}\lp\bar x-\b_i-\eps P_i(t)\rp+\xi_1(\bar x,\bar v,\omega,t),\\
v&=\xi_2(\bar x,\bar v,\omega,t),\qquad \bar\omega=\xi_3(\bar x,\bar v,\omega,t),
\end{aligned}
\end{equation}
where $\xi_1$ is obtained from $\psi_{i,1}$ in \eqref{psifam} and does not depend on $p,\bar q$,  the function $\xi_2$ is obtained  from $\psi_{i,2}$ and the last equation in \eqref{eq:app:14}, and $\xi_3$  from $\psi_{i,3}$ and the second equation in \eqref{eq:app:14}. Here, for $1\leq |a|+|b|\leq K+1$, $0\leq |b|\leq K$ and $j=1,2,3$, we have
\begin{equation}\label{eq:app:16}
\|\p_{(\bar x,\bar v,\omega)}^a\p_t^b\xi_j\|\leq
\begin{cases}
C\rho & \mbox{if } b=0,\\
C(\rho\eps+\eps^2) & \mbox{if } |b|\geq1.
\end{cases}
\end{equation}
Indeed, differentiating the first equation of~\eqref{eq:app:15} at fixed $(\bar x,\bar v,\omega)$, we have
$$
\p_t x=-\a^{-1}\eps\,\p_tP_i(t)+\p_t\xi_1.
$$
On the other hand, since $\xi_1=-\a^{-1}\psi_{i,1}(x,\bar y,z,t)$ (where $x$ is now a function of $\bar x,\bar y, z,t$), we have
$$
\a\,\p_t\xi_1=-\p_x\psi_{i,1}\,\p_t x-\p_t\psi_{i,1}.
$$
Substituting the above expression for $\p_t x$ into this equation, we obtain
$$
(\a+\p_x\psi_{i,1})\,\p_t\xi_1=\a^{-1}\eps\,\p_x\psi_{i,1}\,\p_tP_i(t)-\p_t\psi_{i,1}.
$$
More generally, for any multi-indices $a,b$ as in~\eqref{eq:app:16}, the coefficient of $\p_{(\bar x,\bar v,\omega)}^a\p_t^b\xi_1$ on the left-hand side of the corresponding differentiated equation is again $\a+\p_x\psi_{i,1}$.
On the right-hand side, a derivative of $\psi_{i,1}$ involving $t$ is $O(\eps^2)$ by~\eqref{psifambound}. Otherwise, a derivative of $\psi_{i,1}$ in $(x,\bar y,z)$ is $O(\rho)$ by~\eqref{psifambound2} and, if $|b|\geq1$, multiplies a $t$-derivative of $\eps P_i$ or a lower-order derivative of $\xi_1$ involving $t$. Induction on $|a|+|b|$ gives~\eqref{eq:app:16} for $\xi_1$. For $\xi_2,\xi_3$ the same estimates follow by substitution, since $\bar q$ is bounded by~\eqref{foldingfamstrai} and~\eqref{leavesESTfam0}, $C_{A,\rho}=\a+O(\rho)$ and~\eqref{eq:app:14} uses at most $|a|+|b|+1\leq K+2\leq r$ derivatives of $\psi_{i,j}$.

Denote $\zeta:=\zeta_{-m-1}$ and $\hat\Theta(\omega,t):=(\bar x,\bar v)$. By~\eqref{foldingfamstrai}, \eqref{eq:planeimage} and~\eqref{eq:app:15},
\begin{equation}\label{eq:app:17}
\hat\Theta(\omega,t)=\Theta_{-m}(\bar \omega,t)=\Theta_{-m}(\zeta(\omega,t),t),\qquad
\zeta(\omega,t)=\xi_3(\hat\Theta(\omega,t),\omega,t).
\end{equation}
Substituting $\hat\Theta$ for $(\bar x,\bar v)$ in the first two equations of~\eqref{eq:app:15} gives $\Theta_{-m-1}=(x,v)$. Below, the derivatives of $\Theta_{-m}$ and $\xi_j$ are evaluated at $(\zeta(\omega,t),t)$ and $(\hat\Theta(\omega,t),\omega,t)$, respectively. We take all norms at $t=t_0$.

\medskip\noindent\textbf{(1) Derivatives of $\hat\Theta$ and $\zeta$.}
We include the $t$-derivatives in the calculation for later use in Lemma~\ref{lem:fulldericontrol2}. Let $a,b$ be multi-indices in $\omega,t$ with $1\leq |a|+|b|\leq K+1$ and $|b|\leq K$. Applying $\p_\omega^a\p_t^b$ to~\eqref{eq:app:17} gives
\begin{equation}\label{eq:app:18}
\begin{aligned}
\p_\omega^a\p_t^b\hat\Theta&=D_{\bar\omega}\Theta_{-m}\,\p_\omega^a\p_t^b\zeta+Q_{a,b},\\
\p_\omega^a\p_t^b\zeta&=D_{(\bar x,\bar v)}\xi_3\,\p_\omega^a\p_t^b\hat\Theta+R_{a,b}.
\end{aligned}
\end{equation}
Here $Q_{a,b}$ and $R_{a,b}$ are sums of products of the respective forms
\begin{equation}\label{eq:app:19}
\p_{\bar\omega}^{c}\p_t^{b_0}\Theta_{-m}\prod_{h=1}^{|c|}\p_\omega^{a_h}\p_t^{b_h}\zeta,\qquad
\p_{(\bar x,\bar v)}^{c}\p_\omega^{a_0}\p_t^{b_0}\xi_3\prod_{h=1}^{|c|}\p_\omega^{a_h}\p_t^{b_h}\hat\Theta,
\end{equation}
where $c$ is a multi-index in $\bar \omega$ and $(\bar x,\bar v)$, respectively, $a_0+\sum_h a_h=a$, $b_0+\sum_h b_h=b$, $1\leq |a_h|+|b_h|<|a|+|b|$ and $a_0=0$ in the first product. Here we omitted the component indices and the combinatorial coefficients arising from the chain rule. An empty product equals one.

Substituting the second equation of~\eqref{eq:app:18} into the first gives
\begin{equation}\label{eq:app:20}
\begin{aligned}
\p_\omega^a\p_t^b\hat\Theta&=(I-L)^{-1}\lp Q_{a,b}+D_{\bar\omega}\Theta_{-m}\,R_{a,b}\rp,\\
L&:=D_{\bar\omega}\Theta_{-m}\,D_{(\bar x,\bar v)}\xi_3.
\end{aligned}
\end{equation}
Indeed, $\|L\|\leq C\rho^2$ by~\eqref{eq:contactderi} and~\eqref{eq:app:16}, so the implicit function theorem applies to~\eqref{eq:app:17} and $\|(I-L)^{-1}\|\leq2$ for sufficiently small $\rho$.

\medskip\noindent\textbf{(2) Proof of~\eqref{eq:scalarspatial} and~\eqref{eq:scalarroot}.}
To prove~\eqref{eq:scalarspatial}, we estimate the contribution of the highest derivative of $\Theta_{-m}$ to that of $\Theta_{-m-1}$. For $2\leq s\leq K+1$, denote $H_s:=\|D_\omega^s\Theta_{-m}\|$, taking the norm of the $s$-th derivative as an $s$-linear map. We claim that
\begin{equation}\label{eq:app:21}
\|D_\omega^s\Theta_{-m-1}\|\leq\tfrac12 H_s+Q_s(H_2,\dots,H_{s-1}),
\end{equation}
where $Q_2$ is constant and the $Q_s$ are polynomials with nonnegative coefficients independent of $m$ and $R$.

We begin the proof of \eqref{eq:app:21}. At $m=0$ we have
\begin{equation}\label{eq:app:22}
\|(\mu',\Theta_0)\|_{C^{K+1}}\leq C_R,\qquad
\|\p_t^k(\mu',\Theta_0)\|_{C^{K+1-|k|}}\leq C_R\cdot\eta\eps,\quad 1\leq |k|\leq K,
\end{equation}
where the second estimate assumes $\eta\eps$-stationarity. To prove \eqref{eq:app:22}, we apply  $\p_\omega^a\p_t^k$ to~\eqref{eq:mucurve} at $\mu=\mu'(\omega,t)$, and obtain
$$
\p_\omega^a\p_t^k\mu'=-\dfrac{\sum Q}{\p_\mu^2x^\s-p\,\p_\mu^2y^\s},
$$
where each term $Q$ involves only derivatives of $\mu'$ of total order smaller than $|a|+|k|$. The denominator has absolute value larger than $D/2$ by~\eqref{word:F5}. For $k=0$, all derivatives of $(x^\s,y^\s)$ in $Q$ are bounded by $R$. For $|k|\geq1$, each $Q$ contains either a derivative of $(x^\s,y^\s)$ involving $t$, bounded by $3\a\eta\eps$ by~\eqref{Sest}, or a derivative of $\mu'$ involving $t$. Thus, by induction on $|a|+|k|$, we have
$$
\|\p_\omega^a\p_t^k\mu'\|\leq
\begin{cases}
C_R & \mbox{if } k=0,\\
C_R\cdot\eta\eps & \mbox{if } |k|\geq1,
\end{cases}
\qquad 1\leq |a|+|k|\leq K+1,\quad |k|\leq K.
$$
Differentiating~\eqref{foldingfamstrai} and using the above estimates for $\mu'$, we obtain~\eqref{eq:app:22}.  In particular, we have proved~\eqref{eq:scalarroot}.

We now take $b=0$ in~\eqref{eq:app:18}--\eqref{eq:app:20}. For $|a|=1$ we have $Q_{a,0}=0$ and $R_{a,0}=\p_\omega^a\xi_3$, so~\eqref{eq:contactderi} and~\eqref{eq:app:16} give
\begin{equation}\label{eq:app:23}
\|D_\omega\hat\Theta\|\leq C\rho^2,\qquad \|D_\omega\zeta\|\leq C\rho.
\end{equation}
For $s\geq2$, we differentiate the first two equations of~\eqref{eq:app:15} $s$ times with respect to $\omega$, with $(\bar x,\bar v)=\hat\Theta(\omega,t)$. Recall that $\Theta_{-m-1}=(x,v)$. We obtain
\begin{equation}\label{eq:app:23a}
D_\omega^s\Theta_{-m-1}=
\begin{pmatrix}
\a^{-1}+\p_{\bar x}\xi_1 & D_{\bar v}\xi_1\\
\p_{\bar x}\xi_2 & D_{\bar v}\xi_2
\end{pmatrix}
D_\omega^s\hat\Theta + E,
\end{equation}
where $E$ is the sum of terms that do not contain $D_\omega^s\hat\Theta$.
By~\eqref{eq:app:16}, the norm of the above matrix is at most $\a^{-1}+C\rho$. All other terms involve derivatives of $\hat\Theta$ of orders at most $s-1$.

We first estimate $D_\omega^s\hat\Theta$. By~\eqref{eq:app:20}, we have
\begin{equation}\label{eq:app:23b}
D_\omega^s\hat\Theta
=(I-L)^{-1}\lp Q_{s,0}+D_{\bar\omega}\Theta_{-m}\,R_{s,0}\rp.
\end{equation}
Here $Q_{s,0}$ and $R_{s,0}$ denote the symmetric $s$-linear maps with components $Q_{a,0}$ and $R_{a,0}$, respectively, for $|a|=s$. In the first product of~\eqref{eq:app:19}, if $|c|=s$, then $|a_h|=1$ for every $h$. Thus, the sum of all terms in $Q_{s,0}$ containing the $s$-th derivative of $\Theta_{-m}$ is
\begin{equation}\label{eq:app:24}
D_{\bar\omega}^s\Theta_{-m}(D_\omega\zeta)^{\otimes s}.
\end{equation}
More precisely, the $(i_1,\ldots,i_s)$-component of~\eqref{eq:app:24} is
\begin{equation}\label{eq:app:24a}
\sum_{j_1,\ldots,j_s=1}^{d-1}
\dfrac{\p^s\Theta_{-m}}{\p\bar\omega_{j_1}\cdots\p\bar\omega_{j_s}}
\prod_{h=1}^s
\dfrac{\p\zeta_{j_h}}{\p\omega_{i_h}}.
\end{equation}
By~\eqref{eq:app:23}, the norm of~\eqref{eq:app:24} is bounded by
$$
\|D_{\bar\omega}^s\Theta_{-m}\|
\|D_\omega\zeta\|^s
\leq (C\rho)^sH_s.
$$
Since $\|(I-L)^{-1}\|\leq2$, the contribution of~\eqref{eq:app:24} to $D_\omega^s\hat\Theta$ in \eqref{eq:app:23b} is at most $2(C\rho)^sH_s$ by~\eqref{eq:app:20}. Hence, by \eqref{eq:app:23a}, its contribution to $D_\omega^s\Theta_{-m-1}$    is at most
$$
2(\a^{-1}+C\rho)(C\rho)^sH_s.
$$

In~\eqref{eq:app:23b}, it remains to estimate all terms of $Q_{s,0}$ except~\eqref{eq:app:24} and all terms of $R_{s,0}$. We also need to estimate  $E$ in \eqref{eq:app:23a}. In all these terms, the derivatives of $\Theta_{-m},\hat\Theta$ and $\zeta$ have orders at most $s-1$. We successively eliminate the derivatives of $\zeta$ and $\hat\Theta$ at orders $s-1,\dots,2$, using the second equation of~\eqref{eq:app:18} and~\eqref{eq:app:20}, respectively. By~\eqref{eq:app:16}, \eqref{eq:app:23} and~\eqref{eq:contactderi}, the sum of the resulting terms is bounded by a polynomial in $H_2,\dots,H_{s-1}$ with nonnegative coefficients independent of $m$ and $R$. For $s=2$, this bound is constant.
We thus obtain
$$
\|D_\omega^s\Theta_{-m-1}\|
\leq 2(\a^{-1}+C\rho)(C\rho)^sH_s
+Q_s(H_2,\dots,H_{s-1}).
$$
Taking $\rho$ sufficiently small proves~\eqref{eq:app:21}.

If $Q_s\leq C_R$ for all $m\geq0$, iterating~\eqref{eq:app:21} with $s$ fixed  gives
\begin{equation}\label{eq:app:25}
\|D_\omega^s\Theta_{-n}\|\leq 2^{-n}\|D_\omega^s\Theta_0\|+2C_R,\qquad n\geq0.
\end{equation}
Since $Q_2$ is constant and $Q_s$ depends only on $H_2,\dots,H_{s-1}$ for $s>2$, inequalities~\eqref{eq:app:22} and~\eqref{eq:app:25} give, by induction on $s$, that $\|D_\omega^s\Theta_{-n}\|\leq C_R$ for all $n\geq0$ and $2\leq s\leq K+1$. The bounds of orders zero and one follow directly from~\eqref{foldingfamstrai}, \eqref{leavesESTfam0} and~\eqref{eq:contactderi}. Together with~\eqref{eq:app:23}, this proves~\eqref{eq:scalarspatial}.
\end{proof}

\begin{proof}[Proof of Lemma~\ref{lem:fulldericontrol2}]
Fix $1\leq |k|\leq K$ and suppose~\eqref{eq:lower} holds along the itinerary segment $(i_m)_{m=1}^n$. For $n=0$ we need only prove~\eqref{eq:tiplowercontact}. For $0\leq m<n$, we use~\eqref{eq:app:18}--\eqref{eq:app:20} to estimate the $t$-derivatives of the intermediate functions in~\eqref{eq:app:17}.

\medskip\noindent\textbf{(1) Preliminary estimates.}
We first prove
\begin{equation}\label{eq:app:26}
\|\p_t^b(\hat\Theta,\zeta)\|_{C^{K+1-|b|}}\leq
\begin{cases}
C_R & \mbox{if } b=0,\\
C_{R,C_1}\cdot\eps & \mbox{if } 1\leq |b|<|k|.
\end{cases}
\end{equation}
For $b=0$, this follows from~\eqref{eq:scalarspatial} and the calculation of~\eqref{eq:app:21}. 
For $1\leq |b|<|k|$, we proceed by induction on $|a|+|b|\leq K+1$. We first estimate $Q_{a,b}$ and $R_{a,b}$ in~\eqref{eq:app:20}. Every product in~\eqref{eq:app:19} with $|b_0|\geq1$ has its first factor bounded by $C_1\eps$ or $C(\rho\eps+\eps^2)$ by~\eqref{eq:lower} or~\eqref{eq:app:16}, respectively. If $b_0=0$, then $|b_h|\geq1$ for some $h$. Since $|a_h|+|b_h|<|a|+|b|$, the corresponding factor is $O_{R,C_1}(\eps)$ by induction. For $|a|+|b|=1$, only the first case occurs. Since all remaining factors are uniformly bounded, we have
$
\|Q_{a,b}\|+\|R_{a,b}\|\leq C_{R,C_1}\cdot\eps.
$
It follows from~\eqref{eq:app:20} that
$
\|\p_\omega^a\p_t^b\hat\Theta\|\leq C_{R,C_1}\cdot\eps.
$
The second equation of~\eqref{eq:app:18} then gives the same bound for $\p_\omega^a\p_t^b\zeta$, proving~\eqref{eq:app:26}.

For $a=0$ and $b=k$, we separate the terms with $b_0=k$ in~\eqref{eq:app:19}.  We obtain
\begin{equation}\label{eq:app:27}
Q_{0,k}=(\p_t^k\Theta_{-m})\circ\zeta+O_{R,C_1}(\eps^2),\qquad
R_{0,k}=\p_t^k\xi_3+O_{R,C_1}(\eps^2)
\end{equation}
in $C^{K+1-|k|}$. Indeed, if $1\leq |b_0|<|k|$, the first factor and at least one factor in the product over $h$ are $O_{R,C_1}(\eps)$. If $b_0=0$, at least two of the $b_h$ are nonzero since $|b_h|<|k|$. These estimates follow from~\eqref{eq:lower}, \eqref{eq:app:16} and~\eqref{eq:app:26} even after $|a|\leq K+1-|k|$ differentiations in $\omega$, since $|c|+|b_0|+|a|\leq K+1$. For $|k|=1$ both remainders vanish.

\medskip\noindent\textbf{(2) Proof of~\eqref{eq:error1} and~\eqref{eq:error2}.}
Substituting~\eqref{eq:app:27} into~\eqref{eq:app:18} with $a=0$ and $b=k$, and using~\eqref{eq:contactderi} and~\eqref{eq:app:16}, yields
\begin{equation}\label{eq:app:28}
\begin{aligned}
\|\p_t^k\hat\Theta-(\p_t^k\Theta_{-m})\circ\zeta\|&\leq C\rho\|\p_t^k\zeta\|+C_{R,C_1}\cdot\eps^2,\\
\|\p_t^k\zeta\|&\leq C\rho\|\p_t^k\hat\Theta\|+C\rho\eps+C_{R,C_1}\cdot\eps^2.
\end{aligned}
\end{equation}
By~\eqref{eq:UV}, $\|(\p_t^k\Theta_{-m})\circ\zeta\|\leq U_k+V_k$. Substituting the first inequality of~\eqref{eq:app:28} into the second and taking $C\rho^2<1/2$, we find
\begin{equation}\label{eq:app:29}
\|\p_t^k\zeta\|\leq C\rho(U_k+V_k+\eps)+C_{R,C_1}\cdot\eps^2.
\end{equation}
The functions $\xi_1,\xi_2$ in~\eqref{eq:app:15} have the same arguments as $\xi_3$ in~\eqref{eq:app:17}. 
For $j=1,2$, we differentiate $\xi_j(\hat\Theta(\omega,t),\omega,t)$ as in the second equation of~\eqref{eq:app:18} with $a=0$ and $b=k$. Estimating the remainder as in the calculation of $R_{0,k}$ in~\eqref{eq:app:27}, we obtain
\begin{equation}\label{eq:app:30}
\p_t^k[\xi_j(\hat\Theta(\omega,t),\omega,t)]
=D_{(\bar x,\bar v)}\xi_j\,\p_t^k\hat\Theta+\p_t^k\xi_j+O_{R,C_1}(\eps^2)
\end{equation}
in $C^{K+1-|k|}$. By~\eqref{eq:app:16}, \eqref{eq:app:28} and~\eqref{eq:app:29}, we obtain from \eqref{eq:app:30}
\begin{equation}\label{eq:app:30a}
\|\p_t^k[\xi_j(\hat\Theta(\omega,t),\omega,t)]\|
\leq C\rho(U_k+V_k+\eps)+C_{R,C_1}\cdot\eps^2.
\end{equation}
Applying $\p_t^k$ to the first two equations of~\eqref{eq:app:15} at fixed $\omega$, we obtain
$$
\begin{aligned}
\a\,\p_t^k x-\p_t^k\bar x+\eps\,\p_t^kP_i(t)
&=\a\,\p_t^k[\xi_1(\hat\Theta(\omega,t),\omega,t)],\\
\p_t^k v
&=\p_t^k[\xi_2(\hat\Theta(\omega,t),\omega,t)].
\end{aligned}
$$
Thus, by \eqref{eq:app:30a}, we have
\begin{equation}\label{eq:app:31}
\begin{aligned}
\|\a\,\p_t^k x-\p_t^k\bar x+\eps\,\p_t^kP_i(t)\|
+\|\p_t^k v\|
\leq C\rho(U_k+V_k+\eps)+C_{R,C_1}\cdot\eps^2.
\end{aligned}
\end{equation}
On the other hand, substituting~\eqref{eq:app:29} into the first inequality of~\eqref{eq:app:28} gives
\begin{equation}\label{eq:app:32}
\|\p_t^k\hat\Theta-(\p_t^k\Theta_{-m})\circ\zeta\|
\leq C\rho^2(U_k+V_k+\eps)+C_{R,C_1}\cdot\eps^2.
\end{equation}

We now return to the notation of Lemma~\ref{lem:fulldericontrol2}. Recall that
$$
\begin{aligned}
(x,v)&=(x'_{-m-1},y'_{-m-1},q'_{-m-1})(\omega,t),\\
(\bar x,\bar v)&=\hat\Theta(\omega,t)
=(x'_{-m},y'_{-m},q'_{-m})(\zeta(\omega,t),t).
\end{aligned}
$$
Combining~\eqref{eq:app:31} with the estimate for the first component in~\eqref{eq:app:32}, we obtain
$$
\begin{aligned}
&\|\a\,\p_t^k x'_{-m-1}-(\p_t^k x'_{-m})\circ\zeta+\eps\,\p_t^kP_i(t)\|
+\|\p_t^k(y'_{-m-1},q'_{-m-1})\|\\
&\qquad\leq C\rho(U_k+V_k+\eps)+C_{R,C_1}\cdot\eps^2.
\end{aligned}
$$
Taking the maximum over $0\leq m<n$ proves~\eqref{eq:error1}. If $V_k$ is attained at $m=0$, we have~\eqref{eq:error2} immediately. Otherwise, moving $C\rho V_k$ to the left gives~\eqref{eq:error2}.

\medskip\noindent\textbf{(3) Proof of~\eqref{eq:grad}.}
By~\eqref{eq:UV}, we have
$$
\max_{0\leq m\leq n}\|\p_t^k\Theta_{-m}\|\leq U_k+V_k.
$$
It remains to estimate the derivatives of $\p_t^k\Theta_{-m}$ with respect to $\omega$ of orders $1,\dots,K+1-|k|$. We proceed as in the proof of~\eqref{eq:app:21}.

Substituting~\eqref{eq:app:27} into~\eqref{eq:app:20} with $a=0$ and $b=k$ gives
\begin{equation}\label{eq:app:33}
\p_t^k\hat\Theta=(I-L)^{-1}\lp(\p_t^k\Theta_{-m})\circ\zeta+D_{\bar\omega}\Theta_{-m}\,\p_t^k\xi_3\rp+O_{R,C_1}(\eps^2)
\end{equation}
in $C^{K+1-|k|}$. For $1\leq s\leq K+1-|k|$, we apply $D_\omega^s$ to~\eqref{eq:app:33}. As in~\eqref{eq:app:24}, the only term containing $D_{\bar\omega}^s\p_t^k\Theta_{-m}$ is
$$
(I-L)^{-1}\lp(D_{\bar\omega}^s\p_t^k\Theta_{-m})\circ\zeta\rp(D_\omega\zeta)^{\otimes s}.
$$

We now apply $D_\omega^s\p_t^k$ to the first two equations of~\eqref{eq:app:15}. By~\eqref{eq:app:30}, the coefficient of $D_\omega^s\p_t^k\hat\Theta$ is the same matrix as in~\eqref{eq:app:23a}. Thus, as in the proof of~\eqref{eq:app:21}, the contribution of the above term to $D_\omega^s\p_t^k\Theta_{-m-1}$ is bounded by
$$
2(\a^{-1}+C\rho)(C\rho)^s\|D_\omega^s\p_t^k\Theta_{-m}\|.
$$
By~\eqref{eq:app:30} and~\eqref{eq:app:33}, all remaining terms either depend linearly on the derivatives of $\p_t^k\Theta_{-m}$ of orders at most $s-1$, with coefficients bounded by $C_R$ by~\eqref{eq:scalarspatial}, \eqref{eq:app:16} and~\eqref{eq:app:26}, or are $O_{R,C_1}(\eps)$. Taking $\rho$ sufficiently small so that $2(\a^{-1}+C\rho)(C\rho)^s\leq1/2$ also for $s=1$, we obtain
\begin{equation}\label{eq:app:34}
\|D_\omega^s\p_t^k\Theta_{-m-1}\|
\leq\tfrac12\|D_\omega^s\p_t^k\Theta_{-m}\|+C_{R,C_1}\lp\|\p_t^k\Theta_{-m}\|_{C^{s-1}}+\eps\rp.
\end{equation}

For each fixed $s$, iterating~\eqref{eq:app:34} as in~\eqref{eq:app:25} gives
$$
\begin{aligned}
\max_{0\leq m\leq n}\|\p_t^k\Theta_{-m}\|_{C^s}
\leq C_{R,C_1}\bigg(
&\|\p_t^k\Theta_0\|_{C^s}+\max_{0\leq m\leq n}\|\p_t^k\Theta_{-m}\|_{C^{s-1}}+\eps\bigg).
\end{aligned}
$$
For $s=1$, the maximum on the right-hand side is bounded by $U_k+V_k$ by~\eqref{eq:UV}. For $s>1$, it is precisely the left-hand side of the same inequality at order $s-1$. Thus, applying the above inequality successively for $s=1,\dots,K+1-|k|$, we obtain~\eqref{eq:grad}.

\medskip\noindent\textbf{(4) Proof of~\eqref{eq:tiplowercontact}.}
For $n\geq0$, apply the proof of~\eqref{eq:app:26} with $a=0,b=k_1$ to~\eqref{eq:Sstrait:2}. In~\eqref{eq:app:17}, replace $\zeta$ by $\omega(t)$, $\Theta_{-m}$ by $(y'_{-n},q'_{-n})$, $\hat\Theta$ by
$$
(y^*_{-n}(t),q^*_{-n}(t))=(y'_{-n},q'_{-n})(\omega(t),t),
$$
and $\xi_3$ by the function
$$
(y,q,t)\mapsto\lp z^\u_{-n}(y,t),D_y x^\u_{-n}(y,t)-q\,D_y z^\u_{-n}(y,t)\rp.
$$
By~\eqref{leavesESTfam}, the $(y,q)$-derivatives and the derivatives involving $t$ of this map satisfy the two bounds in~\eqref{eq:app:16}, respectively, since $q'_{-n}$ is bounded by~\eqref{foldingfamstrai} and~\eqref{leavesESTfam0}. Thus~\eqref{eq:contactderi} gives $\|L\|\leq C\rho^2$ as in~\eqref{eq:app:20}. 
Since $y'_{-n}$ and $q'_{-n}$ are components of $\Theta_{-n}$, their  derivatives not involving $t$ are bounded by~\eqref{eq:scalarspatial} and their derivatives involving $t$ of the required orders by~\eqref{eq:lower} at $m=n$. The same induction on $|k_1|$ as in the proof of~\eqref{eq:app:26} gives~\eqref{eq:tiplowercontact}.
\end{proof}

\par\endgroup

\addcontentsline{toc}{section}{References}

\bibliographystyle{annotate}
\bibliography{references}

\end{document}